\documentclass[11pt]{article}
\usepackage[margin=1in]{geometry}
\usepackage{amsmath,amssymb,amsthm,mathtools,mathrsfs}
\usepackage{booktabs,array}
\usepackage{enumitem}
\usepackage{graphicx}
\usepackage{xcolor}
\usepackage[round,authoryear]{natbib}
\usepackage[colorlinks=true,citecolor=blue,linkcolor=blue,urlcolor=blue,pagebackref=true]{hyperref}
\renewcommand*{\backref}[1]{}
\renewcommand*{\backrefalt}[4]{%
  \ifcase #1\relax\or\space\textcolor{black}{(cited on page #2)}\else\space\textcolor{black}{(cited on pages #2)}\fi}
\newtheorem{theorem}{Theorem}
\newtheorem{proposition}{Proposition}
\newtheorem{lemma}{Lemma}
\newtheorem{corollary}{Corollary}
\theoremstyle{definition}

\newtheorem{example}{Example}
\newtheorem{remark}{Remark}

\newcommand{\cM}{\mathcal M}
\newcommand{\cO}{\mathcal O}
\newcommand{\cA}{\mathcal A}
\newcommand{\cC}{\mathcal C}

\newcommand{\cP}{\mathcal P}
\newcommand{\cE}{\mathcal E}
\newcommand{\cL}{\mathscr L}
\newcommand{\R}{\mathbb R}
\newcommand{\N}{\mathbb N}
\newcommand{\E}{\mathbb E}
\newcommand{\supp}{\operatorname{supp}}
\newcommand{\dist}{\operatorname{dist}}
\newcommand{\diam}{\operatorname{diam}}
\newcommand{\TV}{\operatorname{TV}}
\newcommand{\one}{\mathbf 1}
\newcommand{\DP}{\operatorname{DP}}
\newcommand{\He}{\mathrm{He}}
\newcommand{\Wp}{W_{\psi_2}}

\title{Local Latent Recovery in Infinite Gaussian Mixtures:\protect\\ Sharp Near-Polynomial Rates}
\author{%
TrungTin Nguyen\textsuperscript{1,}\thanks{Tin Nguyen and Dung Le contributed equally.}\qquad Dung Le\textsuperscript{2,}\footnotemark[1]\qquad Nicola Bariletto\textsuperscript{2}\qquad Nhat Ho\textsuperscript{2}\\[0.9em]
{\small \textsuperscript{1}ARC Centre of Excellence for the Mathematical Analysis of Cellular Systems,}\\[-0.2em]
{\small School of Mathematical Sciences, Queensland University of Technology, Brisbane City, Australia.}\\[0.4em]
{\small \textsuperscript{2}Department of Statistics and Data Science, The University of Texas at Austin,}\\[-0.2em]
{\small Austin, TX 78712, USA.}}
\date{}

\begin{document}
\maketitle

\begin{abstract}
In infinite Gaussian location mixtures with compactly supported mixing distributions, the mixture density can be estimated at nearly parametric rates, whereas global recovery of the mixing distribution under optimal transport distances is generally limited to logarithmic rates. We show that this global limitation need not govern the recovery of local mixing features. Our analysis rests on a sharp global inverse bound for the sub-Gaussian Orlicz--Wasserstein distance, which is particularly sensitive to small amounts of mass displaced over long distances. For a countably discrete true mixing distribution, this bound yields much stronger control of local features: the fitted mass away from the true support, the mass of a separated block of atoms, and the mass, center, and spread within the cell of an isolated atom. With fixed positive separation and, where relevant, mass bounded away from zero, a Hellinger error of at most $\varepsilon$ yields local error bounds of the form $\exp(-c\log(1/\varepsilon)/\log\log(1/\varepsilon))$. Consequently, any polynomial Hellinger estimation rate yields a near-polynomial local recovery rate $\exp(-c\log n/\log\log n)$. We illustrate this transfer for nonparametric maximum likelihood estimators and Dirichlet process mixture posteriors and establish analogous guarantees for cells constructed from the fitted mixing distribution. Matching lower bounds establish the sharpness of the global inverse bound and the near-polynomial minimax order in every fixed dimension. When the common covariance is unknown, density closeness alone still yields near-polynomial recovery of masses and centers, but not local spread. With an isolated atom, selecting the covariance of largest trace within a density confidence set also recovers the covariance and local spread at near-polynomial rates, which are minimax sharp in dimension one.
\end{abstract}



\clearpage
\tableofcontents

\section{Introduction}\label{sec:intro}

Infinite mixture models are a cornerstone of nonparametric modeling, as they allow the simultaneous recovery of complex data-generating densities and rich latent structures. Their expressive power comes from the fact that an often simple (e.g., Gaussian) density kernel is convolved with a latent \emph{mixing distribution}, which is modeled flexibly by allowing it to have an infinite (e.g., countable) support.

Once $n\ge1$ data points are recorded, infinite mixtures are generally of interest for two distinct but related inferential goals: to estimate the data-generating density and to recover the latent mixing distribution. The first task is easier from a statistical point of view, since the observed data are directly informative about the density from which they were drawn. Recovering the mixing distribution is harder, as the convolution with a density kernel implies that the data may be viewed as only noisy draws from it. In particular, the kernel-induced smoothing can make two distinct mixing distributions produce very similar, if not identical densities, which renders the second inferential goal substantially more difficult \citep{CarrollHall1988,Fan1991,Meister2009,le2026partial}.

The focus of this work is on mixing distribution estimation in the common scenario where the mixture kernel lies in a $d$-variate ($d\ge1$) Gaussian location family $\{\phi_\Sigma(\cdot-\theta):\theta\in\Theta\}$, with known covariance matrix $\Sigma$ and compact location space $\Theta\subset\R^d$ \textcolor{black}{(Section~\ref{sec:unknown} treats an unknown covariance matrix shared across components)}. A popular learning strategy in this setting first specifies an i.i.d.\ mixture density model $\cP_\Theta:=\{p_G:G\in\cM(\Theta)\}$ for the observed data $X_{1:n}:=(X_1,\ldots,X_n)\in(\R^d)^n$, where $\cM(\Theta)$ denotes the set of all Borel probability measures $G$ on $\Theta$ and
\begin{equation*}
 p_G(x):=\int_\Theta\phi_\Sigma(x-\theta)\,G(d\theta),\qquad x\in\R^d.
\end{equation*}
One then estimates the data-generating density $p_{G_0}$ with a single $p_{\widetilde G_n}\in\cP_\Theta$ (e.g., via nonparametric maximum likelihood) or with a data-driven distribution on $\cP_\Theta$ (e.g., a Bayesian nonparametric posterior). An estimate $\widetilde G_n$ of the mixing distribution $G_0$, or a posterior distribution on $\cM(\Theta)$, is obtained as a byproduct; notice in particular that since the Fourier transform of $\phi_\Sigma$ does not vanish, $G\mapsto p_G$ is injective on $\cM(\Theta)$ and $h(p_G,p_H)=0$ if and only if $G=H$. To quantify the error incurred in estimating $G_0$ with $\widetilde G_n$ in terms of some distance $d_{\cM(\Theta)}$ between mixing distributions, a natural strategy is to first bound the error incurred in estimating $p_{G_0}$ with $p_{\widetilde G_n}$, e.g., in the Hellinger distance
\begin{equation*}
 h(p_G,p_H):=\left[\frac12\int_{\R^d}\left(p_G^{1/2}(x)-p_H^{1/2}(x)\right)^2dx\right]^{1/2},\qquad G,H\in\cM(\Theta),
\end{equation*}
and then to deduce the mixing distribution error from an inequality of the form
\begin{equation}\label{eq:general_inverse_bound}
 d_{\cM(\Theta)}(G,H)\le\omega\{h(p_G,p_H)\},\qquad G,H\in\cM(\Theta),
\end{equation}
for an appropriate modulus $\omega:[0,\infty)\to[0,\infty)$. Inequality~\eqref{eq:general_inverse_bound}, combined with a density estimation bound $h(p_{G_0},p_{\widetilde G_n})\le\varepsilon_n$, yields the mixing distribution bound $d_{\cM(\Theta)}(G_0,\widetilde G_n)\le\omega(\varepsilon_n)$. Inequalities of the form~\eqref{eq:general_inverse_bound} are called \emph{inverse bounds} \citep{nguyen2026optimal}, and a key advantage of theirs is that the resulting mixing measure rate does not depend on how $\widetilde G_n$ is constructed.

Density estimation for Gaussian location mixtures has been carried out and studied with sieve methods \citep{GenoveseWasserman2000,GhosalVdV2001}, Bayesian nonparametric posterior distributions \citep{Ferguson1973,GhosalGhoshRamamoorthi1999,GhosalGhoshVdV2000,GhosalVdV2007b,GhosalVdV2017,ShenTokdarGhosal2013}, and nonparametric maximum likelihood estimators \citep[NPMLE,][]{KieferWolfowitz1956,Lindsay1983,SahaGuntuboyina2020}. Taking the NPMLE $p_{\widehat G_n}$ as an example, it estimates $p_{G_0}$ at a nearly parametric Hellinger rate of order $n^{-1/2}$ (up to logarithmic factors, see Proposition~\ref{prop:npmle-density}) and admits a finite-support representation that is convenient to compute and to interpret \citep{JiangZhang2009,KoenkerMizera2014,PolyanskiyWu2020,SoloffGuntuboyinaSen2025}. However, as already mentioned, these density-level guarantees do not by themselves characterize how accurately $G_0$ is recovered.

Mixing distribution recovery is commonly studied under the Wasserstein distances $W_p$, $p\in[1,\infty]$, defined for $p<\infty$ by
\begin{equation}\label{eq:p-wasserstein}
 W_p^p(G,H):=\inf_{\gamma\in\Gamma(G,H)}\int_{\Theta\times\Theta}\|u-v\|^p\,\gamma(du,dv),\qquad G,H\in\cM(\Theta),
\end{equation}
and for $p=\infty$ by $W_\infty(G,H):=\lim_{q\to\infty}W_q(G,H)$; here $\Gamma(G,H)$ denotes the set of couplings of $G$ and $H$. These metrics encode global discrepancies between mixing distributions: they account for overall differences both in the location and in the relative distribution of probability mass, and they remain meaningful when the estimated and true mixing distributions have different, even disjoint, supports. In finite mixtures, identifiability and overfitting govern the relation between density error and parameter error \citep{Teicher1963,Chen1995,HoNguyen2016strong,HoNguyen2016weak,HeinrichKahn2018,ManoleHo2022}. In infinite mixtures, Wasserstein convergence of the mixing distribution is more delicate and has been investigated under a range of assumptions \citep{CaillerieChazalDedeckerMichel2011,Nguyen2013,DedeckerMichel2013,DedeckerFischerMichel2015,Scricciolo2018,GuhaHoNguyen2021,RousseauScricciolo2024,BarilettoLeRinaldoHo2026}. In the Gaussian case, the resulting Wasserstein rates are logarithmic over broad nonparametric classes, though the density can be estimated at significantly faster polynomial rates. A natural question then arises: even if global mixing-measure recovery has a fundamentally high sample complexity, is it possible to at least isolate some local characteristics of $G_0$ that admit more efficient statistical estimation?

\subsection{Contributions of the article}\label{sec:contributions}

An important feature of the Wasserstein metrics~\eqref{eq:p-wasserstein} is that they aggregate errors across the entire mixing distributions. In general, this prevents $W_p$ from reflecting the accuracy of $\widetilde G_n$ in estimating the local features of $G_0$, such as a specific weight or location. To see this, let $d=1$, $p\in[1,\infty)$, $G_0=\delta_0$, and $\widetilde G_n=(1-q_n)\delta_0+q_n\delta_a$ for some $a\ne0$ and some sequence $q_n\in(0,1)$ converging to $0$. Then $W_p(G_0,\widetilde G_n)=q_n^{1/p}|a|$, so the $W_p$ discrepancy converges to $0$ polynomially fast in the weight $q_n$ of the misplaced atom. In other words, $W_p$ is insensitive to perturbations of $G_0$ that involve a small amount of probability mass, however far that mass is moved. Consequently, a $W_p$ error bound carries little information about local features such as the masses and locations of well-separated components. This, in turn, creates an obstacle in translating the global, logarithmically slow $W_p$ mixing-measure rates into faster ones for at least some local features that, intuitively, should be easier to estimate.

To address this issue, we resort to an alternative notion of mixing-measure discrepancy, namely the \emph{sub-Gaussian Orlicz--Wasserstein distance} \citep{Sturm2011}
\begin{equation}\label{eq:psi2-orlicz-wasserstein}
 \Wp(G,H):=\inf_{\gamma\in\Gamma(G,H)}\inf\left\{w>0:\int_{\Theta\times\Theta}\psi_2\!\left(\frac{\|u-v\|}{w}\right)\gamma(du,dv)\le1\right\},\qquad\psi_2(t):=e^{t^2}-1,
\end{equation}
where the inner infimum is the sub-Gaussian Orlicz norm of the displacement $\|u-v\|$ under the coupling $\gamma$ \citep[Chapter~2]{Vershynin2018}. Equipped with $\Wp$, our goal is twofold. First, we obtain a global inverse bound~\eqref{eq:general_inverse_bound} for $d_{\cM(\Theta)}=\Wp$ with modulus $\omega(\varepsilon)$ proportional to $L_\varepsilon^{-1/2}$, where
\begin{equation}\label{eq:Leps}
 L_\varepsilon:=\frac{\log(1/\varepsilon)}{\log\log(1/\varepsilon)},\qquad 0<\varepsilon<e^{-e}.
\end{equation}
This yields
\[
 \Wp(G_0,\widetilde G_n)\le C\left(\frac{\log\log n}{\log n}\right)^{1/2}
\]
whenever $h(p_{G_0},p_{\widetilde G_n})$ is bounded by a power of $n^{-1}$, where $C>0$ is a constant.

Second, while this global $\Wp$ rate is logarithmically slow, as are the existing $W_p$ rates \citep{Nguyen2013}, we show that $\Wp$ bounds carry sharp information on local discrepancies between the true and estimated mixing distributions. In the example above, $\Wp(G_0,\widetilde G_n)=|a|/\{\log(1+1/q_n)\}^{1/2}$, which decreases only logarithmically as $q_n\to0$. A misplaced atom is therefore expensive in $\Wp$ terms, even if its weight is relatively small, so that a bound on $\Wp$ forces such an atom to have exponentially small weight. For local quantities such as the mass of a region separated from the support of $G_0$ (which is zero under $G_0$), the mass of a group of atoms separated from the rest of the support, and the weight and location of an isolated atom, this leads to estimation rates of the form
\begin{equation}
 \exp\left\{-c\frac{\log n}{\log\log n}\right\}\equiv n^{-c/\log\log n},
 \label{eq:nearpoly-intro}
\end{equation}
where $c>0$ is a constant. We call these rates \emph{near-polynomial}: they tend to zero faster than every fixed power of $1/\log n$, and thus faster than the global $\Wp$ and $W_p$ rates, but more slowly than every fixed power $n^{-\alpha}$, $\alpha>0$, and thus more slowly than the typical Hellinger rate for $p_{G_0}$.

The bounds behind~\eqref{eq:nearpoly-intro} are deterministic: they hold for every $G\in\cM(\Theta)$ with $h(p_G,p_{G_0})\le\varepsilon$, with $L_\varepsilon$ in place of $\log n/\log\log n$, and they therefore apply to any estimator for which a density rate is available. We specialize this logic to two important instances: the NPMLE and the posterior distribution of a Dirichlet process (DP) mixture. We also show that the near-polynomial order cannot be improved to a polynomial one in general: within explicit classes, no estimator recovers these local quantities at a rate faster than $\exp\{-C\log n/\log\log n\}$ uniformly over the class, confirming the sharp nature of our bounds.

\textcolor{black}{Finally, we extend our analysis to an unknown covariance matrix shared across components. Masses and centers are still recovered at near-polynomial rates from density closeness alone. The concentration around an isolated atom, however, is not, since a cluster of fitted atoms can compensate for an underestimated covariance. We show that an estimator selecting the covariance of largest trace within a density confidence set removes this compensation, and recovers the covariance and the concentration at near-polynomial rates. When the covariance is a multiple of the identity, this estimator can be computed by a one-dimensional search whose steps are convex programs. For $d=1$, matching lower bounds show that these rates cannot be improved over classes with an isolated atom in a known window, whereas without such an atom the covariance can only be recovered at a logarithmic rate.}

\subsection{Connections to existing work}\label{sec:past}

Inverse bounds for mixing distributions were introduced by \citet{Nguyen2013}, who related Wasserstein distances between mixing measures to distances between the corresponding mixture densities and derived posterior contraction rates for mixing measures in finite and infinite mixtures. For supersmooth kernels such as the Gaussian, the resulting rates are logarithmic. The same order appears in deconvolution problems, where the minimax rate for $W_1$ with Gaussian noise is $(\log n)^{-1/2}$ \citep{DedeckerMichel2013}; related results for other noise distributions and for Bayesian procedures can be found in \citet{CaillerieChazalDedeckerMichel2011,DedeckerFischerMichel2015,Scricciolo2018,GuhaHoNguyen2021,RousseauScricciolo2024}. In a recent paper, \citet{BarilettoLeRinaldoHo2026} derive inverse bounds and posterior contraction rates when the covariance is unknown and shared across components \textcolor{black}{(their covariance bound is also used in Section~\ref{sec:unknown}, where Corollary~\ref{cor:unknown-global-minimax} shows that its order cannot be improved)}. Notably, all of these results concern global discrepancies between mixing measures.

\citet{GuhaHoNguyen2023} were the first to leverage Orlicz--Wasserstein distances for Gaussian mixtures, and showed that the estimated mixing measure mass placed away from the true support vanishes faster than global Wasserstein rates suggest. Their inverse bound, however, requires Orlicz functions growing at most like $e^{t^\beta}-1$ with $\beta<16/15$, is of order $\{\log(1/\varepsilon)\}^{-1/8}$, and does not cover $\psi_2$. We instead prove an inverse bound for $\psi_2$ with the radius $L_\varepsilon^{-1/2}$, which is sharp in every fixed dimension, and use it to obtain the near-polynomial rate~\eqref{eq:nearpoly-intro} for remote mass, block masses, and the masses, centers and spreads of isolated components, together with matching lower bounds. Interestingly, for finite mixtures with a known bound on the number of components, a true atom estimated by a single fitted atom is recovered at the Hellinger near-parametric rate \citep{ManoleHo2022}. Our analysis shows that, in the infinite case, this is no longer true even for an isolated atom of known weight, with the lower bounds of Section~\ref{sec:lower} derived from an unrestricted nuisance component of the mixing measure placed in a different region of the parameter space.

Finally, we point out that estimating the mass of a separated region is related to estimating the proportion of null effects in large-scale multiple testing \citep{MeinshausenRice2006,Jin2008,CaiJin2010}, with that proportion corresponding to the mass that the mixing distribution places at the null value. When non-null effects lie at a fixed distance from it, our results give a near-polynomial minimax recovery rate for this mass; see Section~\ref{sec:lower} for further details.

\subsection{Plan of the paper}\label{sec:plan}

Section~\ref{sec:notation} fixes notation and formally introduces the NPMLE and DP mixtures. Section~\ref{sec:targets} defines the local inference targets, expands on the significance of global $\Wp$ inverse bounds in achieving faster recovery of these features, and presents a running example. Section~\ref{sec:main} contains the main results: the global inverse bound for $\Wp$ (Theorem~\ref{thm:global}), the local inverse bounds for all targets (Theorem~\ref{thm:local}), their translation into rates for any estimator with a polynomial Hellinger rate (Corollary~\ref{cor:transfer}), and a version of the local bounds for cells computed from the fitted measure rather than from the oracle truth (Proposition~\ref{prop:estimated-cells}). Section~\ref{sec:rates} applies these results to the NPMLE and to DP mixture posteriors, and presents tests and confidence statements based on the NPMLE. Section~\ref{sec:lower} deals with matching lower bounds. \textcolor{black}{Section~\ref{sec:unknown} extends the analysis to an unknown covariance matrix shared across components, with inverse bounds (Theorem~\ref{thm:unknown-global} and Theorem~\ref{thm:unknown-local}), a trace selector (Theorem~\ref{thm:unknown-selector}) and lower bounds (Theorem~\ref{thm:unknown-minimax} and Corollary~\ref{cor:unknown-global-minimax}).} Section~\ref{sec:discussion} concludes the article, while all proofs are deferred to the appendices. \textcolor{black}{Numerical illustrations are collected in Appendix~\ref{app:numerics}.}

\section{Notation and preliminary concepts}\label{sec:notation}

Throughout, we assume that $\Theta\subseteq[-R,R]^d$ for some $R\in(0,\infty)$ and that the eigenvalues of $\Sigma$ lie in $[\lambda_-,\lambda_+]\subset(0,\infty)$. Constants that depend only on $(d,R,\lambda_-,\lambda_+)$ will be \textcolor{black}{referred} to as model constants. We write $D:=\diam(\Theta)$ and $D_0:=2R\sqrt d$, so that $D\le D_0$. For any $G\in\mathcal M(\Theta)$, $P_G$ is the law with density $p_G$, $P_G^n$ the $n$-fold product of $P_G$ with itself, and $\E_G$ the expectation under $P_G^n$. Stochastic orders $O_{P_{G_0}}(\cdot)$ and $o_{P_{G_0}}(\cdot)$ have their usual meanings: for a positive random sequence $\zeta_n$, $\xi_n=O_{P_{G_0}}(\zeta_n)$ means that $\xi_n/\zeta_n=O_{P_{G_0}}(1)$, and $\xi_n=o_{P_{G_0}}(\zeta_n)$ that $\xi_n/\zeta_n\to0$ in $P_{G_0}^n$-probability. We write $b_n\lesssim c_n$ when $b_n\le Cc_n$ for a constant $C>0$ independent of $n$, and $b_n\gg c_n$ (or equivalently $c_n=o(b_n)$) when $c_n/b_n\to0$; $b_n\gtrsim c_n$ means $c_n\lesssim b_n$, while $b_n\asymp c_n$ means $b_n\lesssim c_n$ and $b_n\gtrsim c_n$ simultaneously. 

$\|\cdot\|$ denotes the Euclidean norm. For any $x\in\Theta$, $a\in\mathbb R^d$, $A,B\subseteq \mathbb R^d$, and $r>0$, define $B(x,r):=\{u\in\Theta:\|u-x\|\le r\}$, $\dist(x,A):=\inf_{a\in A}\|x-a\|$, and $\dist(A,B):=\inf_{a\in A,b\in B}\|a-b\|$. For $\mathbb N_0:=\{0,1,\ldots\}$, a multi-index $\alpha\in\N_0^d$ and $x\in\mathbb R^d$, define $|\alpha|:=\sum_r\alpha_r$ and $x^\alpha:=\prod_rx_r^{\alpha_r}$. For probability measures $P,Q$ on $\mathbb R^d$, let $\TV(P,Q):=\sup_{A\, \text{is Borel set}}|P(A)-Q(A)|$ denote the total variation distance between them. If both measures possess densities $p$ and $q$ with respect to the Lebesgue measure, this corresponds to $\TV(p,q)=\frac12\int_{\mathbb R^d}|p(x)-q(x)|dx$; when there is no risk of confusion, we may omit the domain of integration and integrating variables from the notation, writing for instance $\int|p-q|$. Let $a_n:=\log n/\log\log n$ for $n\ge16$; the function $\varepsilon\mapsto L_\varepsilon$ in~\eqref{eq:Leps} is decreasing on $(0,e^{-e})$, and $L_\varepsilon$ is proportional to $a_n$ when $\varepsilon$ is a fixed power of $1/n$. For $a>0$ and $w>0$, define
\begin{equation}\label{eq:tau}
 \tau_a(w):=\bigl\{\exp(a^2/w^2)-1\bigr\}^{-1},\qquad\tau_a(0):=0.
\end{equation}

In our analysis of local mixing features, we consider a true mixing distribution that is countably discrete, namely
\begin{equation}
 G_0 := \sum_{i\ge1}p_i^0\delta_{\theta_i^0},\qquad p_i^0>0,\quad\sum_{i\ge1}p_i^0=1,
 \label{eq:truth}
\end{equation}
with distinct $\theta_i^0\in\Theta$; a finite support is also accommodated by selecting a finite index set instead of $i\ge 1$. Write $\cA_0=\{\theta_i^0:i\ge1\}$ for the set of atoms of $G_0$, $S_0=\supp(G_0):=\overline{\cA_0}$ for its support, and notice that $S_0\setminus \cA_0$ may be non-empty due to extraneous accumulation points of $\cA_0$.

The NPMLE is any measurable selection
\begin{equation}\label{eq:npmle}
 \widehat G_n\in\arg\max_{G\in\cM(\Theta)}\sum_{j=1}^n\log p_G(X_j)
\end{equation}
with at most $n$ support points. Such a measurable selection exists \citep{Lindsay1983}; see Appendix~\ref{app:rates}. This choice of representation does not restrict the maximization in~\eqref{eq:npmle} to finitely supported mixing measures. In practice, the NPMLE is often computed by convex optimization methods over a fine grid of $\Theta$, followed by an optional refinement of the support points \citep{JiangZhang2009,KoenkerMizera2014}.

Let $\alpha>0$ and $H\in\mathcal M(\Theta)$. A random probability measure $G$ on $\Theta$ follows the Dirichlet process law $\DP(\alpha H)$ if, for every finite Borel partition $(B_1,\ldots,B_k)$ of $\Theta$, the vector $(G(B_1),\ldots,G(B_k))$ has the Dirichlet distribution with parameters $(\alpha H(B_1),\ldots,\alpha H(B_k))$ \citep{Ferguson1973}. Equivalently, $G=\sum_{j\ge1}w_j\delta_{\vartheta_j}$ with $\vartheta_j$ i.i.d.\ from $H$, $w_1=V_1$, $w_j=V_j\prod_{l<j}(1-V_l)$, and $V_j$ i.i.d.\ $\mathrm{Beta}(1,\alpha)$ independent of $(\vartheta_j)_{j\ge 1}$ \citep{Sethuraman1994}. A draw from $\DP(\alpha H)$ is therefore almost surely discrete with infinitely many atoms. A DP mixture model places the prior $\Pi=\DP(\alpha H)$ on $G$ and models $X_1,\ldots,X_n$ as i.i.d.\ from $p_G$ given $G$. The posterior is computed via Bayes' formula as
\[
 \Pi(B\mid X_{1:n}):=\frac{\int_B\prod_{j=1}^np_G(X_j)\,\Pi(dG)}{\int_{\cM(\Theta)}\prod_{j=1}^np_G(X_j)\,\Pi(dG)}, \qquad B\subseteq \mathcal M(\Theta),
\]
which is a probability measure with full support on $\cM(\Theta)$ as long as $H$ has full support on $\Theta$ \citep{majumdar1992topological}.

\section{Inference targets}\label{sec:targets}

We are now in a position to formally introduce the inference targets on which our analysis will focus. Let $\cC$ be a nonempty proper subset of $\cA_0$, of possibly infinite cardinality. Its \emph{gap} and \emph{Voronoi region} are
\[
 \Delta_\cC:=\dist(\cC,\cA_0\setminus\cC),\qquad V_\cC:=\{u\in\Theta:\dist(u,\cC)\le\dist(u,\cA_0\setminus\cC)\}.
\]
We call $\cC$ a \emph{separated block} if $\Delta_\cC>0$. When $G_0$ has at least two atoms, an atom $\theta_i^0$ is \emph{isolated} if $\Delta_i:=\Delta_{\{\theta_i^0\}}>0$, with its \emph{cell} defined as $V_i:=V_{\{\theta_i^0\}}$. By convention, points equidistant from $\cC$ and $\cA_0\setminus\cC$ belong to $V_\cC$, though this convention plays no role below. For $G\in\cM(\Theta)$ and an isolated atom $\theta_i^0$, let $M_i(G)=G(V_i)$ and, when $M_i(G)>0$, define
\begin{equation}
 \bar\theta_i(G):=\frac{1}{M_i(G)}\int_{V_i}u\,G(du),\qquad
 R_i(G):=\left\{\frac{1}{M_i(G)}\int_{V_i}\|u-\theta_i^0\|^2\,G(du)\right\}^{1/2}.
 \label{eq:cell-functionals}
\end{equation}
For a fitted mixing distribution $G$, we are interested in establishing how well it estimates the following targets:
\begin{enumerate}[label=(\roman*)]
\item \emph{Remote mass.} For $a>0$, let $\cO_a=\{u\in\Theta:\dist(u,S_0)>a\}$ be the set of points at distance more than $a$ from the true support. The target is $G_0(\cO_a)=0$, and its fitted counterpart is $G(\cO_a)$.
\item \emph{Block mass.} For a separated block $\cC$, the target is $G_0(\cC)$ and its fitted counterpart is $G(V_\cC)$.
\item \emph{Cell mass.} For an isolated atom $\theta_i^0$, the target is $p_i^0$ and its fitted counterpart is $M_i(G)$.
\item \emph{Cell center.} For an isolated atom $\theta_i^0$, the target is $\theta_i^0$ and its fitted counterpart is $\bar\theta_i(G)$.
\item \emph{Cell concentration.} For an isolated atom $\theta_i^0$, the target is $R_i(G_0)=0$ and its fitted counterpart is $R_i(G)$.
\end{enumerate}

Notice that a cell mass coincides \textcolor{black}{with} the block mass of a singleton block; nevertheless, we define the two concepts separately because centers and concentrations are more conveniently defined in reference to specific atoms. Also, Jensen's inequality gives $\|\bar\theta_i(G)-\theta_i^0\|\le R_i(G)$, reflecting the fact that a small concentration $R_i(G)$ implies the clustering near $\theta_i^0$ of all the mass $M_i(G)$. However, an accurate center need not imply a small concentration:
in dimension one, equal fitted masses at $\theta_i^0-t$ and
$\theta_i^0+t$, both lying in $V_i$, give
$\bar\theta_i(G)=\theta_i^0$ but $R_i(G)=t>0$. Another important observation is that the regions $\cO_a$, $V_\cC$ and $V_i$ are defined by the unknown ground truth $G_0$. A bound on the error incurred in estimating (i)--(v) therefore translates into a statement about how the fitted measure behaves on regions 
determined by $G_0$. While such statements can be used directly to test hypotheses that specify these regions (Remark~\ref{rem:tests}), we will also consider bounds of the same form for cells computed from $G$ (in Section~\ref{sec:estimated-cells}) and  for a parameter window fixed in advance (in Section~\ref{sec:lower} \textcolor{black}{and Section~\ref{sec:unknown-lower}}).

\subsection{From Orlicz-Wasserstein to local mass control}\label{sec:orlicz-motivation}

A key point of our approach is that $\Wp$ inverse bounds will allow us to achieve sharp control of the estimation error for the local inference targets defined above. To understand this point, we observe that targets (i)--(iii) share a fundamental feature: if $G$ makes a certain $W_p$ or $\Wp$ error in estimating one of them, some mass must be transported over a fixed positive distance by the optimal coupling in the definition of the metric. The next lemma makes this observation precise. We state it for general sets, because this generality is used for tests in Section~\ref{sec:npmle}. For $K\subseteq\Theta$ and $a>0$, let $U_a(K):=\{u\in\Theta:\dist(u,K)>a\}$, so that $\cO_a=U_a(S_0)$.

\begin{lemma}\label{lem:forced}
Let $G,G_0\in\cM(\Theta)$ and $\gamma\in\Gamma(G,G_0)$.
\begin{enumerate}
\item[(a)] For every nonempty $K\subseteq\Theta$ and $a>0$,
\[
 G_0\bigl(U_{2a}(K)\bigr)-\gamma\{\|u-v\|>a\}\le G\bigl(U_a(K)\bigr)\le G_0(\Theta\setminus K)+\gamma\{\|u-v\|>a\}.
\]
\item[(b)] Let $A,B\subseteq\Theta$ be disjoint Borel sets with $G_0(A\cup B)=1$, let $a>0$, and let $U\subseteq\Theta$ be a Borel set such that $\|u-v\|\ge a$ whenever $u\in U,v\in B$ or $u\notin U,v\in A$. Then
\begin{equation}
\label{eqn:dung_bound_G_discrepancy}
    |G(U)-G_0(A)|\le\gamma\{\|u-v\|\ge a\}.
\end{equation}
If $\dist(A,B)\ge\Delta>0$, setting $U=V_{A|B}:=\{u\in\Theta:\dist(u,A)\le\dist(u,B)\}$ achieves this condition with $a=\Delta/2$.
\end{enumerate}
\end{lemma}

For $G_0$ as in~\eqref{eq:truth}, part~(a) of Lemma~\ref{lem:forced} applied to $K=S_0$ gives $G(\cO_a)\le\gamma\{\|u-v\|>a\}$, while part~(b) applied to $A=\cC$, $B=\cA_0\setminus\cC$ gives $|G(V_\cC)-G_0(\cC)|\le\gamma\{\|u-v\|\ge\Delta_\cC/2\}$. The errors incurred with $G(\mathcal O_a)$, $G(V_\cC)$ and \textcolor{black}{$M_i(G)$} are thus bounded by the amount of mass that any coupling of $G$ and $G_0$ moves over a fixed distance---that is, $a$, $\Delta_\cC/2$ and \textcolor{black}{$\Delta_i/2$}, respectively. Therefore, the ability of a mixing measure discrepancy to control these errors depends on how well it controls long-range moves of probability mass. The next lemma characterizes this aspect for $W_p$ and $\Wp$.

\begin{lemma}\label{lem:tail}
Let $G,H\in\cM(\Theta)$ and $a>0$.
\begin{enumerate}[label=(\roman*)]
\item[(a)] For every $p\in[1,\infty)$, there exists $\gamma\in\Gamma(G,H)$ with $\gamma\{\|u-v\|\ge a\}\le\{W_p(G,H)/a\}^p$.
\item[(b)] For every $w>\Wp(G,H)$, there exists $\gamma_w\in\Gamma(G,H)$ with $\gamma_w\{\|u-v\|\ge b\}\le\tau_b(w)$ for every $b>0$.
\end{enumerate}
\end{lemma}

In words, while controlling the $W_p$ discrepancy between $G$ and $G_0$ by $\eta>0$ results in a bound on long-range probability mass movements by a multiple of $\eta^p$, the same control under $\Wp$ yields a much tighter bound of order $e^{-1/\eta^2}$ on the same kind of long-range displacements. Combining the previous two lemmas gives the following comparison.

\begin{proposition}\label{prop:mass-control}
Let $G_0$ be as in~\eqref{eq:truth}, $G\in\cM(\Theta)$, $a>0$, and $p\in[1,\infty)$. Then
\begin{align}
 G(\cO_a)&\le\min\bigl\{(W_p(G,G_0)/a)^p,\ \tau_a(\Wp(G,G_0))\bigr\},\label{eq:remote-control}\\
 |G(V_\cC)-G_0(\cC)|&\le\min\bigl\{(2W_p(G,G_0)/\Delta_\cC)^p,\ \tau_{\Delta_\cC/2}(\Wp(G,G_0))\bigr\}\label{eq:block-control}
\end{align}
for every separated block $\cC$. Both bounds in~\eqref{eq:remote-control} are in general not improvable: suppose that the dimension $d=1$, if $0,a\in\Theta$ with $a>0$, $G_0=\delta_0$ and $G=(1-q)\delta_0+q\delta_a$ with $q\in(0,1)$, then $G(\cO_{a'})=q$ for $a'<a$, while
\begin{equation}
\label{eqn:dung_example_for_remote-control}
    W_p(G,G_0)=q^{1/p}a,\qquad\Wp(G,G_0)=\frac{a}{\sqrt{\log(1+1/q)}},\qquad\tau_a(\Wp(G,G_0))=q.
\end{equation}
In addition, both bounds in~\eqref{eq:block-control} are also sharp in general: for $d=1$, $\Theta=[0,2a]$, and $G_0=\frac12\delta_0+\frac12\delta_{2a}$, $\cC=\{0\}$, $\Delta_\cC=2a$ and define $G_\eta=\left(\frac12-q\right)\delta_0 +q\delta_{a+\eta}+\frac12\delta_{2a}$ for $q\in(0,1/2)$ and $\eta\in(0,a)$. Then
\begin{equation}
\label{eqn:dung_example_for_block-control}
    |G_\eta(V_\cC)-G_0(\cC)|=q, \quad W_p(G_\eta,G_0)=q^{1/p}(a+\eta),
\qquad
\Wp(G_\eta,G_0)
=\frac{a+\eta}{\sqrt{\log(1+1/q)}}.
\end{equation}
Consequently, as $\eta\downarrow0$,
\[
\left(\frac{2W_p(G_\eta,G_0)}{\Delta_\cC}\right)^p
=q\left(1+\frac{\eta}{a}\right)^p\longrightarrow q,
\qquad
\tau_{\Delta_\cC/2}(\Wp(G_\eta,G_0))
=\left\{(1+1/q)^{a^2/(a+\eta)^2}-1\right\}^{-1}
\longrightarrow q.
\]
\end{proposition}

Proposition~\ref{prop:mass-control} formalizes the key difference between $W_p$ and $\Wp$ in controlling the estimation error for the local targets (i)--(iii): a bound $\eta>0$ on $W_p$ controls the misplaced mass by $(\eta/a)^p$, a fixed power of $\eta$, while the same bound on $\Wp$ controls it by $\tau_a(\eta)\le e\exp(-a^2/\eta^2)$, which is exponentially small in $1/\eta^2$. Moreover, the example shows that neither bound can be improved, as in $W_p$ a misplaced atom contributes polynomially in its mass $q$, while in $\Wp$ only through $\log(1/q)$.

This distinction will prove fundamental for our upcoming study of the estimation rates of statistical procedures. The reason behind this is that the typical moduli $\omega$ available for inverse bounds of the form \eqref{eq:general_inverse_bound} are logarithmic; for instance, if $h(p_G,p_{G_0})\le\varepsilon$, the global $W_1$ inverse bound proved by \cite{Nguyen2013} is $W_1(G,G_0)\lesssim\{\log(1/\varepsilon)\}^{-1/2}$, which combined with~\eqref{eq:remote-control} gives $G(\cO_a)\lesssim a^{-1}\{\log(1/\varepsilon)\}^{-1/2}$. Theorem~\ref{thm:global} below gives a similar global inverse bound $\Wp(G,G_0)\le C_1L_\varepsilon^{-1/2}$ for some model constant $C_1>0$, but \eqref{eq:remote-control} now crucially translates this logarithmic relationship into
\[
 G(\cO_a)\le\tau_a\bigl(C_1L_\varepsilon^{-1/2}\bigr)\le e\exp\bigl(-a^2L_\varepsilon/C_1^2\bigr).
\]
In fact, notice that the $\Wp$ radius $L_\varepsilon^{-1/2}$ is larger than the $W_1$ radius $\{\log(1/\varepsilon)\}^{-1/2}$ by a $\{\log\log(1/\varepsilon)\}^{1/2}$ factor, but a much better bound for local mass behavior is gained thanks to the superior control that $\Wp$ achieves on long-range probability mass displacements.

In particular, no fixed order $p$ attains this gain, but the family of all orders does: as shown in Lemma~\ref{lem:orlicz-basic} below, $W_p\le\sqrt p\,\Wp$ for every $p\ge1$, so the bound $\Wp(G,G_0)\le\eta$ gives $G(\cO_a)\le(\sqrt p\,\eta/a)^p$ for every $p$, and the choice $p=a^2/(e\eta^2)$ gives $G(\cO_a)\le\exp\{-a^2/(2e\eta^2)\}$. Our goal is to achieve such an inequality for all small $\eta>0$, and this is possible via a $\Wp$ bound because the latter amounts to control of all orders $p$ at once, with the relevant order growing as $\eta$ decreases. At the other extreme, $W_\infty(G,G_0)=a$ in the example of Proposition~\ref{prop:mass-control} (whatever $q$), while $h^2(p_G,p_{G_0})\le\TV(p_G,p_{G_0})\le q$, so $W_\infty$ cannot be bounded by any increasing function of the Hellinger distance. Therefore, $\Wp$ may be thought as lying between these two extreme cases: it is sensitive to small misplaced masses, but not so sensitive that density closeness fails to control it at all.

Before examining the remaining inference targets, the following lemma records some useful properties of $\Wp$, which will be used throughout.

\begin{lemma}\label{lem:orlicz-basic}
$\Wp$ is a metric on $\cM(\Theta)$. For all $G,H\in\cM(\Theta)$ and $p\ge1$,
\[
 W_p(G,H)\le\sqrt p\,\Wp(G,H),\qquad\Wp(G,H)\le\frac{W_\infty(G,H)}{\sqrt{\log2}},
\]
\[
 \Wp(G,H)\le\frac{D}{\sqrt{\log\{1+1/\TV(G,H)\}}},
\]
where the last right side is read as $0$ when $G=H$.
\end{lemma}

Instead, cell centers and concentrations, corresponding to targets (iv) and (v), will require different arguments. For targets (i)–(iii), an estimation error leads some mass to cross a long gap, and the tail of $\psi_2$ makes this displacement expensive in $\Wp$ terms. Errors in the center or concentration of a cell, instead, need not imply that any mass leaves the cell. For example, moving an atom of weight $q$ by a distance $t$ within its cell changes the cell center by $t$ if the atom is alone in the cell. The $\Wp$ cost of this movement, however, is at most $t/\sqrt{\log(1+1/q)}$, which is linear in $t$. A bound $\Wp(G,G_0)\le\eta$ therefore gives $t\lesssim\eta\sqrt{\log(1+1/q)}$, and $\eta$ being of logarithmic order, this would only achieve a slow estimation rate. We will instead control centers and concentrations through localized moments of $G$ about $\theta_i^0$ (see Theorem~\ref{thm:local}), relying on a polynomial approximation of the cell indicator and on the subsequent identification of the resulting polynomial moments through Hermite polynomials.

The following example will be used to provide concrete illustrations throughout the rest of the paper.

\begin{figure}[t]
\centering
\IfFileExists{fig1_running_example.pdf}{\includegraphics[width=\textwidth]{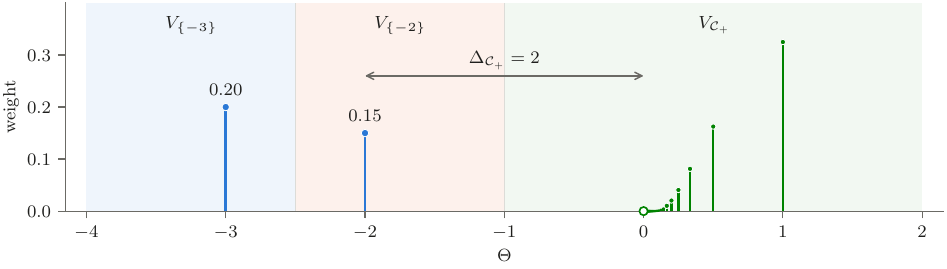}}{\fbox{\parbox{0.9\textwidth}{\centering\vspace{2em}Figure: the mixing distribution of Example~\ref{ex:running}\vspace{2em}}}}
\caption{The mixing distribution of Example~\ref{ex:running}. Stems indicate atoms, with heights proportional to their weights; the open circle at $0$ is a support point that is not an atom. Shaded bands mark the cells $V_{\{-3\}}$ and $V_{\{-2\}}$ and the Voronoi region $V_{\cC_+}$ of the positive block.}
\label{fig:running}
\end{figure}

\begin{example}\label{ex:running}
Let $d=1$, $\Theta=[-4,2]$, and
\[
 G_0=0.20\,\delta_{-3}+0.15\,\delta_{-2}+0.65\sum_{j\ge1}2^{-j}\delta_{1/j}.
\]
The atoms $-3$ and $-2$ are isolated both with $\Delta=1$, and their cells are $[-4,-5/2]$ and $[-5/2,-1]$ (represented as shaded regions in Figure~\ref{fig:running}). The positive atoms form a separated block $\cC_+=\{1/j:j\ge1\}$ with $\Delta_{\cC_+}=2$, $V_{\cC_+}=[-1,2]$ and $G_0(\cC_+)=0.65$. The point $0$ belongs to $S_0$ but is not an atom. The atom $1/j$ is isolated, with gap $1/\{j(j+1)\}$ and weight $0.65\cdot2^{-j}$, both vanishing as $j\to\infty$. For $a=0.75$, $\cO_a=[-4,-3.75)\cup(-1.25,-0.75)\cup(1.75,2]$.
\end{example}

In Example~\ref{ex:running}, given a fitted mixing measure $G\in\mathcal M(\Theta)$, the local inference targets are (i) the null mass of $\cO_a$, estimated by $G(\mathcal O_a)$; (ii) the block mass $G_0(\cC_+)=0.65$, estimated by $G([-1,2])$; (iii) the cell masses $0.20$ and $0.15$, estimated by $G([-4,-5/2])$ and $G([-5/2,-1])$; (iv) the cell centers $-3$ and $-2$; and (v) the concentrations of mass around $-3$ and $-2$ (the target being $0$). In this example the mass of the block $\cC_+$, among other features, will be shown to be recoverable efficiently, even though the atoms of $\cC_+$ cannot be resolved individually. This is because, while they accumulate at $0$, their arrangement within $V_{\cC_+}$ does not affect $G(V_{\cC_+})$, and although this accumulation limits the recovery of $G_0$ as a whole, it need not slow down the recovery of local features such as the mass of the whole block. Indeed, the results of Section~\ref{sec:main} reveal near-polynomial rates for all the targets above, but only a logarithmic rate for the global discrepancy $\Wp(G,G_0)$. Remark~\ref{rem:varying} will provide a deeper discussion on the individual atoms $1/j$.

\section{Main results}\label{sec:main}

In this section, we present the key inverse bounds relating Hellinger errors to $\Wp$ errors and in turn errors for the local targets presented in Section~\ref{sec:targets}. Before stating these bounds, we note that they hold for every
$G\in\cM(\Theta)$ such that the induced Gaussian mixture density
$p_G$ is close to $p_{G_0}$ in Hellinger distance. They depend
on the true mixing distribution only through the sets,
defined by its features, on which the bounds apply. Therefore, these bounds hold uniformly over the infinite Gaussian location mixture model class defined by the configuration $(d,R,\lambda_-,\lambda_+)$.

We start with the following inverse bound, of the form \eqref{eq:general_inverse_bound}, relating the Hellinger density error to the global $\Wp$ gap between mixing measures. Preliminarily, recall the definition of $L_\varepsilon$ in Equation~\eqref{eq:Leps}.

\begin{theorem}\label{thm:global}
There exist model constants $\varepsilon_0\in(0,e^{-e})$ and $C_1\ge1$ such that, for all $G,H\in\cM(\Theta)$ with $h(p_G,p_H)\le\varepsilon\le\varepsilon_0$,
\[
 \Wp(G,H)\le C_1L_\varepsilon^{-1/2}.
\]
\end{theorem}

This bound is logarithmically slow and, by Proposition~\ref{prop:global-lower} below, the order $L_\varepsilon^{-1/2}$ cannot be improved in any fixed dimension. Writing $\varepsilon=h(p_G,p_H)$ and $C$ for a model constant that may change at every new occurrence, the proof of Theorem~\ref{thm:global} combines three bounds. First, for every multi-index $\alpha$ there is a polynomial $Q_\alpha$, built from Hermite polynomials, such that $\int Q_\alpha\,p_G=\int u^\alpha\,G(du)$ for every $G$; together with the Cauchy--Schwarz inequality, this gives $|\int u^\alpha\,d(G-H)(u)|\le  C^{1+|\alpha|}\sqrt{|\alpha|!}\,\varepsilon$. Second, for an integer $m\ge1$, let $B_mG$ be the distribution obtained by drawing $\theta$ from $G$ and replacing each coordinate $\theta_r$ by $K_r/m$, where $K_r\sim\mathrm{Binomial}(m,\theta_r)$. Since the binomial displacement satisfies a sub-Gaussian
tail bound uniformly in $\theta$, one obtains $\Wp(G,B_mG)\le C_dm^{-1/2}$. Third, the weight of $B_mG$ at each point of the grid $\{0,1/m,\ldots,1\}^d$ is the integral against $G$ of a polynomial of degree at most $dm$, so the first bound gives $\TV(B_mG,B_mH)\le C\varepsilon\exp\{Cm\log(m+1)\}$, and Lemma~\ref{lem:orlicz-basic} turns this into a bound on $\Wp(B_mG,B_mH)$. By the triangle inequality,
\[
 \Wp(G,H)\le\frac{C}{\sqrt m}+\frac{C}{\sqrt{\log\{1/\TV(B_mG,B_mH)\}}},
\]
so finally taking $m$ of order $L_\varepsilon$ makes both terms of order $L_\varepsilon^{-1/2}$.

\citet{GuhaHoNguyen2023} prove inverse bounds of order $\{\log(1/\varepsilon)\}^{-1/8}$ for analogous Orlicz--Wasserstein distances $W_\Phi$ with Orlicz functions $\Phi(t)\le e^{t^\beta}-1$, $1<\beta<16/15$. If every coupling of $G$ and $G_0$ moves mass at least $q$ over a distance at least $a$, as for the remote and block masses in Proposition~\ref{prop:mass-control}, Markov's inequality gives $q\le1/\Phi\{a/W_\Phi(G,G_0)\}$. In the most favorable case $\Phi(t)=e^{t^\beta}-1$, their bound therefore yields $q\le\exp\{-ca^\beta(\log(1/\varepsilon))^{\beta/8}\}$, whereas Theorem~\ref{thm:global} and Lemma~\ref{lem:tail} yield $q\le e\exp(-ca^2L_\varepsilon)$. With $\varepsilon$ a power of $1/n$, the first bound becomes $\exp\{-c(\log n)^{\beta/8}\}$ with $\beta/8<2/15$, while the second turns into $\exp(-c\log n/\log\log n)$. Hence, obtaining the optimal order in~\eqref{eq:nearpoly-intro} requires both the exponent $\beta=2$ and the radius $L_\varepsilon^{-1/2}$, which our analysis achieves for the first time.

We now turn to the implications of the previous global inverse bound on the local target errors.

\begin{theorem}\label{thm:local}
There exist model constants $\varepsilon_0\in(0,e^{-e})$, $A\ge1$ and $c>0$ such that the following properties hold for every $G_0$ as in~\eqref{eq:truth}, every $\varepsilon\in(0,\varepsilon_0]$, and every $G\in\cM(\Theta)$ with $h(p_G,p_{G_0})\le\varepsilon$:
\begin{enumerate}[label=(\alph*)]
\item $G(\cO_a)\le A\exp(-ca^2L_\varepsilon)$ for every $a>0$.
\item $|G(V_\cC)-G_0(\cC)|\le A\exp(-c\Delta_\cC^2L_\varepsilon)$ for every separated block $\cC$.
\item For every isolated atom $\theta_i^0$,
\[
 \max_{|\alpha|\le2}\left|\int_{V_i}(u-\theta_i^0)^\alpha\,G(du)-p_i^0\one_{\{\alpha=0\}}\right|\le A\exp(-c\Delta_i^2L_\varepsilon).
\]
\item Let $\theta_i^0$ be an isolated atom with $\delta_i\le p_i^0/2$, where $\delta_i:=A\exp(-c\Delta_i^2L_\varepsilon)$. Then $M_i(G)\ge p_i^0/2$ and
\[
 \|\bar\theta_i(G)-\theta_i^0\|\le\frac{2\sqrt d\,\delta_i}{p_i^0},\qquad R_i(G)\le\sqrt{\frac{2d\,\delta_i}{p_i^0}}.
\]
If moreover $G|_{V_i}=\sum_jw_j\delta_{u_j}$ is finitely supported, then $w_j\|u_j-\theta_i^0\|^2\le d\,\delta_i$ for every $j$.
\end{enumerate}
Moreover, $\Wp(G,G_0)\le AL_\varepsilon^{-1/2}$.
\end{theorem}

The bounds in Theorem~\ref{thm:local} hold simultaneously for all radii $a>0$, all separated blocks (finite or infinite) and all isolated atoms, with constants that do not depend on any of these features. Statements~(a) and~(b) bound targets~(i) and~(ii), and follow from Proposition~\ref{prop:mass-control} and Theorem~\ref{thm:global}. Statement~(c) bounds targets~(iii)--(v) before normalization by the cell mass. Since $G_0$ restricted to $V_i$ returns $p_i^0\delta_{\theta_i^0}$, the quantities in part~(c) correspond to the errors
\[
 M_i(G)-p_i^0,\qquad
 \int_{V_i}(u-\theta_i^0)\,G(du)=M_i(G)\{\bar\theta_i(G)-\theta_i^0\},\qquad
 \int_{V_i}\|u-\theta_i^0\|^2\,G(du)=M_i(G)R_i(G)^2,
\]
where the first corresponds to $\alpha=0$, the second to $|\alpha|=1$ coordinate-wise, and the third to the sum over $\alpha=2e_r$, $r=1,\ldots,d$, where $e_r$ is the $r$th element of the standard basis of $\mathbb R^d$. Statement~(d) divides by $M_i(G)$, which is at least $p_i^0/2$ once the error in the cell mass is below $p_i^0/2$; this is the source of the factor $1/p_i^0$ in the bounds for the center and the concentration. To prove~(c), the key step is to approximate the indicator of a ball around $\theta_i^0$ by a polynomial of degree $2m$ with values in $[0,1]$. Then, the integrals of polynomials against $G-G_0$ are controlled by the Hellinger distance as in the proof of Theorem~\ref{thm:global}, and the fitted mass not captured by the approximation corresponds to remote mass, controlled by~(a). As for statement~(d), the bound for individual fitted atoms depends on their weights: atoms of weight at least $w$ lie within $(d\delta_i/w)^{1/2}$ of $\theta_i^0$, with Proposition~\ref{prop:light-atoms} below showing that no bound is possible uniformly over fitted atoms of arbitrarily small weight. 

For later reference, for $t,A,c>0$ let $\cL_{G_0}(t;A,c)$ be the set of $G\in\cM(\Theta)$ such that $\Wp(G,G_0)\le At^{-1/2}$ and~(a)--(c) hold with $L_\varepsilon$ replaced by $t$. Notice that the set decreases as $t$ increases, and because statement~(d) is a deterministic consequence of~(c), it also holds for every $G\in\cL_{G_0}(t;A,c)$ with $L_\varepsilon$ replaced by $t$. Theorem~\ref{thm:local} states that $h(p_G,p_{G_0})\le\varepsilon\le\varepsilon_0$ implies $G\in\cL_{G_0}(L_\varepsilon;A,c)$, and since $L_{n^{-\kappa}}\ge\kappa a_n$ for $\kappa\in(0,1]$, we obtain the following result.

\begin{corollary}\label{cor:transfer}
Let $\varepsilon_0,A,c$ be as in Theorem~\ref{thm:local}, let $\kappa\in(0,1]$, and let $n$ satisfy $n^{-\kappa}\le\varepsilon_0$. For every $G_0$ as in~\eqref{eq:truth} and every $G\in\cM(\Theta)$ with $h(p_G,p_{G_0})\le n^{-\kappa}$, we have $G\in\cL_{G_0}(\kappa a_n;A,c)$.
\end{corollary}

A useful feature is that Corollary~\ref{cor:transfer} applies to any estimator $G$, and to any posterior draw, whose Hellinger error is at most a power of $1/n$. Therefore, once the features of $G_0$ appearing in Theorem~\ref{thm:local} are fixed, all targets of Section~\ref{sec:targets} are simultaneously recovered at the near-polynomial rate $\exp(-c\kappa a_n)$ for typical estimation procedures such as NPMLE and Bayesian infinite mixtures.

\begin{remark}\label{rem:multiscale}
Fix $r>0$, create an edge between two atoms of $G_0$ when their distance is at most $4r$, and let $\cC_1,\ldots,\cC_K$ be the connected components of the resulting graph. Moreover let $V_1,\ldots,V_K$ be a Borel partition of $\Theta$ with $\dist(u,\cC_l)\le\dist(u,\cC_k)$ for all $u\in V_l$ and all $k$. Then $K<\infty$ and, for every $G\in\cM(\Theta)$,
\[
 \frac12\sum_{l=1}^K|G(V_l)-G_0(\cC_l)|\le\tau_{2r}(\Wp(G,G_0)).
\]
Under $h(p_G,p_{G_0})\le\varepsilon\le\varepsilon_0$ the right side is at most $e\exp\{-4r^2L_\varepsilon/C_1^2\}$, which leads to joint control of all block masses at resolution $r$. Not surprisingly, as $r$ decreases, the blocks become finer and the bound weaker. As an illustration of this point, consider Example~\ref{ex:running} with $r<1/4$, where the components are $\{-3\}$, $\{-2\}$, the singleton atoms $1/j$ with $1/j-1/(j+1)>4r$, and a single block containing all remaining atoms $1/j$.
\end{remark}

\begin{remark}\label{rem:varying}
The constants in Theorem~\ref{thm:local} do not depend on the inference targets, so the bounds also apply to gaps $\Delta_n$ and weights $p_n$ that depend on $n$. Therefore, in the regime $h(p_G,p_{G_0})\le n^{-\kappa}$, a block mass is recovered consistently when $\Delta_n^2a_n\to\infty$, while a cell mass is recovered to small relative error when $\exp(-c\kappa\Delta_n^2a_n)=o(p_n)$. In Example~\ref{ex:running}, the $j$th positive atom has gap at least $1/(2j^2)$ and weight $0.65\cdot2^{-j}$. If $J_n=o(a_n^{1/5})$, part~(d) gives, uniformly over $j\le J_n$, cell masses with relative error $o(1)$ and centers and concentrations with error $o(\Delta_{1/j})$, since $2^{J_n}J_n^4\exp(-c\kappa a_n/(4J_n^4))\to0$. 
\end{remark}

\subsection{Cells computed from the fitted measure}\label{sec:estimated-cells}

The regions of parameter space appearing in the statement of Theorem~\ref{thm:local} are defined by $G_0$. Hence, unless $G_0$ is known in advance or is part of a given null hypothesis, such regions cannot be computed and the resulting guarantees should be treated as \emph{oracle} statements. To make the previous results more practical, we now define cells from the fitted measure, fixing a resolution $\eta>0$ and mass threshold $\tau\in(0,1)$ in advance. For $G\in\cM(\Theta)$ let
\[
 \widehat S(G)=\{u\in\Theta:G(B(u,\eta))\ge\tau\}
\]
be the set of points near which $G$ places mass at least $\tau$. Then draw an edge between two points in $\widehat S(G)$ when their distance is at most $4\eta$, and call the connected components of the resulting graph the \emph{estimated components}. The \emph{estimated cell} of an estimated component $\widehat\cC$ is $\widehat U=\{u\in\Theta:\dist(u,\widehat\cC)\le2\eta\}$. Notice that the estimated cells corresponding to distinct estimated components are mutually disjoint (see Appendix~\ref{app:local} for a proof).

\begin{proposition}\label{prop:estimated-cells}
Let $G_0$ be as in~\eqref{eq:truth} with at least two atoms, let $\eta>0$, and let $\tau,\vartheta>0$ with $\tau+\vartheta<1$. Let $G\in\cL_{G_0}(t;A,c)$ for some $t,A,c>0$ with
\[
 2A\exp(-c\eta^2t)\le\min\{\vartheta,\tau/2\}.
\]
Then the following properties hold:
\begin{enumerate}[]
\item[(a)] Every point of $\widehat S(G)$ lies within distance $2\eta$ of $S_0$.
\item[(b)] Let $\theta_i^0$ be an atom with $\Delta_i>8\eta$ and $p_i^0\ge\tau+\vartheta$. Then $\theta_i^0\in\widehat S(G)$; the estimated component containing $\theta_i^0$ is $\widehat\cC_i=\widehat S(G)\cap B(\theta_i^0,2\eta)$ and is the only estimated component that meets $B(\theta_i^0,2\eta)$; and its estimated cell $\widehat U_i$ satisfies $B(\theta_i^0,2\eta)\subseteq\widehat U_i\subseteq B(\theta_i^0,4\eta)\subseteq V_i$. With $\widetilde\theta_i$ and $\widetilde R_i$ defined as in~\eqref{eq:cell-functionals} with $\widehat U_i$ in place of $V_i$,
\begin{equation}
\label{eqn:prop2_statement}
    |G(\widehat U_i)-p_i^0|\le2A\exp(-c\eta^2t),\qquad
 \|\widetilde\theta_i-\theta_i^0\|+\widetilde R_i^2\le\frac{2(\sqrt d+d+D)A}{p_i^0}\exp(-c\eta^2t).
\end{equation}
\end{enumerate}
\end{proposition}

Intuitively, in Proposition~\ref{prop:estimated-cells} the resolution $\eta$ replaces the unknown gap in Theorem~\ref{thm:local}. Every true atom separated from the others by more than $8\eta$ and with weight at least $\tau+\vartheta$ is recovered by exactly one estimated component, whose cell lies inside the true cell, and its mass, center and concentration are recovered at the rate of Theorem~\ref{thm:local} with $\eta$ in place of $\Delta_i$. Moreover, by part~(a), no estimated component lies further than $2\eta$ from the true support. Going back to Example~\ref{ex:running}, with $\eta=\tau=0.1$ and $\vartheta=0.05$, part~(b) applies to the atoms $-3$ and $-2$, while near the positive block, $\widehat S(G)$ may form further components, which~(a) ensures to be within distance $2\eta$ of $S_0$. 

\section{Applications}\label{sec:rates}

By Corollary~\ref{cor:transfer}, explicit near-polynomial rates for the local inference targets can be obtained as a consequence of a polynomial Hellinger rate of estimation of $p_{G_0}$. We now apply this insight to obtain explicit rates in the NPMLE and DP mixture settings.

\subsection{NPMLE rates}\label{sec:npmle}

We start by reporting the following known result about the density estimation rate achieved by the NPMLE.

\begin{proposition}[\citealp{SahaGuntuboyina2020}]\label{prop:npmle-density}
There is a model constant $C_2$ such that, for all $n\ge3$,
\[
 \sup_{G_0\in\cM(\Theta)}\E_{G_0}h^2(p_{\widehat G_n},p_{G_0})\le C_2\frac{(\log n)^{d+1}}{n}.
\]
\end{proposition}

We note that, when $d=1$ and $\Theta$ is an interval on the real line, the factor $(\log n)^{d+1}$ can be replaced by $\log n/\log\log n$, and this order is minimax \citep{HundrieserManole2026}. However, as this change would only affect logarithmic factors for the purpose of local target estimation, we leverage the rate in Proposition~\ref{prop:npmle-density} throughout. In particular, we obtain the following result.

\begin{theorem}\label{thm:npmle}
There exist model constants $A,c,C_3$ and $n_0$ such that, for every $n\ge n_0$, the following properties hold:
\begin{enumerate}
\item[(a)] For every $G_0$ as in~\eqref{eq:truth},
\[
 P_{G_0}^n\bigl\{\widehat G_n\in\cL_{G_0}(a_n/4;A,c)\bigr\}\ge1-C_3n^{-1/2}(\log n)^{d+1}.
\]
\item[(b)] $\sup_{G_0\in\cM(\Theta)}\E_{G_0}\Wp(\widehat G_n,G_0)\le C_3a_n^{-1/2}$.
\end{enumerate}
\end{theorem}

As anticipated, a near-polynomial error rate is obtained for the local targets defined in Section~\ref{sec:targets} (recall the definition of $\cL_{G_0}(t;A,c)$), while a logarithmic bound is still in place for the global discrepancy $\Wp(\widehat G_n,G_0)$. Moreover, on the high-probability event $\cL_{G_0}(a_n/4;A,c)$, Theorem~\ref{thm:local}(d) and Proposition~\ref{prop:estimated-cells} apply to $\widehat G_n$ with $t=a_n/4$; in particular, whatever the number of fitted atoms of $\widehat G_n$ in a cell $V_i$, those of weight at least $w$ lie within $\{dA\exp(-c\Delta_i^2a_n/4)/w\}^{1/2}$ distance of $\theta_i^0$, and there are at most $Aw^{-1}\exp(-ca^2a_n/4)$ fitted atoms in $\cO_a$ of weight at least $w$. Notice that the total number of fitted atoms is not controlled by these bounds, since a small mass may be spread over many of them; in fact, when $d=1$, the total number of atoms is of order $\log n$ \citep{PolyanskiyWu2020}.

\begin{remark}\label{rem:tests}
Interestingly, the bounds of Theorem~\ref{thm:npmle} hold uniformly over $G_0$, so they yield tests and confidence statements whenever the null hypothesis fixes the relevant regions. As an illustration, let $\rho_n(a)=e\exp\{-a^2a_n/(4C_1^2)\}$, with $C_1$ as in Theorem~\ref{thm:global}. On the event $\{h(p_{\widehat G_n},p_{G_0})\le n^{-1/4}\}$, Lemma~\ref{lem:forced}, Lemma~\ref{lem:tail} and Theorem~\ref{thm:global} give, for every $G_0\in\cM(\Theta)$, every nonempty $K\subseteq\Theta$ and every $a>0$,
\[
 G_0\bigl(U_{2a}(K)\bigr)-\rho_n(a)\le\widehat G_n\bigl(U_a(K)\bigr)\le G_0(\Theta\setminus K)+\rho_n(a),
\]
and, for disjoint Borel $A,B\subseteq\Theta$ with $\dist(A,B)\ge\Delta>0$ and $G_0(A\cup B)=1$, $|\widehat G_n(V_{A|B})-G_0(A)|\le\rho_n(\Delta/2)$. Let $r_n=1/\log n$, so that $\rho_n(a)\le r_n$ for all large $n$ depending on $a$. The test of $H_0=\{\supp G_0\subseteq K\}$ that rejects when $\widehat G_n(U_a(K))>r_n$ has size at most $C_2n^{-1/2}(\log n)^{d+1}$ uniformly over $H_0$, and power tending to one uniformly over alternatives with $G_0(U_{2a}(K))\ge2r_n$. Similarly, $\widehat G_n(V_{A|B})\pm r_n$ covers $G_0(A)$ with probability at least $1-C_2n^{-1/2}(\log n)^{d+1}$, uniformly over $G_0$ with $G_0(A\cup B)=1$. Moreover, $r_n$ may be replaced by any sequence tending to zero more slowly than $\exp(-ca_n)$ for every $c>0$.
\end{remark}

\begin{figure}[t]
\centering
\includegraphics[width=\textwidth]{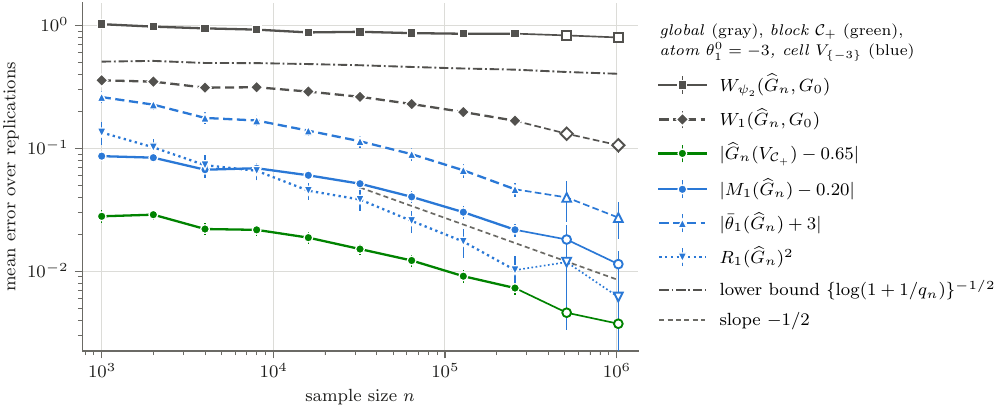}
\caption{\textcolor{black}{Global and local errors of the NPMLE in Example~\ref{ex:running} with $\Sigma=1$: mean errors over $200$ samples for each $n$ up to $256{,}000$, and over $50$ samples for $n=512{,}000$ and $1{,}024{,}000$ (open markers), with bars of two Monte Carlo standard errors. Gray lines show the global distances $\Wp$ and $W_1$, the green line the block-mass error, and blue lines the errors of the mass and center of the cell $V_1=V_{\{-3\}}$ of the atom $\theta_1^0=-3$, and the squared concentration $R_1^2$ of the fit in $V_1$. The dash-dotted line is the mean over the fits of the lower bound $\{\log(1+1/q_n)\}^{-1/2}$ on $\Wp(\widehat G_n,G_0)$ that Proposition~\ref{prop:mass-control} gives in terms of the block-mass error $q_n$ (Appendix~\ref{app:numerics-npmle}), and the dashed line has slope $-1/2$.}}
\label{fig:numerics-errors}
\end{figure}

\textcolor{black}{Going back to Example~\ref{ex:running} with $\Sigma=1$, Figure~\ref{fig:numerics-errors} shows the errors of the NPMLE for the block $\cC_+$ and for the atom $\theta_1^0=-3$, whose cell is $V_1=V_{\{-3\}}=[-4,-5/2]$. As $n$ grows from $1{,}000$ to $256{,}000$, the mean block-mass error of the NPMLE decreases from $0.028$ to $0.0073$, whereas the mean of $\Wp(\widehat G_n,G_0)$ only changes from $1.03$ to $0.86$. This illustrates the contrast between local and global recovery noted after Theorem~\ref{thm:npmle}, although a single mixing distribution and this range of sample sizes cannot test the rates themselves. Appendix~\ref{app:numerics} describes the simulation, and reports on the same samples the remote mass and the procedures of Proposition~\ref{prop:estimated-cells} and Remark~\ref{rem:tests}. It also shows that this decrease disappears over the same range of sample sizes when the block is moved toward $-2$ until its gap is at most $1$, mainly because the NPMLE then often fails to separate the atom at $-2$ from the block.}

\subsection{DP mixture rates}\label{sec:dp}

Recall the Dirichlet process Gaussian mixture model, where the prior is $\Pi=\DP(\alpha H)$ with $\alpha>0$ and $H$ a probability measure with a continuous and strictly positive density on $\Theta$. We use the following Hellinger posterior contraction rate, taken from Theorem~9.9 in \citet{GhosalVdV2017}; see also \citet{ShenTokdarGhosal2013} as well as  \citet{GhosalVdV2001} for $d=1$.

\begin{proposition}[\citealp{GhosalVdV2017}]\label{prop:dp-density}
For every $G_0\in\cM(\Theta)$ there exists $M<\infty$ such that, with $\varepsilon_n=n^{-1/2}(\log n)^{(d+1)/2}$,
\[
 \Pi\bigl\{G\in\mathcal M(\Theta):h(p_G,p_{G_0})>M\varepsilon_n\bigm|X_{1:n}\bigr\}\to0\quad\text{in }P_{G_0}^n\text{-probability}.
\]
\end{proposition}

In turn, this density rate combined with our local inverse bounds yields the following local posterior contraction result.

\begin{theorem}\label{thm:dp}
There exist model constants $A$ and $c$ such that, for every $G_0$ as in~\eqref{eq:truth},
\[
 \Pi\bigl\{G\notin\cL_{G_0}(a_n/4;A,c)\bigm|X_{1:n}\bigr\}\to0\quad\text{in }P_{G_0}^n\text{-probability}.
\]
\end{theorem}

In a similar spirit to Theorem~\ref{thm:npmle}, the posterior thus concentrates on mixing distributions that satisfy all the bounds of Theorem~\ref{thm:local} at once, with $t=a_n/4$, and Proposition~\ref{prop:estimated-cells} applies to cells computed from such mixing distributions. In this specific setting, however, while the constants $A$ and $c$ do not depend on $G_0$, on the targets, or on the constant $M$ of Proposition~\ref{prop:dp-density}, $M$ itself may depend on $G_0$, so the convergence guarantee in Theorem~\ref{thm:dp} holds pointwise at each $G_0$.

\begin{figure}[t]
\centering
\includegraphics[width=\textwidth]{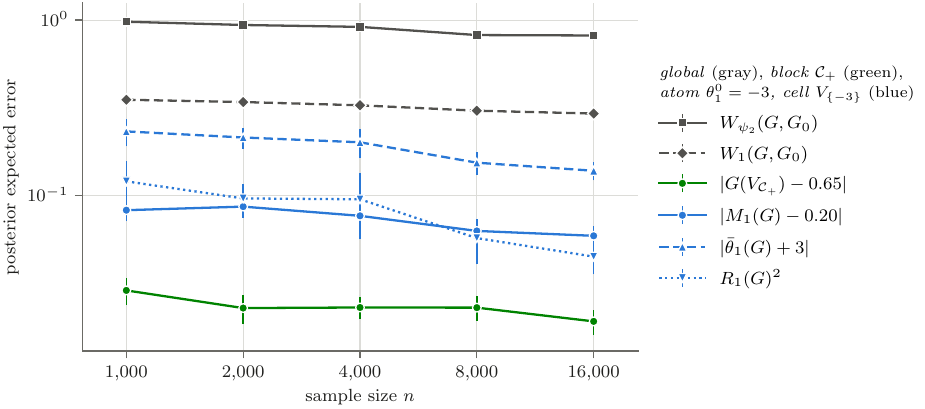}
\caption{\textcolor{black}{Global and local errors of the DP mixture posterior in Example~\ref{ex:running}, with $\Sigma=1$, $\alpha=1$ and $H$ uniform on $\Theta=[-4,2]$: posterior expected errors, averaged over $10$ samples for each $n$, with bars of two standard errors across samples. The lines are those of Figure~\ref{fig:numerics-errors}, with $G$ drawn from the posterior.}}
\label{fig:dp-errors}
\end{figure}

\textcolor{black}{Figure~\ref{fig:dp-errors} is the counterpart of Figure~\ref{fig:numerics-errors} for the DP mixture with $\alpha=1$ and $H$ uniform on $\Theta=[-4,2]$: it shows the posterior expected errors of the same targets, on the first $10$ samples of Figure~\ref{fig:numerics-errors} for each $n$ from $1{,}000$ to $16{,}000$. Over this range, the posterior expected block-mass error decreases overall from $0.029$ to $0.019$, and the posterior expected $\Wp(G,G_0)$ from $0.98$ to $0.82$, close to the errors of the NPMLE on the same samples. Appendix~\ref{app:numerics-dp} describes the computation of the posterior, and explains why it stops at $n=16{,}000$.}

\section{Lower bounds}\label{sec:lower}

\textcolor{black}{We now look at} the sharpness of the estimation rates uncovered so far. Sharpness is proved in every fixed dimension $d\ge1$ and for an arbitrary known positive definite covariance matrix $\Sigma$, by resorting to constructions that rely on a common fundamental idea: a change in the inference target can be compensated by a change in a nuisance component of the fitted mixing distribution, supported on a separated $d$-dimensional cube, so that many moments of the two mixing distributions agree and their local features become indistinguishable at rates faster than near-polynomial. 
Notice also that the results below are stated relative to regions of parameter space, or ``windows'', that are fixed in advance; therefore, each estimated target is a well-defined and known object over the entire minimax class, rather than one depending on the unknown mixing distribution. Moreover, infima range over all estimators (i.e., measurable functionals of the sample $X_{1:n}$) of the indicated scalar, vector, or mixing-measure target, including estimators obtained from a posterior distribution.

Fix $d\ge1$ and a known positive definite $\Sigma$. Throughout this section, let
\begin{equation}\label{eq:multi-geometry}
 \Theta=[-1,2]^d,\quad K=[-1,0]^d,\quad A=[1,5/4]^d,
 \quad s_0=(9/8)\mathbf1,\quad V=\{u\in\Theta:u_1>1/2\},
\end{equation}
where $\mathbf1$ denotes the $d$-dimensional vector of all 1's. Hence, $V$ is a known window containing $A$ and any point in $K$ is at distance at least $1/2$ from $V$; every point of $A$ is also at distance at least $1/2$ from $\Theta\setminus V$. Let $U_K$ denote the uniform probability measure on $K$. We consider two nuisance classes:
\begin{align*}
 \mathcal H_1
 &:=\left\{f\,dU_K: \int f\,dU_K=1,\quad 1/2\le f\le3/2\ \ U_K\text{-almost everywhere}\right\},\\
 \mathcal H_2
 &:=\left\{H\in\cM(K):H\text{ is countably discrete and }\supp H=K\right\}.
\end{align*}
For $\mathcal H\in\{\mathcal H_1,\mathcal H_2\}$ and a fixed, known $B\in\cM(A)$, define
\begin{align*}
 \mathcal F_M(B;\mathcal H)
 &:=\{wB+(1-w)H:w\in[1/4,3/4],\ H\in\mathcal H\},\\
 \mathcal F_\theta(\mathcal H)
 &:=\{\tfrac12\delta_s+\tfrac12H:s\in A,\ H\in\mathcal H\},
\end{align*}
which yield $T_M(G):=G(V)=w$ and $T_\theta(G):=s$ as the respective targets on which we will focus. Hence, taking $B=\delta_{s_0}$ gives an isolated-atom mass target, while taking $B$ to be uniform on $A$, or countably discrete with support $A$, gives a block-mass target.

In the statement of the next theorem, which presents lower bounds for these two kinds of local targets, $\mathcal H=\mathcal H_1$ or $\mathcal H=\mathcal H_2$. In the first case, $H_0=f_0\, dU_K$ may be taken to be any fixed probability measure with $3/4\le f_0\le5/4$, while in the second case a suitable $H_0\in\mathcal H_2$ is shown to exist in the proof of the result.

\begin{theorem}\label{thm:fixed-truth}
Let $C,B_0\ge1$ be constants depending only on $d$ and $\Sigma$, and set
\begin{equation}\label{eq:multi-scale}
 D_m:=(1+2m)\binom{m+d}{d}(2m+1)^d(11)^m,
 \quad b_m:=\frac{2^{-m}}{16D_m}, \qquad m\ge 1.
\end{equation}
The following properties hold:
\begin{enumerate}[label=(\alph*)]
\item For every $B\in\cM(A)$, let $G_0^B=\frac12B+\frac12H_0$ for a suitable $H_0$. For every $m\ge 1$, there exists
\[
 G_m^B=(\tfrac12+b_m)B+(\tfrac12-b_m)H_m^B
 \in\mathcal F_M(B;\mathcal H)
\]
such that $G_m^B$ and $G_0^B$ have identical mixed moments of every total degree at most $m$, and
\[
 h(p_{G_m^B},p_{G_0^B})\le\frac{CB_0^{m+1}}{\sqrt{(m+1)!}},
 \qquad T_M(G_m^B)-T_M(G_0^B)=b_m.
\]
\item Let $G_0^\theta=\frac12\delta_{s_0}+\frac12H_0$. For every unit-norm vector $v\in\R^d$ and every $m$, there exists
\[
 G_{m,v}^\theta=\tfrac12\delta_{s_0+b_mv}+\tfrac12H_{m,v}
 \in\mathcal F_\theta(\mathcal H)
\]
such that $G_{m,v}^\theta$ and $G_0^\theta$ have identical mixed moments of every total degree at most $m$, and
\[
 h(p_{G_{m,v}^\theta},p_{G_0^\theta})
 \le\frac{CB_0^{m+1}}{\sqrt{(m+1)!}},\qquad
 T_\theta(G_{m,v}^\theta)-T_\theta(G_0^\theta)=b_mv.
\]
\end{enumerate}
In particular, for every sufficiently small $\varepsilon>0$ and in both scenarios (a) and (b), $m$ and $v$ may be chosen to achieve Hellinger distance at most $\varepsilon$ and target separation at least $\exp(-CL_\varepsilon)$, possibly after changing $C$.
\end{theorem}


Moving to the next set of targets, for $G\in\mathcal F_\theta(\mathcal H)$ and $F\in\cM(\Theta)$, define the true-centered concentration loss
\begin{equation*}
 \mathcal R_V(F,G) :=
 \begin{cases}
 \left\{F(V)^{-1}\int_V\|u-T_\theta(G)\|^2\,F(du)\right\}^{1/2},&F(V)>0,\\
 3\sqrt d,&F(V)=0.
 \end{cases}
\end{equation*}
Moreover let $\widehat G_n$ be the NPMLE over $\cM(\Theta)$, $\widehat T_{M,n}:=\widehat G_n(V)$, and $\widehat T_{\theta,n}$ the corresponding mean vector conditional on $V$, with value $s_0$ when $\widehat G_n(V)=0$.

\begin{theorem}\label{thm:minimax}
For every fixed $d\ge1$ and positive definite $\Sigma$, there exist model constants $0<c\le C<\infty$ such that, for all sufficiently large $n$, both choices of $\mathcal H$, and every fixed $B\in\cM(A)$,
\begin{align}
\label{eqn:dung_mass_minimax_bound}
 e^{-Ca_n}
 &\le \inf_{\widetilde T_n}\sup_{G\in\mathcal F_M(B;\mathcal H)}
 \E_G|\widetilde T_n-T_M(G)|
 \le\sup_{G\in\mathcal F_M(B;\mathcal H)}
 \E_G|\widehat T_{M,n}-T_M(G)|\le e^{-ca_n},\\
 \label{eqn:dung_mean_minimax_bound}
 e^{-Ca_n}
 &\le \inf_{\widetilde s_n}\sup_{G\in\mathcal F_\theta(\mathcal H)}
 \E_G\|\widetilde s_n-T_\theta(G)\|
 \le\sup_{G\in\mathcal F_\theta(\mathcal H)}
 \E_G\|\widehat T_{\theta,n}-T_\theta(G)\|\le e^{-ca_n},\\
 e^{-Ca_n}
  \label{eqn:dung_concentration_minimax_bound}
 &\le \inf_{\widetilde G_n}\sup_{G\in\mathcal F_\theta(\mathcal H)}
 \E_G\mathcal R_V(\widetilde G_n,G)
 \le\sup_{G\in\mathcal F_\theta(\mathcal H)}
 \E_G\mathcal R_V(\widehat G_n,G)\le e^{-ca_n}.
\end{align}
Moreover, for any unit-norm vector $v\in\mathbb R^d$,
\begin{equation*}
\label{eqn:dung_directional_minimax_bound}
 e^{-Ca_n}\le\inf_{\widetilde t_n}\sup_{G\in\mathcal F_\theta(\mathcal H)}
 \E_G|\widetilde t_n-v^\top T_\theta(G)|\le e^{-ca_n}.
\end{equation*}
\end{theorem}


Both the upper and lower bounds above are of the form $\exp(-\tilde c a_n)$ with $\tilde c\in\{c,C\}$, so Theorem~\ref{thm:minimax} implies that the NPMLE attains the minimax rate up to the constant $\tilde c$ in the exponent. However, the constants in the exponents may not be optimal, which makes this interpretable as a rate sharpness result. Another interesting interpretation of Theorem~\ref{thm:minimax} comes from interpreting the class $\mathcal F_M(\delta_{s_0};\mathcal H)$ as a two-group model in which $s_0$ represents a known null effect, $H$ describes non-null effects, and $T_M(G)=w$ is the proportion of nulls. In dimension one this connects to the estimation problems studied by \citet{MeinshausenRice2006,Jin2008,CaiJin2010}, in the case in which the non-null effects are separated from the null by a fixed positive distance. Theorem~\ref{thm:minimax} gives the near-polynomial minimax order in this setting, under either of the two full-support nuisance classes, including for vector-valued effects when $d>1$. \textcolor{black}{For $d=1$, $\Sigma=1$ and $\mathcal H=\mathcal H_1$, Appendix~\ref{app:numerics-lower} computes, around one distribution of $\mathcal F_M(\delta_{s_0};\mathcal H_1)$, two-point alternatives optimized to move the mass target at a given Hellinger distance: the resulting two-point lower bound on the minimax risk in~\eqref{eqn:dung_mass_minimax_bound} exceeds $n^{-1/2}$ only for $n$ larger than about $2.6\times10^{7}$.}


We conclude with a simple construction showing that the weight-dependent bound on individual fitted atoms in Theorem~\ref{thm:local}(d) cannot be improved to a bound that holds uniformly over all fitted atoms in a cell.

\begin{proposition}\label{prop:global-lower}
There exist constants $c,C,\varepsilon_0>0$, depending only on $d$ and $\Sigma$, such that, for all $0<\varepsilon\le\varepsilon_0$, there is $G_\varepsilon\in\cM(\Theta)$ satisfying
\[
 h(p_{G_\varepsilon},p_{H_0})\le\varepsilon,\qquad
 G_\varepsilon\{u:\dist(u,K)>1/2\}\ge e^{-CL_\varepsilon},\qquad
 \Wp(G_\varepsilon,H_0)\ge cL_\varepsilon^{-1/2}.
\]
In particular, writing $\mathfrak G\subset \mathcal M(\Theta)$ for the set of all countably discrete probability measures on $\Theta$,
\begin{equation}
\label{eqn:dung_minimax_rate_prop_5}
    \liminf_{n\to\infty}\inf_{\widetilde G_n}\sup_{G\in\mathfrak G}
 \E_G\Wp(\widetilde G_n,G)\ge c a_n^{-1/2}.
\end{equation}
\end{proposition}



We conclude this section by showing that, in every dimension, density closeness alone cannot force each fitted atom in the cell of an isolated component to approach that component, making the weight-dependent qualification in Theorem~\ref{thm:local}(d) necessary.

\begin{proposition}\label{prop:light-atoms}
Let $G_0=\frac12\delta_{s_0}+\frac12H$ with $H\in\cM(K)$, and let
\[
 z=s_0+\tfrac14e_1,\qquad G_\delta=(1-\delta)G_0+\delta\,\delta_z,
 \qquad 0<\delta<1.
\]
Then $h^2(p_{G_\delta},p_{G_0})\le\delta$, $z$ lies both in $V$ and in the Voronoi cell of $s_0$ under $G_0$, and $G_\delta$ has an atom of weight $\delta$ at $z$ whose distance from $s_0$ is $1/4$.
\end{proposition}

As $\delta\to0$, Proposition~\ref{prop:light-atoms} shows that $p_{G_\delta}$ approaches $p_{G_0}$ while $G_\delta$ keeps an atom $z$ in the cell of $s_0$ at a fixed distance from it. This demonstrates that density closeness alone cannot force every fitted atom in a cell to lie near the true atom, and any general guarantee of the opposite conclusion must therefore depend on the weight of the atom, as in Theorem~\ref{thm:local}(d). 

\begingroup\color{black}
\section{Unknown shared covariance}\label{sec:unknown}

So far, the covariance matrix $\Sigma$ of the mixture kernel has been assumed to be known. In this section, we let it be unknown but shared across components, so that it has to be estimated together with the mixing distribution. We first show that density closeness still controls masses and centers, but controls the concentration around an isolated atom only up to a \emph{covariance correction}, which cannot be removed without further structure. We then construct an estimator that removes it, explain how to compute this estimator, and prove matching lower bounds for $d=1$. All proofs are deferred to Appendix~\ref{app:unknown}.

\subsection{Model and inverse bounds}\label{sec:unknown-model}

We retain the compact location space $\Theta\subseteq[-R,R]^d$ and the eigenvalue bounds $0<\lambda_-<\lambda_+<\infty$, and let
\[
 \mathcal S:=\{\Sigma\in\R^{d\times d}:\Sigma=\Sigma^\top,\ \lambda_-I_d\preceq\Sigma\preceq\lambda_+I_d\},\qquad\mathcal T:=\cM(\Theta)\times\mathcal S,
\]
where $\Sigma\preceq\Sigma'$ means that $\Sigma'-\Sigma$ is positive semidefinite. For a symmetric matrix $E$, we write $\|E\|_{\rm op}$ for its operator norm, $\lambda_{\max}(E)$ and $\lambda_{\min}(E)$ for its largest and smallest eigenvalues, and $\operatorname{tr}E$ for its trace. For $(G,\Sigma)\in\mathcal T$, we write
\[
 p_{G,\Sigma}(x):=\int_\Theta\phi_\Sigma(x-\theta)\,G(d\theta),\qquad x\in\R^d,
\]
so that $p_G=p_{G,\Sigma}$ for the known covariance of the previous sections, and $P_{G,\Sigma}$, $P_{G,\Sigma}^n$ and $\E_{G,\Sigma}$ are defined accordingly. The data are i.i.d.\ from $p_{G_0,\Sigma_0}$, where both $G_0$ and $\Sigma_0$ are unknown, and constants that depend only on $(d,R,\lambda_-,\lambda_+)$ are still called model constants. We also consider the \emph{scalar model}, in which $\Sigma=vI_d$ with $v\in[\lambda_-,\lambda_+]$. Since $v$ is bounded away from zero, every bound below for a variance error $|\widehat v-v_0|$ holds with the same order for the corresponding error $|\widehat v^{1/2}-v_0^{1/2}|$ of the standard deviation.

Notice that the compactness of $\Theta$ is what makes this model identifiable. Indeed, without restrictions on the support of the mixing distribution, the identity
\[
 p_{G,\Sigma}=p_{G*N(0,B),\,\Sigma-B},\qquad 0\preceq B\preceq\Sigma,\quad\Sigma-B\text{ positive definite},
\]
would move Gaussian variability from the common covariance into the mixing distribution without changing the mixture density. However, the convolution of a compactly supported probability measure with a nonzero Gaussian distribution has unbounded support, and therefore leaves $\cM(\Theta)$. Theorem~\ref{thm:unknown-global} below quantifies the remaining approximate ambiguity, and Proposition~\ref{prop:unknown-obstruction} will show that this ambiguity can still be large relative to the density error.

We start with the following extension of Theorem~\ref{thm:global} to two possibly different covariance matrices.

\begin{theorem}\label{thm:unknown-global}
There exist model constants $\varepsilon_0\in(0,e^{-e})$ and $C_4\ge1$ such that, for all $(G,\Sigma),(H,\Sigma')\in\mathcal T$ with $h(p_{G,\Sigma},p_{H,\Sigma'})\le\varepsilon\le\varepsilon_0$,
\[
 \|\Sigma-\Sigma'\|_{\rm op}\le C_4L_\varepsilon^{-1},\qquad\Wp(G,H)\le C_4L_\varepsilon^{-1/2}.
\]
Moreover, $p_{G,\Sigma}=p_{H,\Sigma'}$ implies $\Sigma=\Sigma'$ and $G=H$.
\end{theorem}

The covariance bound and the identifiability assertion are due to \citet[Theorem~5]{BarilettoLeRinaldoHo2026}, who prove them by testing even moments along a leading eigenvector of $\Sigma-\Sigma'$, as we do in Lemma~\ref{lem:unknown-covariance}. Their bound for the mixing distribution is of order $\{\log\log(1/\varepsilon)\}^{-1/2}$ in $W_1$ for a general shared covariance, and, as their proof shows, of order $L_\varepsilon^{-1/2}$ in $W_1$ when the covariance is a multiple of the identity (see Appendix~\ref{app:unknown-compensation}). Theorem~\ref{thm:unknown-global} gives the order $L_\varepsilon^{-1/2}$ for every shared covariance, and in the stronger metric $\Wp$; the $W_1$ order then follows from $W_1\le\Wp$ (Lemma~\ref{lem:orlicz-basic}). Notice that the two errors live on different scales. A covariance error of order $L_\varepsilon^{-1}$ corresponds to Gaussian displacements of order $L_\varepsilon^{-1/2}$, which is also the scale at which a cluster of fitted atoms can absorb a covariance error (Proposition~\ref{prop:unknown-obstruction}). By Corollary~\ref{cor:unknown-global-minimax} below, both orders are sharp for $d=1$.

The proof of Theorem~\ref{thm:unknown-global} reduces the problem to a common covariance, in three steps. Write $E:=\Sigma-\Sigma'=E_+-E_-$ for the decomposition of $E$ into its positive and negative spectral parts. First, the covariance bound makes $\|E\|_{\rm op}$ small, so that the matrix $\underline\Sigma:=\Sigma-E_+=\Sigma'-E_-$ is positive definite. The two mixture densities then have the common covariance $\underline\Sigma$ and the latent distributions $G*N(0,E_+)$ and $H*N(0,E_-)$. Second, these latent distributions have unbounded support, so we replace each additional Gaussian by a Gauss--Hermite quadrature distribution matching its moments up to a degree of order $L_\varepsilon$. Third, the resulting compact proxies have bounded support, their displacement from $G$ and $H$ has sub-Gaussian norm of order $\|E\|_{\rm op}^{1/2}$, and the argument behind Theorem~\ref{thm:global} applies to them.

We now turn to the local targets. For $G_0$ as in~\eqref{eq:truth}, an isolated atom $\theta_i^0$ and $G\in\cM(\Theta)$, let
\[
 b_i(G):=\int_{V_i}(u-\theta_i^0)\,G(du),\qquad\Xi_i(G):=\int_{V_i}(u-\theta_i^0)(u-\theta_i^0)^\top\,G(du),
\]
so that $b_i(G)=M_i(G)\{\bar\theta_i(G)-\theta_i^0\}$ and $\operatorname{tr}\Xi_i(G)=M_i(G)R_i(G)^2$ when $M_i(G)>0$.

\begin{theorem}\label{thm:unknown-local}
There exist model constants $\varepsilon_0\in(0,e^{-e})$, $A\ge1$ and $c>0$ such that the following properties hold for every $G_0$ as in~\eqref{eq:truth}, every $\Sigma_0\in\mathcal S$, every $\varepsilon\in(0,\varepsilon_0]$, and every $(G,\Sigma)\in\mathcal T$ with $h(p_{G,\Sigma},p_{G_0,\Sigma_0})\le\varepsilon$:
\begin{enumerate}[label=(\alph*)]
\item $G(\cO_a)\le A\exp(-ca^2L_\varepsilon)$ for every $a>0$.
\item $|G(V_\cC)-G_0(\cC)|\le A\exp(-c\Delta_\cC^2L_\varepsilon)$ for every separated block $\cC$.
\item For every isolated atom $\theta_i^0$, with $\delta_i:=A\exp(-c\Delta_i^2L_\varepsilon)$,
\begin{equation}
\label{eqn:dung_moment_bound_unknown_variance}
 |M_i(G)-p_i^0|\le\delta_i,\qquad\|b_i(G)\|\le\delta_i,\qquad\bigl\|\Xi_i(G)+M_i(G)(\Sigma-\Sigma_0)\bigr\|_{\rm op}\le\delta_i.
\end{equation}
\item Let $\theta_i^0$ be an isolated atom with $\delta_i\le p_i^0/2$. Then $M_i(G)\ge p_i^0/2$,
\begin{align}
 \|\bar\theta_i(G)-\theta_i^0\|&\le\frac{2\delta_i}{p_i^0},&
 \Bigl\|\frac{\Xi_i(G)}{M_i(G)}+\Sigma-\Sigma_0\Bigr\|_{\rm op}&\le\frac{2\delta_i}{p_i^0},\label{eq:unknown-normalized}\\
 \lambda_{\max}(\Sigma-\Sigma_0)&\le\frac{2\delta_i}{p_i^0},&
 R_i(G)^2&\le d\|\Sigma-\Sigma_0\|_{\rm op}+\frac{2d\delta_i}{p_i^0}.\label{eq:unknown-one-sided}
\end{align}
\end{enumerate}
Moreover, $\|\Sigma-\Sigma_0\|_{\rm op}\le AL_\varepsilon^{-1}$ and $\Wp(G,G_0)\le AL_\varepsilon^{-1/2}$.
\end{theorem}

As in Theorem~\ref{thm:local}, the constants do not depend on the radius, the block or the isolated atom, so the bounds hold simultaneously for all of them. Statements~(a) and~(b), which bound targets~(i) and~(ii), are the same as for a known covariance, and so are the bounds in~(c) on targets~(iii) and~(iv). The reason is that the additional Gaussian displacements in the proof of Theorem~\ref{thm:unknown-global} are centered, so they do not affect masses and first moments. Their covariance matrices, however, enter the second moments, so the density error controls the second moment $\Xi_i(G)$ only after a covariance correction. The key point is that the two terms of the corrected moment cannot be bounded separately: for every unit vector $\xi\in\R^d$, the second bound in~\eqref{eq:unknown-normalized} gives
\[
 \Bigl|\frac{1}{M_i(G)}\int_{V_i}\{\xi^\top(u-\theta_i^0)\}^2\,G(du)+\xi^\top(\Sigma-\Sigma_0)\xi\Bigr|\le\frac{2\delta_i}{p_i^0},
\]
where the first term is nonnegative. Hence an overestimated covariance is controlled in every direction, which is the one-sided bound in~\eqref{eq:unknown-one-sided}, while an underestimated covariance can be balanced by a spread of the fitted mass around $\theta_i^0$. This argument does not require $\Sigma$ and $\Sigma_0$ to commute. In the scalar model, where $\Sigma=vI_d$ and $\Sigma_0=v_0I_d$, taking the trace in~\eqref{eq:unknown-normalized} gives
\begin{equation}\label{eq:unknown-scalar}
 \bigl|R_i(G)^2+d(v-v_0)\bigr|\le\frac{2d\delta_i}{p_i^0},
\end{equation}
so an underestimated variance allows the fitted mass to spread around $\theta_i^0$ while its center remains accurate. For the example of Section~\ref{sec:targets} with $d=1$ and equal fitted masses at $\theta_i^0\pm t$, the corrected moment $R_i(G)^2+v-v_0$ vanishes when $v=v_0-t^2$. Setting $\Sigma=\Sigma_0$ removes the correction and gives back the bounds of Theorem~\ref{thm:local}(c)--(d), with different constants.

Since $L_{n^{-\kappa}}\ge\kappa a_n$ for $\kappa\in(0,1]$ and all sufficiently large $n$ (see the proof of Corollary~\ref{cor:transfer}), the two theorems above apply, with $L_\varepsilon$ replaced by $\kappa a_n$, to any estimator $(\widetilde G_n,\widetilde\Sigma_n)$ of $(G_0,\Sigma_0)$, and to any posterior draw, whose density error is at most $n^{-\kappa}$. In particular, suppose that $h(p_{\widetilde G_n,\widetilde\Sigma_n},p_{G_0,\Sigma_0})\le n^{-\kappa}$ on an event $\cE_n$ with $P^n_{G_0,\Sigma_0}(\cE_n^c)\le\pi_n$, and let $\delta_{i,n}^{(\kappa)}:=A\exp(-c\kappa\Delta_i^2a_n)\le p_i^0/2$. Then, for all sufficiently large $n$,
\begin{equation}\label{eq:unknown-transfer}
 \begin{aligned}
 \E_{G_0,\Sigma_0}|M_i(\widetilde G_n)-p_i^0|&\le\delta_{i,n}^{(\kappa)}+\pi_n,&
 \E_{G_0,\Sigma_0}\|\bar\theta_i(\widetilde G_n)-\theta_i^0\|&\le\frac{2\delta_{i,n}^{(\kappa)}}{p_i^0}+D\pi_n,\\
 \E_{G_0,\Sigma_0}\|\widetilde\Sigma_n-\Sigma_0\|_{\rm op}&\le\frac{A}{\kappa a_n}+\lambda_+\pi_n,&
 \E_{G_0,\Sigma_0}R_i(\widetilde G_n)^2&\le\frac{dA}{\kappa a_n}+\frac{2d\delta_{i,n}^{(\kappa)}}{p_i^0}+D^2\pi_n,
 \end{aligned}
\end{equation}
where the center and the concentration are set to a fixed point of $\Theta$ and to $0$, respectively, when $M_i(\widetilde G_n)=0$. In words, a polynomially small failure probability $\pi_n$ is enough for near-polynomial errors in masses and centers, but does not improve the covariance and concentration errors beyond the logarithmic order of Theorem~\ref{thm:unknown-global}.

We conclude this subsection by showing that, without further structure, this order cannot be improved. To see this, let $d=1$ and consider a mixing distribution with an atom at $1$ and all other atoms in $[-1,-1/2]$. Replacing every atom by a centered cluster of atoms with variance $t$, and decreasing the noise variance by $t$, leaves the first two moments of the mixture density unchanged, since $\phi_{1-t}*N(0,t)=\phi_1$. If the clusters are Gauss--Hermite quadrature distributions matching many moments of $N(0,t)$, the mixture density changes only by a factorially small amount, while the fitted mass in the cell of the atom at $1$ has concentration exactly $t^{1/2}$. We call this phenomenon \emph{variance compensation}. The location space $[-2,2]$ below is larger than in Section~\ref{sec:lower}, so as to leave room for the clusters around the atoms near $-1$.

\begin{proposition}\label{prop:unknown-obstruction}
Let $d=1$, $\Theta=[-2,2]$ and $\mathcal S=[1/2,2]$. There exist a countably discrete $G_\star\in\cM(\Theta)$ with infinitely many atoms, mass $1/2$ at the atom $\theta_1^0=1$ and all other atoms in $[-1,-1/2]$, and pairs $(G_m,v_m)\in\mathcal T$, $m\ge3$, with each $G_m$ countably discrete with infinitely many atoms, such that, with $t_m:=(256m)^{-1}$ and a numerical constant $C$,
\[
 v_m=1-t_m,\qquad h(p_{G_m,v_m},p_{G_\star,1})\le C(C/m)^{m/2},\qquad W_1(G_m,G_\star)\ge\sqrt{t_m/12},
\]
and, for the cell $V_1=[1/4,2]$ of $\theta_1^0$ under $G_\star$,
\[
 M_1(G_m)=\frac12,\qquad\bar\theta_1(G_m)=1,\qquad R_1(G_m)^2=t_m.
\]
\end{proposition}

Notably, in Proposition~\ref{prop:unknown-obstruction}, the cell mass and center are recovered exactly, which isolates the difficulty of recovering the variance and the concentration. The density bound satisfies $-\log\{C(C/m)^{m/2}\}=\frac12m\log m-O(m)$, while $|v_m-1|=R_1(G_m)^2=(256m)^{-1}$. Therefore, for every sufficiently small $\varepsilon$, choosing $m$ of order $L_\varepsilon$ gives a pair at density error at most $\varepsilon$ whose variance error and squared concentration are of order $L_\varepsilon^{-1}$, and whose $W_1$ distance to $G_\star$ is of order $L_\varepsilon^{-1/2}$. Hence neither the variance error nor the squared concentration can be bounded by $e^{-cL_\varepsilon}$ from density closeness alone, and the orders of Theorem~\ref{thm:unknown-global} cannot be improved for the variance and for $W_1$. Appendix~\ref{app:unknown-compensation} also shows that the logarithmic factor in the corresponding inverse modulus cannot be removed. This construction is consistent with Theorem~\ref{thm:unknown-local}, since the corrected moment $R_1(G_m)^2+v_m-1$ is exactly zero. Moreover, the alternatives split the atom of $G_\star$ at $1$ into a cluster. Proposition~\ref{prop:unknown-obstruction} is therefore an obstruction for the inverse problem over $\mathcal T$, rather than a minimax lower bound over a class in which every true mixing distribution has a single atom in a known window (compare Section~\ref{sec:unknown-lower}).

\subsection{Covariance selection}\label{sec:unknown-selector}

A natural way to remove the compensation is suggested by the one-sided bound in~\eqref{eq:unknown-one-sided}: among all parameters whose mixture density is close to the data, choose one with the largest covariance trace. To turn this idea into an estimator, we use the Gaussian kernel density \emph{pilot}
\begin{equation}\label{eq:unknown-pilot}
 \widetilde p_n(x):=\frac1n\sum_{j=1}^n\phi_{b_n^2I_d}(x-X_j),\qquad b_n:=n^{-1/(d+4)},\qquad r_n^+:=n^{-1/\{2(d+4)\}},
\end{equation}
where $b_n$ is a smoothing bandwidth rather than an estimate of the shared covariance, and $r_n^+$ is the radius of a density confidence set.

\begin{proposition}\label{prop:unknown-pilot}
There is a model constant $C_5$ such that, with $\cE_n^+:=\{h(\widetilde p_n,p_{G_0,\Sigma_0})\le r_n^+\}$,
\[
 \sup_{(G_0,\Sigma_0)\in\mathcal T}\E_{G_0,\Sigma_0}h^2(\widetilde p_n,p_{G_0,\Sigma_0})\le C_5n^{-2/(d+4)},\qquad
 \sup_{(G_0,\Sigma_0)\in\mathcal T}P^n_{G_0,\Sigma_0}\{(\cE_n^+)^c\}\le C_5n^{-1/(d+4)}.
\]
\end{proposition}

We define the \emph{density confidence set} and the \emph{trace selector}
\begin{equation}\label{eq:unknown-selector}
 \widehat{\mathcal T}_n:=\bigl\{(G,\Sigma)\in\mathcal T:h(p_{G,\Sigma},\widetilde p_n)\le r_n^+\bigr\},\qquad
 (\widehat G_n^+,\widehat\Sigma_n^+)\in\arg\max_{(G,\Sigma)\in\widehat{\mathcal T}_n}\operatorname{tr}\Sigma,
\end{equation}
with a fixed pair in $\mathcal T$ when $\widehat{\mathcal T}_n$ is empty. In the scalar model, the maximization is over the pairs $(G,vI_d)\in\widehat{\mathcal T}_n$, and $\widehat v_n^+$ denotes the selected variance. The set $\widehat{\mathcal T}_n$ is compact, and a measurable maximizer exists (Lemma~\ref{lem:unknown-measurable}). Both operations in~\eqref{eq:unknown-selector} are needed: maximizing the trace over all of $\mathcal T$ would simply select $\lambda_+I_d$, while an arbitrary element of $\widehat{\mathcal T}_n$ satisfies the bounds of Theorem~\ref{thm:unknown-local} but may be one of the compensating pairs of Proposition~\ref{prop:unknown-obstruction}.

\begin{theorem}\label{thm:unknown-selector}
There exist model constants $A$, $c$ and $C_6$ such that, for all sufficiently large $n$, the following properties hold:
\begin{enumerate}[label=(\alph*)]
\item On $\cE_n^+$, $h(p_{\widehat G_n^+,\widehat\Sigma_n^+},p_{G_0,\Sigma_0})\le2r_n^+$ and $\operatorname{tr}(\widehat\Sigma_n^+-\Sigma_0)\ge0$. Moreover,
\[
 \sup_{(G_0,\Sigma_0)\in\mathcal T}\E_{G_0,\Sigma_0}\Wp(\widehat G_n^+,G_0)\le C_6a_n^{-1/2},\qquad
 \sup_{(G_0,\Sigma_0)\in\mathcal T}\E_{G_0,\Sigma_0}\|\widehat\Sigma_n^+-\Sigma_0\|_{\rm op}\le C_6a_n^{-1}.
\]
\item Let $G_0$ be as in~\eqref{eq:truth}, let $\theta_i^0$ be an isolated atom, and let $\delta_{i,n}:=A\exp(-c\Delta_i^2a_n)$. Then, on $\cE_n^+$,
\[
 \int_{V_i}\|u-\theta_i^0\|^2\,\widehat G_n^+(du)\le d\,\delta_{i,n}
\]
and, if moreover $\delta_{i,n}\le p_i^0/2$,
\[
 |M_i(\widehat G_n^+)-p_i^0|\le\delta_{i,n},\qquad
 \|\bar\theta_i(\widehat G_n^+)-\theta_i^0\|\le\frac{2\delta_{i,n}}{p_i^0},\qquad
 \|\widehat\Sigma_n^+-\Sigma_0\|_{\rm op}+R_i(\widehat G_n^+)^2\le\frac{4d\,\delta_{i,n}}{p_i^0}.
\]
\end{enumerate}
In the scalar model, the same holds with $\|\widehat\Sigma_n^+-\Sigma_0\|_{\rm op}$ replaced by $|\widehat v_n^+-v_0|$.
\end{theorem}

The constants in part~(b) do not depend on the isolated atom, so the bounds hold simultaneously for all isolated atoms and, as in Remark~\ref{rem:varying}, also apply to gaps and weights that depend on $n$. For fixed positive lower bounds on the gap and on the weight of $\theta_i^0$, they give expected cell mass, center, covariance and concentration errors of order $e^{-ca_n}$, uniformly over all $(G_0,\Sigma_0)$ satisfying these lower bounds. Here, as in~\eqref{eq:unknown-transfer}, the center and the concentration are set to a fixed point of $\Theta$ and to $0$ when the cell has no fitted mass. As in Theorem~\ref{thm:local}(d), the bound on the second moment also controls individual fitted atoms: every atom of $\widehat G_n^+$ in $V_i$ with weight at least $w$ lies within distance $(d\delta_{i,n}/w)^{1/2}$ of $\theta_i^0$. Notably, our selector uses neither the location, nor the weight, nor the gap of an isolated atom, and does not even assume that such an atom exists; without isolation, it keeps the logarithmic guarantees of part~(a), while any isolated atom gives the near-polynomial covariance and concentration guarantees of part~(b). Going back to Example~\ref{ex:running} with an unknown variance, either of the atoms at $-3$ and $-2$ supplies a fixed gap and weight, so the variance, the centers and concentrations of the two cells, and the block mass $G_0(\cC_+)$ are all recovered at near-polynomial rates. Since these two atoms are only at distance $1$, however, the rates for the variance and for these two cells are not yet visible in the simulation of Appendix~\ref{app:numerics-selector}, for sample sizes up to about $10^6$.

To see why maximizing the trace is enough, write $E:=\widehat\Sigma_n^+-\Sigma_0$ and $\delta_i':=2\delta_{i,n}/p_i^0$. On $\cE_n^+$ the true pair belongs to $\widehat{\mathcal T}_n$, so $\operatorname{tr}E\ge0$, while Theorem~\ref{thm:unknown-local}(d) gives $\lambda_{\max}(E)\le\delta_i'$. Since the eigenvalues of $E$ have a nonnegative sum, the smallest one is at least $-(d-1)\delta_i'$, so $\|E\|_{\rm op}\le d\delta_i'$. Taking the trace in~\eqref{eq:unknown-normalized} then gives $0\le R_i(\widehat G_n^+)^2\le d\delta_i'-\operatorname{tr}E\le d\delta_i'$. Thus trace maximization suffices, even though the selected and the true covariance matrices need not be ordered; in the scalar model, the argument is even simpler, since both $R_i(\widehat G_n^+)^2$ and $d(\widehat v_n^+-v_0)$ are nonnegative in~\eqref{eq:unknown-scalar}.

\begin{remark}\label{rem:unknown-approx}
An error in the maximization of the trace can be quantified. Let $(\check G_n,\check\Sigma_n)\in\widehat{\mathcal T}_n$ be measurable and such that $\operatorname{tr}\check\Sigma_n\ge\sup_{(G,\Sigma)\in\widehat{\mathcal T}_n}\operatorname{tr}\Sigma-\zeta_n$ for some $\zeta_n\ge0$. Then, on $\cE_n^+$, the mass and center bounds of Theorem~\ref{thm:unknown-selector}(b) hold for $\check G_n$, since they only use feasibility, while $\int_{V_i}\|u-\theta_i^0\|^2\,\check G_n(du)\le d\delta_{i,n}+\zeta_n$ and, if $\delta_{i,n}\le p_i^0/2$, $\|\check\Sigma_n-\Sigma_0\|_{\rm op}+R_i(\check G_n)^2\le4d\delta_{i,n}/p_i^0+2\zeta_n$. In words, the optimization error enters the covariance error and the squared concentration additively.
\end{remark}

We next explain how to compute the selector. In the scalar model, it reduces to a search over one variable whose steps are convex programs. For $v\in[\lambda_-,\lambda_+]$, let
\[
 \varphi_n(v):=\min_{G\in\cM(\Theta)}h(p_{G,vI_d},\widetilde p_n).
\]
Then $\widehat v_n^+=\max\{v:\varphi_n(v)\le r_n^+\}$, and $\widehat G_n^+$ can be any measurable choice of minimizer at $v=\widehat v_n^+$. For fixed $v$, we have $h^2(p_{G,vI_d},\widetilde p_n)=1-\int(\widetilde p_n\,p_{G,vI_d})^{1/2}$, and the affinity $\int(\widetilde p_n\,p_{G,vI_d})^{1/2}$ is concave in $G$, because $p_{G,vI_d}$ is linear in $G$ and the square root is concave. Each value of $\varphi_n$ is therefore the value of a convex program over $\cM(\Theta)$. Its optimality condition has the same form as that of the NPMLE \citep{Lindsay1983}, so the vertex-direction and constrained Newton methods used to compute the NPMLE \citep{Wang2007} apply. Lemma~\ref{lem:unknown-grid} in Appendix~\ref{app:unknown-computation} shows that a grid search over $[\lambda_-,\lambda_+]$ with mesh at most $r_n^+$, combined with a slightly larger radius, preserves the conclusions of Theorem~\ref{thm:unknown-selector}. For a full covariance matrix and $d\ge2$, the search is over the $d(d+1)/2$-dimensional set $\mathcal S$, and an efficient search over this set is left open.

The radius $r_n^+$ accommodates the bias of the pilot, which is of order $b_n^2$, and is much larger than the density error at moderate sample sizes. In fact, in the simulation of Appendix~\ref{app:numerics-selector}, a pair with variance equal to the upper bound $\lambda_+$ belongs to $\widehat{\mathcal T}_n$ in every sample, for all sample sizes up to about $10^6$. A fixed bandwidth removes this bias, since the mean of the pilot is then a smoothed model density. For fixed $b\in(0,1]$ and a radius $r_n^b$, let
\begin{equation}\label{eq:unknown-smoothed-set}
 \widetilde p_n^{\,b}(x):=\frac1n\sum_{j=1}^n\phi_{b^2I_d}(x-X_j),\qquad
 \widehat{\mathcal T}_n^{\,b}:=\bigl\{(G,\Sigma)\in\mathcal T:h(p_{G,\Sigma+b^2I_d},\widetilde p_n^{\,b})\le r_n^b\bigr\}.
\end{equation}
Since $\E\widetilde p_n^{\,b}=p_{G_0,\Sigma_0+b^2I_d}$, the true pair belongs to $\widehat{\mathcal T}_n^{\,b}$ as soon as the pilot is within distance $r_n^b$ of its mean.

\begin{proposition}\label{prop:unknown-smoothed}
Fix $b\in(0,1]$. There is a constant $C_b$, depending only on $d$, $R$, $\lambda_+$ and $b$, such that
\[
 \sup_{(G_0,\Sigma_0)\in\mathcal T}\E_{G_0,\Sigma_0}h^2(\widetilde p_n^{\,b},p_{G_0,\Sigma_0+b^2I_d})\le C_b/n.
\]
Let $r_n^b=c_rn^{-\gamma}$ with fixed $c_r>0$ and $0<\gamma<1/2$, and let $(\widehat G_n^{\,b},\widehat\Sigma_n^{\,b})$ be a measurable maximizer of $\operatorname{tr}\Sigma$ over $\widehat{\mathcal T}_n^{\,b}$, with a fixed pair when $\widehat{\mathcal T}_n^{\,b}$ is empty. Then the event $\cE_n^b:=\{h(\widetilde p_n^{\,b},p_{G_0,\Sigma_0+b^2I_d})\le r_n^b\}$ satisfies $\sup_{\mathcal T}P^n_{G_0,\Sigma_0}\{(\cE_n^b)^c\}\le C_bc_r^{-2}n^{2\gamma-1}$. Moreover, the conclusions of Theorem~\ref{thm:unknown-selector} hold for this selector, on $\cE_n^b$ in place of $\cE_n^+$, with the density bound in~(a) read as $h(p_{\widehat G_n^{\,b},\widehat\Sigma_n^{\,b}+b^2I_d},p_{G_0,\Sigma_0+b^2I_d})\le2r_n^b$, and with constants depending also on $b$, $c_r$ and $\gamma$.
\end{proposition}

The rates of Theorem~\ref{thm:unknown-selector} are unchanged in order, since they depend on the radius only through its logarithm, although the constants, including the one in the exponent, depend on $b$; the gain is in the size of the confidence set at a given sample size. The computation above applies to $\widehat{\mathcal T}_n^{\,b}$, with $p_{G,vI_d}$ replaced by $p_{G,(v+b^2)I_d}$. In the simulation of Appendix~\ref{app:numerics-selector}, the smoothed selector recovers the variance and the concentration around a well-separated isolated atom, whereas the NPMLE computed jointly over $G$ and $v$ underestimates the variance and spreads its fitted mass around the atom, as Proposition~\ref{prop:unknown-obstruction} allows.

\subsection{Lower bounds for an unknown variance}\label{sec:unknown-lower}

The local comparisons above refer to cells defined by the unknown true support. As in Section~\ref{sec:lower}, minimax statements require a window fixed in advance, and we work with $d=1$ and the geometry of~\eqref{eq:multi-geometry}, namely $\Theta=[-1,2]$, $K=[-1,0]$, $A=[1,5/4]$, $s_0=9/8$ and $V=(1/2,2]$. Consider the class
\[
 \mathcal F_\Sigma:=\bigl\{(w\delta_s+(1-w)H,v):w\in[1/4,3/4],\ s\in A,\ H\in\cM(K),\ v\in[1/2,2]\bigr\},
\]
with targets $T_M(G,v):=w$, $T_\theta(G,v):=s$ and $T_v(G,v):=v$. We run the scalar selector over $\cM(\Theta)\times[1/2,2]$, which need not fit a single atom in $V$, and let $\widehat T_{M,n}^+:=\widehat G_n^+(V)$, let $\widehat T_{\theta,n}^+$ be the mean of $\widehat G_n^+$ conditional on $V$, with value $s_0$ when $\widehat G_n^+(V)=0$, and let $\widehat T_{v,n}^+:=\widehat v_n^+$. The concentration loss $\mathcal R_V(F,G)$ is defined as in Section~\ref{sec:lower}, with $T_\theta(G)$ replaced by the location $s$ of the atom of $G$ in $V$.

\begin{theorem}\label{thm:unknown-minimax}
There exist constants $0<c\le C<\infty$ such that, for all sufficiently large $n$ and for each $T\in\{T_M,T_\theta,T_v\}$, with $\widehat T_n^+$ the corresponding estimator among $\widehat T_{M,n}^+,\widehat T_{\theta,n}^+,\widehat T_{v,n}^+$,
\begin{align}
 e^{-Ca_n}
 &\le\inf_{\widetilde T_n}\sup_{(G,v)\in\mathcal F_\Sigma}\E_{G,v}|\widetilde T_n-T(G,v)|
 \le\sup_{(G,v)\in\mathcal F_\Sigma}\E_{G,v}|\widehat T_n^+-T(G,v)|\le e^{-ca_n},\label{eqn:dung_theorem_10_first_bound}\\
 e^{-Ca_n}
 &\le\inf_{\widetilde G_n}\sup_{(G,v)\in\mathcal F_\Sigma}\E_{G,v}\mathcal R_V(\widetilde G_n,G)
 \le\sup_{(G,v)\in\mathcal F_\Sigma}\E_{G,v}\mathcal R_V(\widehat G_n^+,G)\le e^{-ca_n}\label{eqn:dung_theorem_10_second_bound}.
\end{align}
The lower bound for $T_v$ holds on a fixed submodel in which $w=1/2$ and $s=1$ are known.
\end{theorem}

The mass, location and concentration lower bounds follow from Theorem~\ref{thm:minimax}, since, with $d=1$ and $\Sigma=1$, its classes $\mathcal F_M(\delta_{s_0};\mathcal H)$ and $\mathcal F_\theta(\mathcal H)$ are contained in $\mathcal F_\Sigma$ with $v=1$. The variance lower bound requires a different perturbation, which leaves the target atom untouched: the shared variance is increased slightly, and only the remote nuisance distribution is modified, so as to cancel finitely many moments of the mixture density. Polynomial interpolation realizes a backward heat operator on these moments, and a reserve of positive nuisance mass keeps the perturbed measure nonnegative. This leads to our next result.

\begin{proposition}\label{prop:unknown-fixed-variance}
There is a countably discrete $G_0^v$ with infinitely many atoms, mass $1/2$ at $1$ and all other atoms in $K=[-1,0]$, with the following property. For every sufficiently small $\varepsilon>0$, there is $(G_\varepsilon,v_\varepsilon)\in\mathcal F_\Sigma$, with the same atom at $1$ and the same weight $1/2$, such that
\[
 h(p_{G_\varepsilon,v_\varepsilon},p_{G_0^v,1})\le\varepsilon,\qquad v_\varepsilon-1\ge\exp(-CL_\varepsilon)
\]
for a numerical constant $C$. The pairs $(G_\varepsilon,v_\varepsilon)$ can be chosen from a single countable family that does not depend on $\varepsilon$.
\end{proposition}

Without an isolated atom in a known window, the compensating alternatives of Proposition~\ref{prop:unknown-obstruction} are admissible, and only the global orders remain.

\begin{corollary}\label{cor:unknown-global-minimax}
Let $d=1$, $\Theta=[-2,2]$ and $\mathcal S=[1/2,2]$. The minimax expected variance error over $\mathcal T$ is of order $a_n^{-1}$, and the minimax expected mixing distribution errors in $W_1$ and in $\Wp$ are of order $a_n^{-1/2}$. The selector~\eqref{eq:unknown-selector} attains these orders, and the lower bounds hold even when the true mixing distributions are restricted to be countably discrete with infinitely many atoms.
\end{corollary}

Interestingly, Theorem~\ref{thm:unknown-minimax} and Corollary~\ref{cor:unknown-global-minimax} describe two fundamentally different classes. When every true mixing distribution has an isolated atom in a known window, the variance can be estimated at a near-polynomial rate, although the nuisance distribution is unrestricted and may have infinitely many atoms. Without such an atom, a change of variance can be concealed by splitting the target atom into a cluster. This is also why Theorem~\ref{thm:unknown-local} applies to every fitted pair whose density is close to the true density, while the concentration bound of Theorem~\ref{thm:unknown-selector} requires covariance selection.
\endgroup


\section{Discussion}\label{sec:discussion}

We studied the estimation of local features of the mixing distribution in infinite Gaussian location mixtures with known covariance. Global recovery of the mixing distribution is logarithmically slow in this setting, but we showed that the mass placed away from the true support, the mass of a separated block of atoms, and the mass, center and concentration around an isolated atom are estimable at near-polynomial rates of order $\exp\{-c\log n/\log\log n\}$. The key ingredient is a global inverse bound for the sub-Gaussian Orlicz--Wasserstein distance $\Wp$, sharp in all dimensions, combined with the observation that $\Wp$ is significantly more sensitive to long-range displacements of small amounts of mass than $W_p$. Since the resulting local inverse bounds are deterministic, they apply to any estimator with a polynomial Hellinger rate; as applications, we studied the cases of the NPMLE and of DP mixture posteriors. Matching lower bounds show that the near-polynomial order cannot be improved to a polynomial one in general, the obstruction coming from an unrestricted nuisance part of the mixing distribution.

\textcolor{black}{When the covariance matrix is unknown but shared across components, we showed that masses and centers keep their near-polynomial rates, while the concentration around an isolated atom requires the trace selector, whose rates are sharp for $d=1$. Two open problems are the efficient computation of this selector for a full covariance matrix when $d\ge2$ and a direct analysis of the NPMLE computed jointly over the mixing distribution and the covariance. Beyond a shared covariance,} more flexible (e.g., location-scale) mixture structures could present significant additional difficulties due to global mixing-measure non-identifiability \citep{le2026partial}. Another open direction involves different kernel families, although this requires the development more general technical tools. This is because our arguments leverage specific properties of the Gaussian kernel, e.g., through Hermite identities, whose factorial growth determines the radius of the global inverse bound. For other supersmooth kernels, such as the Cauchy kernel, polynomial moments of the observations need not exist and a different route to a global bound would be needed. Instead, for ordinary smooth kernels, such as the Laplace kernel, global Wasserstein rates are polynomial \citep{Gao2016Posterior,BarilettoLeRinaldoHo2026}, which makes the extension of the Orlicz-Wasserstein-based route to local features an interesting open problem.

\clearpage
\appendix
\begin{center}
    {\LARGE\bfseries Appendix for\par}
    \vspace{0.6em}
    {\Large\bfseries
    Local Latent Recovery in Infinite Gaussian Mixtures:\\[0.3em]
    Sharp Near-Polynomial Rates\par}
\end{center}

\vspace{1.5em}
\section{Proofs for Section~\ref{sec:targets}}\label{app:targets}

\begin{proof}[Proof of Lemma~\ref{lem:orlicz-basic}]
The fact that $\Wp$ is a metric is shown by \citet{Sturm2011}. For the comparison with $W_p$, let $\gamma\in\Gamma(G,H)$ and let $\lambda>0$ be a feasible value for $\gamma$ in~\eqref{eq:psi2-orlicz-wasserstein}, so that $\int e^{X^2/\lambda^2}\,d\gamma\le2$ with $X=\|u-v\|$ where $(u,v) \sim \gamma$. 

For $p>0$, consider $f(t)=t^p e^{-t^2}$ for $t\ge 0$. Then $f'(t)=t^{p-1}e^{-t^2}(p-2t^2)$, which implies $f'(t)>0$ on $(0,\sqrt{p/2})$ and $f'(t)<0$ on
$(\sqrt{p/2},\infty)$. Hence in the interval \textcolor{black}{$[0,\infty)$}, $f$ \textcolor{black}{attains} its maximum value at $t = \sqrt{p/2}$, and $\sup_{t \geq 0}t^pe^{-t^2} = (p/(2e))^{p/2}$. It follows that $X^p\le\lambda^p(p/(2e))^{p/2}e^{X^2/\lambda^2}$, hence
\[
 W_p(G,H)\le\Bigl(\int X^p\,d\gamma\Bigr)^{1/p}\le 2^{1/p}\Bigl(\frac{p}{2e}\Bigr)^{1/2}\lambda\le\sqrt{\frac2e}\,\sqrt p\,\lambda\le\sqrt p\,\lambda.
\]
Taking the infimum over $\lambda$ and $\gamma$ gives $W_p(G,H)\le\sqrt p\,\Wp(G,H)$.

For the comparison with $W_\infty$, recall that
\[
W_\infty(G,H)=\inf_{\gamma\in\Gamma(G,H)}\|X\|_{L^\infty(\gamma)},
\qquad X(\theta,\vartheta)=\|\theta-\vartheta\|.
\] For $\eta>0$ we take $\gamma$ with $X\le W_\infty(G,H)+\eta$,  $\gamma$-almost surely, and $\lambda=(W_\infty(G,H)+\eta)/\sqrt{\log2}$. Then $\int\psi_2(X/\lambda)\,d\gamma\le e^{\log2}-1=1$, so $\Wp(G,H)\le\lambda = (W_\infty(G,H)+\eta)/\sqrt{\log2}$. \textcolor{black}{Letting} $\eta\downarrow0$, we obtain $W_{\psi_2}(G,H) \leq \textcolor{black}{(\log2)^{-1/2}}\cdot W_\infty(G,H)$. 

For the total variation bound, let $\delta=\TV(G,H)>0$ and let $\gamma$ be a maximal coupling, with $\gamma\{u\ne v\}=\delta$ where $(u,v) \sim \gamma$ \citep[Chapter~I]{Lindvall2002}. Since $X\le D$, for $\lambda^2=D^2/\log(1+1/\delta)$ we get $$\int\psi_2\left(\dfrac{X}{\lambda}\right)\,d\gamma\le\delta(e^{D^2/\lambda^2}-1)=1.$$
It follows that $W_{\psi_2}(G,H) \leq \frac{D}{\sqrt{\log(1+1/\delta)}}$. This completes the proof. 
\end{proof}

\begin{proof}[Proof of Lemma~\ref{lem:forced}]
$(a)$ For simplicity, we write $U_a=U_a(K)$. If $u\notin U_a$ and $v\in U_{2a}$, then by using triangle inequality, $\|u-v\|\ge\dist(v,K)-\dist(u,K)>a$. Hence
\[
 G_0(U_{2a})=\gamma(U_a\times U_{2a})+\gamma(U_a^c\times U_{2a})\le G(U_a)+\gamma\{\|u-v\|>a\}.
\]
If $u\in U_a$ and $v\in K$, then $\|u-v\|\ge\dist(u,K)>a$. Hence
\[
 G(U_a)=\gamma(U_a\times K)+\gamma\bigl(U_a\times(\Theta\setminus K)\bigr)\le\gamma\{\|u-v\|>a\}+G_0(\Theta\setminus K).
\]
$(b)$ Since $G_0(A\cup B) = \textcolor{black}{1}$, $\gamma(\Theta\times(A\cup B)) =1$ too. In addition,
\[
 G(U)-G_0(A)=\gamma(U\times A)+\gamma(U\times B)-\gamma(U\times A)-\gamma(U^c\times A)=\gamma(U\times B)-\gamma(U^c\times A).
\]
The sets $U\times B$ and $U^c\times A$ are disjoint and contained in $\{\|u-v\|\ge a\}$ by assumption, which proves the bound~\eqref{eqn:dung_bound_G_discrepancy}. 

Now let $\dist(A,B)\ge\Delta$ and $U=V_{A|B}$. If $x\in U$ and $y\in B$, then $\dist(x,A)\le\dist(x,B)\le\|x-y\|$; for every $z\in A$, $\Delta\le\|z-y\|\le\|z-x\|+\|x-y\|$, and taking the infimum over $z$ gives $\Delta\le\dist(x,A)+\|x-y\|\le2\|x-y\|$. If $x\notin U$ and $y\in A$, then $\dist(x,B)<\dist(x,A)\le\|x-y\|$, and the same argument with the roles of $A$ and $B$ exchanged gives $\Delta\le2\|x-y\|$. In both cases, the bound~\eqref{eqn:dung_bound_G_discrepancy} holds with $a = \Delta/2$. This proves the claims.
\end{proof}

\begin{proof}[Proof of Lemma~\ref{lem:tail}]
$(a)$ On the compact set $\Theta\times\Theta$, according to \citep[Theorem~4.1]{Villani2008}, there exists an optimal coupling $\gamma$ such that $W^p_p(G,H) = \int \|u-v\|^pd\gamma$. Using Markov's inequality gives $$\gamma\{\|u-v\|\ge a\}\le a^{-p}\int\|u-v\|^p\,d\gamma=(W_p/a)^p.$$

$(b)$ The hypothesis $w>\Wp(G,H)$ guarantees the existence of $\gamma_w\in\Gamma(G,H)$ and $\lambda<w$ such that $\int\psi_2(\|u-v\|/\lambda)\,d\gamma_w\le1$. As $\psi_2$ is increasing, it also follows that $\int\psi_2(\|u-v\|/w)\,d\gamma_w\le1$. For $b>0$, the integrand is at least $\psi_2(b/w)$ on $\{\|u-v\|\ge b\}$, so Markov's inequality gives $$\gamma_w\{\|u-v\|\ge b\}\le\dfrac{1}{\psi_2(b/w)}=\tau_b(w).$$
This \textcolor{black}{establishes} the desired results. 
\end{proof}

\begin{proof}[Proof of Proposition~\ref{prop:mass-control}]
From the definition of $S_0$, $G_0(\Theta\setminus S_0)=0$. Using Lemma~\ref{lem:forced}(a) with $K=S_0$, we have for every coupling $\gamma$$$G(\cO_a)\le\gamma\{\|u-v\|>a\}\le\gamma\{\|u-v\|\ge a\}.$$ Therefore by using Lemma~\ref{lem:tail}(a), we obtain 
\begin{equation}
\label{eqn:dung_prop_1_a_W_p_estimation}
    G(\cO_a) \leq (W_p(G,G_0)/a)^p. 
\end{equation}
In addition, Lemma~\ref{lem:tail}(b) gives $G(\cO_a)\le\tau_a(w)$ for every $w>\Wp(G,G_0)$; letting $w\downarrow\Wp(G,G_0)$ and using the continuity of $w\mapsto\tau_a(w)$ on $[0,\infty)$, we have 
\begin{equation}
\label{eqn:dung_prop_1_a_W_psi_estimation}
    G(\cO_a) \leq \tau_a(W_{\psi_2}(G,G_0))
\end{equation}
Combining the estimations~\eqref{eqn:dung_prop_1_a_W_p_estimation} and~\textcolor{black}{\eqref{eqn:dung_prop_1_a_W_psi_estimation}} leads to estimation~\eqref{eq:remote-control}. 

For estimation~\eqref{eq:block-control}, we apply Lemma~\ref{lem:forced}(b) with $A=\cC$, $B=\cA_0\setminus\cC$ and $U=V_\cC=V_{A|B}$, for which $G_0(A\cup B)=1$ and $a=\Delta_\cC/2$, and argue in the same way using Lemma~\ref{lem:tail}.

In the example~\eqref{eqn:dung_example_for_remote-control}, the set of \textcolor{black}{couplings} of $G$ and $G_0$ is \textcolor{black}{the} singleton $\Gamma(G,\delta_0) = \{G\otimes \delta_0\}$. Under $G\otimes \delta_0$, the mass $q$ corresponding to $\delta_0$ moves to $a$ while the rest does not move. Hence $W_p^p(G,G_0)=qa^p$, and $\lambda$ is feasible in problem~\eqref{eq:psi2-orlicz-wasserstein} if and only if $q(e^{a^2/\lambda^2}-1)\le1$, that is, $\lambda\ge a/\sqrt{\log(1+1/q)}$. It follows that $W_{\psi_2}(G,G_0) = \frac{a}{\sqrt{\log(1 +1/q)}}$. Furthermore, $\tau_a(\Wp(G,G_0))=\{(1+1/q)-1\}^{-1}=q$. Since $S_0=\{0\}$, $G(\cO_{a'})=q$ for $a'<a$, and the bounds $(W_p/a')^p=q(a/a')^p$ and $\tau_{a'}(\Wp)$ tend to $q$ as $a'\uparrow a$. It shows that the bound~\eqref{eq:remote-control} cannot improvable.

In the example in~\eqref{eqn:dung_example_for_block-control}, note that very coupling of $G_\eta$ and $G_0$ must deliver at least
$q$ units of mass from $\{a+\eta,2a\}$ to $0$, over distance
at least $a+\eta$. The coupling
\begin{equation}
\label{eqn:dung_prop_1_optimal_coupling}
\left(\frac12-q\right)\delta_{(0,0)}
+q\delta_{(a+\eta,0)}
+\frac12\delta_{(2a,2a)}
\end{equation}
attains this transport cost. Consequently, $W_p(G_\eta,G_0)=q^{1/p}(a+\eta)$. In addition, from the observation above, and the coupling~\eqref{eqn:dung_prop_1_optimal_coupling}, a radius $\lambda$ is feasible for the equation~\eqref{eq:psi2-orlicz-wasserstein} for some coupling exactly when
$q(e^{(a+\eta)^2/\lambda^2}-1)\le1$. Consequently, we have
\[
\Wp(G_\eta,G_0)
=\frac{a+\eta}{\sqrt{\log(1+1/q)}}.
\]
As $\eta\downarrow0$, the two upper bounds satisfy
\[
\left(\frac{2W_p(G_\eta,G_0)}{\Delta_\cC}\right)^p
=q\left(1+\frac{\eta}{a}\right)^p\longrightarrow q,
\]
and
\[
\tau_{\Delta_\cC/2}(\Wp(G_\eta,G_0))
=\left\{
(1+1/q)^{a^2/(a+\eta)^2}-1
\right\}^{-1}
\longrightarrow q.
\]
Thus both bounds in~\eqref{eq:block-control} can be approached
arbitrarily closely, which therefore demonstrates it sharpness. 
\end{proof}

\section{Proof of Theorem~\ref{thm:global}}\label{app:global}

In this section, we use the probabilists' Hermite polynomials $\He_k$, defined through the generating function $$\exp(tx-t^2/2)=\sum_{k\ge0}\He_k(x)t^k/k!.$$ They satisfy the orthogonality condition $\E[\He_j(Z)\He_l(Z)]=j!\,\one_{\{j=l\}}$ for $Z\sim N(0,1)$, and also $\He_k(x+y)=\sum_{j\le k}\binom kjy^{k-j}\He_j(x)$ \citep[Chapter~V]{Szego1975}. 

For a polynomial $P(u)=\sum_\alpha c_\alpha u^\alpha$ on $\R^d$ write $\|P\|_1=\sum_\alpha|c_\alpha|$. This norm is submultiplicative: $\|PQ\|_1\le\|P\|_1\|Q\|_1$.

\paragraph{Reduction.}
Let $T(\theta)=(\theta+R\one)/(2R)$ where $\one$ here is the $d$-dimension vector whose coordinates are 1's, which maps $[-R,R]^d$
onto $[0,1]^d$, and apply $T$ to the observations. For
$G'\in\cM([0,1]^d)$, write $q_{G'}=\phi_{\Sigma_1}*G'$, where
$\Sigma_1=\Sigma/(4R^2)$. If $X\sim p_G$, then $T(X)$ has
density $q_{T_\#G}$. By the change of variables $y=T(x)$, $h(q_{T_\#G},q_{T_\#H})=h(p_G,p_H).$
Let $\sigma^2=\lambda_+/(2R^2)$ and set
$B:=\sigma^2I_d-\Sigma_1\succeq \lambda_+I_d/(4R^2)$.
Adding an independent $N(0,B)$ vector to an observation with
density $q_{G'}$ yields the density
\[
\tilde p_{G'}(y)
=\int_{\mathbb R^d}q_{G'}(y-z)\phi_B(z)\,dz
=(\phi_{\sigma^2I_d}*G')(y).
\]
Adding independent noise is a Markov kernel, which does not increase Hellinger distance \citep[Chapter~2]{Tsybakov2009}, therefore
\begin{equation*}
    h(\tilde p_{T_\#G},\tilde p_{T_\#H})\le h(q_{T_\#G},q_{T_\#H}) = h(p_G,p_H).
\end{equation*}
In addition,  as $(T,T)_\#$ gives a bijection
between the two sets of couplings and
$\|T(\theta)-T(\vartheta)\|=\|\theta-\vartheta\|/(2R)$, we have $\Wp(G,H)=2R\,\Wp(T_\#G,T_\#H).$
To sum up, we have 
\begin{equation}
    \label{eq:reduction}
    h(\tilde p_{T_\#G},\tilde p_{T_\#H})\leq h(p_G,p_H), \quad \Wp(G,H)=2R\,\Wp(T_\#G,T_\#H).
\end{equation}
In this appendix, $C$ denotes constants that depend only on $d$ and $\sigma$, hence only on model constants, and may change from line to line.

\begin{lemma}[Observable moments]\label{lem:moments}
For all $G',H'\in\cM([0,1]^d)$ and all multi-indices $\alpha$,
\begin{equation}
\label{eqn:dung_lemma_4_conclusion}
    \left|\int u^\alpha\,d(G'-H')(u)\right|\le2\sqrt2\,h(\tilde p_{G'},\tilde p_{H'})\,(1+\sigma^2)^{|\alpha|/2}\sqrt{|\alpha|!}.
\end{equation}

\end{lemma}

\begin{proof}
For $k\ge0$ let $Q_k(x)=\sigma^k\He_k(x/\sigma)$, and $Q_\alpha(x)=\prod_rQ_{\alpha_r}(x_r)$. For $\theta\in[0,1]$ and $Z\sim N(0,1)$, the translation identity gives $$Q_k(\theta+\sigma Z)=\sum_{j\le k}\binom kj\theta^{k-j}\sigma^j\He_j(Z).$$ 
Thus, we have $\E Q_k(\theta+\sigma Z)=\theta^k$, and by orthogonality $\E[\He_j(Z)\He_l(Z)]=j!\,\one_{\{j=l\}}$, we have 
\begin{equation}
\label{eqn:dung_lemma_4_variance_of_Q_k}
    \E Q_k(\theta+\sigma Z)^2=\sum_{j\le k}\binom kj^2\theta^{2(k-j)}\sigma^{2j}j!\le k!\sum_{j\le k}\binom kj\sigma^{2j}=k!(1+\sigma^2)^k,
\end{equation}
using $\binom kj^2j!=\binom kj\,k!/(k-j)!\le k!\binom kj$ and $|\theta|\le1$. Under $\tilde p_{G'}$ the coordinates are conditionally independent given the latent location $G'$, so $\int Q_\alpha\tilde p_{G'}=\int u^\alpha\,dG'(u)$. Using similar argument to $H'$, we have 
\begin{equation*}
    \int u^\alpha\,d(G'-H')(u) = \int Q_{\alpha}(\tilde p_{G'}-\tilde p_{H'})\,dx. 
\end{equation*}
For densities $p,q$ and a function $F$, the Cauchy--Schwarz inequality and $(\sqrt p+\sqrt q)^2\le2(p+q)$ give
\begin{align*}
 \Bigl|\int Q_\alpha(\tilde p_{G'}-\tilde p_{H'})\,dx\Bigr|&\le\Bigl\{\int Q_\alpha^2\left(\sqrt{\tilde p_{G'}}+\sqrt{\tilde p_{H'}}\right)^2\,dx\Bigr\}^{1/2}\Bigl\{\int\left(\sqrt{\tilde p_{G'}}-\sqrt{\tilde p_{H'}}\right)^2\,dx\Bigr\}^{1/2}\\
 &\le2h(\tilde p_{G'},\tilde p_{H'})\Bigl\{\int Q_\alpha^2(\tilde p_{G'}+\tilde p_{H'})\,dx\Bigr\}^{1/2}.
\end{align*}
In addition, using the estimation~\eqref{eqn:dung_lemma_4_variance_of_Q_k}, we have 
\begin{equation}
    \int Q_\alpha^2\tilde p_{G'}\,dx\le\prod_r\alpha_r!(1+\sigma^2)^{\alpha_r}\le|\alpha|!(1+\sigma^2)^{|\alpha|}.
\end{equation} 
Therefore, we obtain~\eqref{eqn:dung_lemma_4_conclusion}, which concludes this proof. 
\end{proof}

\begin{lemma}[Polynomial observability]\label{lem:poly}
There are model constants $C$ and $A_P\ge1$ such that, for all $G,H\in\cM(\Theta)$ and every polynomial $P$ of degree at most $M$,
\begin{equation}
\label{eqn:dung_polynomial_hellinger_connection}
    \left|\int P\,d(G-H)\right|\le C\,h(p_G,p_H)\,\|P\|_1A_P^M\sqrt{M!}.
\end{equation}
\end{lemma}

\begin{proof}
Let $\tilde P=P\circ T^{-1}$, so that 
$$\int P\,d(G-H)=\int\tilde P\,d(T_\#G-T_\#H).$$ 
\textcolor{black}{Applying} Lemma~\ref{lem:moments} to each monomial of $\tilde P$ and \textcolor{black}{summing gives}
\begin{equation*}
    \left|\int P\,d(G-H)\right| \leq 2\sqrt2\,h(\tilde p_{T_\#G},\tilde p_{T_\#H})\|\tilde P\|_1\,(1+\sigma^2)^{M/2}\sqrt{M!}
\end{equation*}
Since $T^{-1}(u)=2Ru-R\one$ and $\|(2Ru_r-R)^k\|_1=(3R)^k$, submultiplicativity gives $\|\tilde P\|_1\le\max(1,3R)^M\|P\|_1$. Consequently, inequality~\eqref{eqn:dung_polynomial_hellinger_connection} holds, which completes our proof. 
\end{proof}

For $m\ge1$ and $\theta\in[0,1]^d$, let $K_1,\ldots,K_d$ be independent with $K_r\sim\mathrm{Binomial}(m,\theta_r)$, and let $Y=(K_1/m,\ldots,K_d/m)$. Write $B_mG'$ for the law of $Y$ when $\theta\sim G'$. This is the Bernstein operator viewed as a Markov kernel \citep{Lorentz1986}; $B_mG'$ is supported on the grid $\{0,1/m,\ldots,1\}^d$, whose diameter is $\sqrt d$. The $B_mG'$ indeed is an approximation of $G'$, as stated in the following Lemma. 

\begin{lemma}[Bernstein coupling]\label{lem:bern-coupling}
Let $C_d=(d^2+d/2)^{1/2}$. For every $G'\in\cM([0,1]^d)$, $\Wp(G',B_mG')\le C_dm^{-1/2}$.
\end{lemma}

\begin{proof}
Consider the coupling $(\theta,Y) \sim \gamma$ between $G'$ and $B_mG'$ constructed as above. By Hoeffding's inequality \citep{Hoeffding1963}, we have 
\begin{equation*}
    \Pr(\|Y-\theta\|>t)\leq \sum_{r=1}^d \Pr(|Y_r-\theta_r|>t\textcolor{black}{/\sqrt d}) \le2de^{-2mt^2/d}. 
\end{equation*}
Let $U=m\|Y-\theta\|^2$, so that $\Pr(U>s)\le2de^{-2s/d}$. For $0<b<2/d$,
\[
 \E e^{bU}=1+b\int_0^\infty e^{bs}\Pr(U>s)\,ds\le1+\frac{2db}{2/d-b}.
\]
With \textcolor{black}{$b=1/C_d^2$}, we have that the right side is at most $2$. Hence $$\E\psi_2\left(\dfrac{\|Y-\theta\|}{C_dm^{-1/2}}\right)\le1.$$
This implies that $\Wp(G',B_mG')\le C_dm^{-1/2}$, which proves the claim. 
\end{proof}

\begin{lemma}[Bernstein images]\label{lem:bern-tv}
There is a constant $C$ such that, for all $G',H'\in\cM([0,1]^d)$ and $m\ge1$,
\[
 \TV(B_mG',B_mH')\le C\,h(\tilde p_{G'},\tilde p_{H'})\exp\{Cm\log(m+1)\}.
\]
\end{lemma}

\begin{proof}
For $j\in\{0,\ldots,m\}^d$, we consider the multivariate Bernstein basis polynomial 
$$b_j(\theta)=\prod_r\binom m{j_r}\theta_r^{j_r}(1-\theta_r)^{m-j_r}.$$
Then, we can check that $B_mG'(\{j/m\})=\int b_j\,dG'$. In one variable, we have 
\begin{equation*}
    \sum_{k=0}^m \left\|\binom mkx^k(1-x)^{m-k}\right\|_1 = \sum_{k=0}^m\binom mk \sum_{\ell = 0}^{m-k}\binom{m-k}{\ell} = \sum_{k=0}^m2^{m-k}\binom mk = 3^{m}. 
\end{equation*}
 By the product structure, $\sum_j\|b_j\|_1=3^{dm}$. Each $b_j$ has degree at most $dm$. Lemma~\ref{lem:moments} applied to each monomial gives
\[
 \TV(B_mG',B_mH')=\frac12\sum_j\Bigl|\int b_j\,d(G'-H')\Bigr|\le\sqrt2\,h(\tilde p_{G'},\tilde p_{H'})\,3^{dm}(1+\sigma^2)^{dm/2}\sqrt{(dm)!},
\]
and $(dm)!\le(dm)^{dm}$ gives the claim.
\end{proof}

\section{Proofs for Section~\ref{sec:main}}\label{app:local}
\begin{proof}[Proof of Theorem~\ref{thm:global}]
Let $G'=T_\#G$, $H'=T_\#H$ and $\delta_m=\TV(B_mG',B_mH')$. By the triangle inequality, Lemma~\ref{lem:bern-coupling}, and the last bound of Lemma~\ref{lem:orlicz-basic}, whose proof applies to measures on any compact set with $D$ replaced by its diameter, here at most $\sqrt d$,
\begin{align*}
    \Wp(G',H') &\leq \Wp(G',B_mG') + \Wp(H',B_mH') +\Wp(B_mG',B_mH')\\ &\le\frac{2C_d}{\sqrt m}+\frac{\sqrt d}{\sqrt{\log(1+1/\delta_m)}}.
\end{align*}
Let $L=\log(1/\varepsilon)$ and $\ell=\log L$. By Lemma~\ref{lem:bern-tv} and inequality~\eqref{eq:reduction}, $\delta_m\le C\exp\{-L+Cm\log(m+1)\}$. Let $m=\lfloor c_0L/\ell\rfloor$ with $c_0\le1/(4C)$. For $L$ sufficiently large, $m\ge1$, $m+1\le L$, hence $Cm\log(m+1)\le Cc_0L\le L/4$, and $\delta_m\le Ce^{-3L/4}\le e^{-L/2}$. Then $\log(1+1/\delta_m)\ge L/2$ and $m\ge c_0L/(2\ell)$, so that
\[
 \Wp(G',H')\le C\Bigl(\frac{\ell}{L}\Bigr)^{1/2}+C L^{-1/2}\le C\Bigl(\frac{\ell}{L}\Bigr)^{1/2}=CL_\varepsilon^{-1/2}.
\]
The requirement on $L$ holds for $\varepsilon\le\varepsilon_0$, a model constant, which we take below $e^{-e}$. The identity in~\eqref{eq:reduction} completes the proof, with $C_1=2RC$. If $h(p_G,p_H)=0$, then $G=H$ and there is nothing to prove.
\end{proof}

\begin{lemma}[Polynomial localizer]\label{lem:localizer}
There are a numerical constant $c_S>0$ and a model constant $B_S\ge1$ such that, for every $\theta_0\in\Theta$, $0<r\leq D/2$ and integer $m\ge1$, there is a polynomial $S$ of degree at most $2m$ with $0\le S\le1$ on $\Theta$, $\|S\|_1\le B_S^m$, and
\begin{equation}
 \label{eqn:dung_lemma_8_comparason}  
 \sup_{\theta\in B(\theta_0,r)}|1-S(\theta)|\le e^{-\kappa m},\qquad\sup_{\theta\in\Theta,\,\|\theta-\theta_0\|\ge2r}S(\theta)\le e^{-\kappa m},\qquad\kappa=c_Sr^2/D^2.
\end{equation}

\end{lemma}

\begin{proof}
Let $z(\theta)=\|\theta-\theta_0\|^2/D^2\in[0,1]$ for $\theta\in\Theta$, $a=r^2/D^2$, then $0 < a\leq 1/4$. For $\theta \in \Theta$, let $K\sim\mathrm{Binomial}(m,z(\theta))$, and define the polynomial $S$ as 
\begin{equation*}
    S(\theta) = {\Pr}_{z(\theta)}\{K\le\textcolor{black}{\lfloor2ma\rfloor}\} = \sum_{k\le\textcolor{black}{\lfloor2ma\rfloor}}\binom mkz(\theta)^k(1-z(\theta))^{m-k}
\end{equation*}
Then $S(\theta)$ is a polynomial of degree at most $2m$ with values in $[0,1]$ whenever $|z(\theta)|\leq 1$. If $z(\theta)\le a$, using Markov inequality gives 
\begin{align*}
    1-S(\theta) &= {\Pr}_{z(\theta)}\{K>\textcolor{black}{2ma}\}\le 2^{\textcolor{black}{-2ma}}\mathbb E_{z(\theta)}2^K\\
    &= 2^{\textcolor{black}{-2ma}} (1+z(\theta))^{m}\le\exp\{-(\textcolor{black}{2\log2-1})ma\},
\end{align*} 
where the last inequality uses the facts that $z(\theta) \leq a$ and $1+z\leq e^z$. If $z(\theta)\ge4a$, we also use the Markov inequality to obtain 
\begin{align*}
    S(\theta) &\leq{\Pr}_{z(\theta)}\{K\leq\textcolor{black}{2ma}\} \leq 2^{\textcolor{black}{2ma}} \mathbb E_{z(\theta)}2^{-K}\\
    &=2^{\textcolor{black}{2ma}}(1-z/2)^m\le\exp\{-(\textcolor{black}{2-2\log2})ma\}.
\end{align*}
Here the last step uses $z(\theta) \geq 4a$ and the fact that $1-z/2 \leq e^{-z/2}$. Let \textcolor{black}{$c_S=\min\{2\log2-1,2-2\log2\}=2\log2-1$}, then $c_S > 0$ and we obtain the estimation~\eqref{eqn:dung_lemma_8_comparason}. Finally $\|z\|_1\le d(1+R)^2/D^2$ and $\|1-z\|_1\le1+d(1+R)^2/D^2$, so \begin{equation*}
    \|S\|_1\le(\|z\|_1+\|1-z\|_1)^m \leq (1+2d(1+R)^2/D^2)^m=:B_S^m. 
\end{equation*}
\end{proof}

\begin{lemma}[Localized moments]\label{lem:localized}
There are model constants $\varepsilon_0\in(0,e^{-e})$, $A_\ell$ and $c_\ell$ with the following property. Let $\theta_0\in\Theta$, $p\in(0,1]$, \textcolor{black}{$0<r\le D/2$}, and $G_0=p\,\delta_{\theta_0}+(1-p)H$ with $H\in\cM(\Theta)$ and $H\{\theta:\|\theta-\theta_0\|<2r\}=0$. Let $U\subseteq\Theta$ be a Borel set with $B(\theta_0,2r)\subseteq U$ and $\dist(u,\supp G_0)>r$ for all $u\in U\setminus B(\theta_0,r)$. Then, for every $G\in\cM(\Theta)$ with $h(p_G,p_{G_0})\le\varepsilon\le\varepsilon_0$, we have
\[
 \max_{|\alpha|\le2}\left|\int_U(u-\theta_0)^\alpha\,G(du)-p\one_{\{\alpha=0\}}\right|\le A_\ell\exp(-c_\ell r^2L_\varepsilon).
\]
\end{lemma}

\begin{proof}
Fix $|\alpha|\le2$. Let $f(u)=(u-\theta_0)^\alpha$, so $|f|\le D_2:=\max(1,D_0)^2$ on $\Theta$ and $f(\theta_0)=\one_{\{\alpha=0\}}$. Let $S$ be the polynomial constructed in Lemma~\ref{lem:localizer} and $P=fS$. Then
\begin{equation}
\label{eqn:dung_lemma_9_f_discrepancy_decomposition}
\int_Uf\,dG-p\one_{\{\alpha=0\}}=\underbrace{\int P\,d(G-G_0)}_{\text{first term}}+\underbrace{\Bigl\{\int_Uf\,dG-\int P\,dG\Bigr\}}_{\text{second term}}+\underbrace{\Bigl\{\int P\,dG_0-p\one_{\{\alpha=0\}}\Bigr\}}_{\text{third term}}.
\end{equation}
Now we evaluate each term in the right hand side of the decomposition~\eqref{eqn:dung_lemma_9_f_discrepancy_decomposition}. 

\emph{First term.} Recall from Lemma~\ref{lem:localizer} that $S$ has degree at most $2m$ and $\|S\|_1\le B_S^m$, thus for $P = fS$, we have $\deg(P) \leq 2m+2$ and by submultiplicative property, $$\|P\|_1\le \|f\|_1B_S^m\leq CB_S^m.$$ Lemma~\ref{lem:poly} and $(2m+2)!\le(2m+2)^{2m+2}$ give 
$$\left|\int P\,d(G-G_0)\right|\le C_\ell'\varepsilon\exp\{C_\ell'm\log(m+1)\},$$
where \textcolor{black}{$C_\ell'$} is a model constant, and without loss of generality, we can suppose that \textcolor{black}{$C_\ell'>1$}. 

\emph{Second term.} The second term exactly equals to $$\int_Uf\,dG-\int P\,dG = \int_{B(\theta_0,r)}f(1-S)\,dG + \int_{U\setminus B(\theta_0,r)}f(1-S)\,dG-\int_{\Theta\setminus U}fS\,dG.$$ 
From the construction of $S$, on $B(\theta_0,r)$, $|1-S|\le e^{-\kappa m}$; on $U\setminus B(\theta_0,r)$, $|1-S|\le1$; and $\Theta\setminus U$ is contained in $\{\|\theta-\theta_0\|>2r\}$, where $S\le e^{-\kappa m}$. Since $U\setminus B(\theta_0,r)\subseteq U_r(\supp G_0)$, Lemma~\ref{lem:forced}(a) with $K=\supp G_0$, Lemma~\ref{lem:tail}(b) and Theorem~\ref{thm:global} give $$G(U\setminus B(\theta_0,r))\le\min\{1,\tau_r(C_1L_\varepsilon^{-1/2})\}\le e\exp(-r^2L_\varepsilon/C_1^2),$$ where the last inequality holds due to the fact that $\min\{1,(e^x-1)^{-1}\}\le e^{1-x}$ for $x>0$ and the monotonicity of $w\mapsto\tau_r(w)$. Hence we can bound the second term as 
\begin{align*}
    \left|\int_Uf\,dG-\int P\,dG\right| &\leq \textcolor{black}{D_2}e^{-\kappa m} + \textcolor{black}{D_2}e\exp(-r^2L_\varepsilon/C_1^2) + \textcolor{black}{D_2}e^{-\kappa m} \\
    &\leq D_2\{2e^{-\kappa m}+e\exp(-r^2L_\varepsilon/C_1^2)\}.
\end{align*}

\emph{Third term.} The third term can be expressed as $$\int P\,dG_0=pf(\theta_0)S(\theta_0)+(1-p)\int fS\,dH,$$ 
where $H$ is concentrated on $\{\|\theta-\theta_0\|\ge2r\}$. As $|S| \leq e^{-\kappa m}$ in $\{\|\theta-\theta_0\|\ge2r\}$, we can bound the third term as 
\begin{equation*}
     \left|\int P\,dG_0\mathbin{\textcolor{black}{-}}\textcolor{black}{p\one_{\{\alpha=0\}}}\right| \leq pe^{-\kappa m} + D_2e^{-\kappa m} \le2D_2e^{-\kappa m}
\end{equation*}

\emph{Choice of $m$.} Set
$\kappa_0=(4C_\ell')^{-1}$ and
$m=\lfloor\kappa_0L_\varepsilon\rfloor$.
Choose $\varepsilon_0$ sufficiently small that ${\kappa_0L_\varepsilon}/{2}\le m$ and $m+1\le \log(1/\varepsilon)$ for all $0<\varepsilon\le\varepsilon_0$. Then
\[
C_\ell'm\log(m+1)
\le C_\ell'\kappa_0L_\varepsilon\log \log(1/\varepsilon)
=\frac{\log(1/\varepsilon)}{4},
\]
and hence, since \textcolor{black}{$r\le D$} and \textcolor{black}{$\log(1/\varepsilon)\ge L_\varepsilon$}, we have
\[
\varepsilon\exp\{C_\ell'm\log(m+1)\}
\le e^{-3\log(1/\varepsilon)/4}
=\varepsilon^{3/4}<\varepsilon^{1/2}\le \exp\left\{-\frac{r^2L_\varepsilon}{2D^2}\right\}.
\]
Using $\kappa\ge c_Sr^2/D^2$ and the lower bound on $m$ gives
\[
e^{-\kappa m}
\le \exp\left\{-\frac{c_S\kappa_0}{2D^2}
                   r^2L_\varepsilon\right\}.
\]
Combining the three bounds in
\eqref{eqn:dung_lemma_9_f_discrepancy_decomposition} and taking
the maximum over $|\alpha|\le2$ proves the lemma with
\[
A_\ell=C_\ell'+7D_2,
\qquad
c_\ell=\min\left\{
\frac{c_S\kappa_0}{2D^2},\frac{1}{C_1^2},\frac{1}{2D^2}
\right\}.
\]
\end{proof}

\begin{proof}[Proof of Theorem~\ref{thm:local}]
Let $\varepsilon_0$ be the smaller of the constants in Theorem~\ref{thm:global} and Lemma~\ref{lem:localized}. If $h(p_G,p_{G_0})=0$ then $G=G_0$ and all claims are trivial, so we suppose that $G\neq G_0$. By Theorem~\ref{thm:global}, $\Wp(G,G_0)\le w:=C_1L_\varepsilon^{-1/2}$. Using equation~\eqref{eq:remote-control} in Proposition~\ref{prop:mass-control}, the monotonicity of $\tau_a$ in $w$, and the fact that $\min\{1,(e^x-1)^{-1}\}\le e^{1-x}$ for $x>0$, we have 
\begin{equation*}
    G(\cO_a)\le\min\{1,\tau_a(w)\}\le e\exp(-a^2L_\varepsilon/C_1^2).
\end{equation*} which proves~(a). In addition, by using equation~\eqref{eq:block-control}, we have the proof of part~(b) as \begin{equation*}
    |G(V_\cC)-G_0(\cC)|\le e\exp\{-\Delta_\cC^2L_\varepsilon/(4C_1^2)\}.
\end{equation*}

For~(c), consider the isolated atom $\theta_i^0$, and let $r=\Delta_i/8$, $p=p_i^0$, $H$ the normalized restriction of $G_0$ to $\cA_0\setminus\{\theta_i^0\}$. Then $r\le D/8$, and $H$ is concentrated at distance at least $\Delta_i=8r$ from $\theta_i^0$. If $\|u-\theta_i^0\|\le2r=\Delta_i/4$, then $$\dist(u,\cA_0\setminus\{\theta_i^0\})\ge3\Delta_i/4>\|u-\theta_i^0\|,$$ so $u\in V_i$; hence $B(\theta_i^0,2r)\subseteq V_i$. If $u\in V_i\setminus B(\theta_i^0,r)$, then $\dist(u,\cA_0\setminus\{\theta_i^0\})\ge\|u-\theta_i^0\|>r$, so $\dist(u,S_0)=\dist(u,\cA_0)>r$. Applying Lemma~\ref{lem:localized} to $U:=V_i$, we obtain~(c) with exponent $c_\ell\Delta_i^2/64$:
\begin{equation*}
    \max_{|\alpha|\le2}\left|\int_{V_i}(u-\theta_i^0)^\alpha\,G(du)-p_i^0\one_{\{\alpha=0\}}\right|\le \textcolor{black}{A_\ell}\exp(-c_{\ell}\Delta_i^2L_\varepsilon\textcolor{black}{/64}).
\end{equation*}

For~(d), the case $\alpha=0$ of~(c) gives $M_i(G)\ge p_i^0-\delta_i\ge p_i^0/2$. Let $b=\int_{V_i}(u-\theta_i^0)\,G(du)$. The cases $|\alpha|=1$ give $|b_r|\le\delta_i$, so $\|b\|\le\sqrt d\,\delta_i$, therefore $$\|\bar\theta_i(G)-\theta_i^0\|=\dfrac{\|b\|}{M_i(G)}\leq \frac{2\sqrt{d}\delta_i}{p_i^0}.$$ The cases $\alpha=2e_r$, $r=1,\ldots,d$, give $\int_{V_i}\|u-\theta_i^0\|^2\,G(du)\le d\delta_i$. Consequently, we have 
\begin{equation*}
    R^2_i(G) = \frac{1}{M_i(G)}\int_{V_i}\|u-\theta_i^0\|^2\,G(du) \leq \frac{2d\delta_i}{p_i^0}. 
\end{equation*}
Thus $R_i(G)\leq \sqrt{2d\delta_i/p_i^0}$. 
In case $G|_{V_i}=\sum_jw_j\delta_{u_j}$ is finitely supported, we also have $$w_j\|u_j-\theta_i^0\|^2 \leq \int_{V_i}\|u-\theta_i^0\|^2\,G(du) \leq d\delta_i$$ for every $j$. In addition, by using Theorem~\ref{thm:global}, we have $W_{\psi_2}(G,G_0) \leq AL^{-1/2}_{\varepsilon}$. This completes the proof of Theorem~\ref{thm:local}.
\end{proof}

\begin{proof}[Proof of Corollary~\ref{cor:transfer}]
Let $\varepsilon=n^{-\kappa}\le\varepsilon_0<e^{-e}$. Then $\kappa\log n>e$, so $0<\log(\kappa\log n)\le\log\log n$ and $L_\varepsilon=\kappa\log n/\log(\kappa\log n)\ge\kappa a_n$. By Theorem~\ref{thm:local}, we have $W_{\psi_2}(G,G_0)\leq AL^{\textcolor{black}{-1/2}}_{\varepsilon}$, as well as property (a)-(c). It follows that $G\in\cL_{G_0}(L_\varepsilon;A,c)\subseteq\cL_{G_0}(\kappa a_n;A,c)$.
\end{proof}

\begin{proof}[Proof of Remark~\ref{rem:multiscale}]
We can verify that if atoms in distinct components are more than $4r$ apart, which means that if $u \in \mathcal C_i$ and $v \in \mathcal C_j$ and $i\neq j$, then $\|u-v\| \geq 4r$. 
Let $\gamma\in\Gamma(G,G_0)$ and $a_{lk}=\gamma(V_l\times\cC_k)$. Since the $V_l$ partition $\Theta$ and the $\cC_k$ partition $\cA_0$, $\sum_ka_{lk}=G(V_l)$ and $\sum_la_{lk}=G_0(\cC_k)$, so
\[
 \frac12\sum_l|G(V_l)-G_0(\cC_l)|=\frac12\sum_l\Bigl|\sum_{k\ne l}a_{lk}-\sum_{k\ne l}a_{kl}\Bigr|\le\sum_{l\ne k}a_{lk}.
\]
For $l\ne k$, consider $x\in V_l$, $y\in\cC_k$, and $\eta>0$. Choose $z\in\cC_l$ with $$\|x-z\|\le\dist(x,\cC_l)+\eta\le\dist(x,\cC_k)+\eta\le\|x-y\|+\eta.$$ Then we have  $4r\le\|z-y\|\le\|z-x\|+\|x-y\|\le2\|x-y\|+\eta$, so $\|x-y\|\ge2r$. Hence $\sum_{l\ne k}a_{lk}\le\gamma\{\|u-v\|\ge2r\}$ for all $\gamma \in \Gamma(G,G_0)$. Using Lemma~\ref{lem:tail}(b) with $w\downarrow\Wp(G,G_0)$ gives the bound
\begin{equation*}
    \frac12\sum_l|G(V_l)-G_0(\cC_l)| \leq \tau_{2r}(\Wp(G,G_0)). 
\end{equation*} 
Under the hypothesis $h(p_{G},p_{G_0}) \leq \varepsilon \leq \textcolor{black}{\varepsilon_0}$, using Theorem~\ref{thm:global}, we have $W_{\psi_2}(G,G_0) \leq \textcolor{black}{C_1}L^{-1/2}_{\varepsilon}$. Using the inequality $\min\{1,(e^x-1)^{-1}\}\le e^{1-x}$, we have 
\begin{equation*}
     \frac12\sum_l|G(V_l)-G_0(\cC_l)| \leq \tau_{2r}(\Wp(G,G_0)) \leq e\exp(-\textcolor{black}{4r^2}L_\varepsilon/C_1^2). 
\end{equation*}
This completes the proof of the second statement. 
\end{proof}

\begin{proof}[Proof of Proposition~\ref{prop:estimated-cells}]
Write $\beta=A\exp(-c\eta^2t)$, so that $2\beta\le\min\{\vartheta,\tau/2\}$. As $G$ belongs to $\cL_{G_0}(t;A,c)$, we have $G(\cO_a)\le A\exp(-ca^2t)$ for all $a>0$, $|G(V_i)-p_i^0|\le A\exp(-c\Delta_i^2t)$ for isolated atoms, and the moment bounds of Theorem~\ref{thm:local}(c) as 
\begin{equation*}
    \max_{|\alpha| \leq 2}\left|\int_{V_i} (u-\theta_i^0)^{\alpha}G(du) - p_i^0\one_{\alpha = 0}\right| \leq A\exp(-c\Delta_i^2t).
\end{equation*}

\emph{(a).} Consider $u \in \widehat{S}(G)$, we show that $\dist(u,S_0)\leq 2\eta$. Since $S_0=\overline{\cA_0}$, $\dist(u,S_0)=\dist(u,\cA_0)$. Suppose by contradiction that $\dist(u,S_0)>2\eta$, then by using triangle inequality, we have for every $v\in B(u,\eta)$, $\dist(v,S_0)>\eta$, therefore $B(u,\eta) \subset \mathcal{O}_\eta$. As a result,  $$G(B(u,\eta))\le G(\cO_\eta)\le A\exp(-c\eta^2t) = \beta<\tau,$$ 
which implies that $u\notin\widehat S(G)$, which is contrary to our assumption. Therefore, $\dist(u,S_0)\leq 2\eta$.

\emph{(b).} We first show that $\theta_i^0 \in \widehat{S}(G)$. In fact, since $\Delta_i>\eta$, from the definition of $V_i$, $V_i$ is a subset of $B(\theta_i^0,\eta) \cup \cO_\eta$. Therefore we have $$G(B(\theta_i^0,\eta))\ge G(V_i)-G(\cO_\eta)\ge p_i^0-2\beta\ge\tau+\vartheta-\vartheta=\tau.$$

We show that the estimated component containing $\theta_i^0$ is exactly $\widehat S_G\, \cap \,B(\theta_i^0,2\eta)$. 
Let $y\in\widehat S(G)$ such that $\|y-\theta_i^0\|>2\eta$. By~(a), $\dist(y,\cA_0)\le2\eta$, hence $\dist(y,\cA_0\setminus\{\theta_i^0\})\le2\eta$. For $x\in B(\theta_i^0,2\eta)$ and every atom $\theta_k^0\ne\theta_i^0$, $\|x-y\|\ge\|\theta_i^0-\theta_k^0\|-\|x-\theta_i^0\|-\|y-\theta_k^0\|\ge\Delta_i-2\eta-\|y-\theta_k^0\|$; taking the infimum over $k$ gives $\|x-y\|\ge\Delta_i-4\eta>4\eta$. So no point of $\widehat S(G)$ outside $B(\theta_i^0,2\eta)$ is joined to a point inside, while any two points inside are at distance at most $4\eta$ and are joined. Since $\theta_i^0\in\widehat S(G)$, its component is $\widehat\cC_i=\widehat S(G)\cap B(\theta_i^0,2\eta)$, and every component meeting $B(\theta_i^0,2\eta)$ equals $\widehat\cC_i$.

We show the inclusions $B(\theta_i^0,2\eta)\subseteq\widehat U_i\subseteq B(\theta_i^0,4\eta)\subseteq V_i$. As $\theta_i^0 \in  \widehat{S}(G)$ and $\widehat\cC_i$ exactly equals to $\widehat S(G)\cap B(\theta_i^0,2\eta)$, we have $\theta_i^0 \in \widehat\cC_i$. From the definition of $\widehat U_i$, we have $B(\theta_i^0,2\eta)\subseteq\widehat U_i$. As $\widehat\cC_i\subset  B(\theta_i^0,2\eta)$, and $\widehat U_i=\{u\in\Theta:\dist(u,\widehat\cC_i)\le2\eta\}$, we have $\widehat  U_i\subseteq B(\theta_i^0,4\eta)$. Finally, if $\|u-\theta_i^0\|\le4\eta$, then $\dist(u,\cA_0\setminus\{\theta_i^0\})\ge\Delta_i-4\eta>4\eta\ge\|u-\theta_i^0\|$, so $B(\theta_i^0,4\eta)\subseteq V_i$.


We show that $\widehat S_G$ is closed, and therefore, as a bounded set in $\mathbb R^d$, a compact set. For $\{u_k\}_k \subset \widehat S_G$ such that $u_k \to u \in \mathbb R^d$, as  $\limsup_k\one_{B(u_k,\eta)}\le\one_{B(u,\eta)}$ pointwise, so $\limsup_kG(B(u_k,\eta))\le G(B(u,\eta))$ by Fatou's lemma. Hence $G(B(u,\eta)) \geq \tau$, which implies $u \in \widehat S_G$. Consequently $\widehat S_G$ is closed. In addition, points of distinct components $\mathcal{C}_i$'s are more than $4\eta$ apart, and by compactness the distance between two components is attained, hence exceeds $4\eta$. Therefore, for two different estimated cells $\widehat{U}_i$ and $\widehat{U}_j$, from their definition, we have $\widehat{U}_i\,\cap \widehat{U}_j = \varnothing$.




Finally, we show the rates in equation~\eqref{eqn:prop2_statement}.  As $V_i\setminus\widehat U_i\subseteq V_i\setminus B(\theta_i^0,2\eta)\subseteq\cO_{2\eta}$, so $G(V_i\setminus\widehat U_i)\le A\exp(-4c\eta^2t)\le\beta$. Hence from the fact that $V_i=\widehat U_i \cup (V_i\setminus \widehat U_i)$, we have $$|G(\widehat U_i)-p_i^0|\le |G(V_i\setminus \widehat U_i)|+ |G(V_i)-p_i^0|\leq A\exp(-c\Delta_i^2t)+\beta\le2\beta,$$ and $G(\widehat U_i)\ge p_i^0-2\beta \geq p_i^0-\tau/2\ge p_i^0/2$ because $p_i^0\ge\tau$. By Theorem~\ref{thm:local}(c) and $|u-\theta_i^0|\le D$,
\begin{align*}
    \Bigl\|\int_{\widehat U_i}(u-\theta_i^0)\,G(du)\Bigr\|&\leq \Bigl\|\int_{V_i}(u-\theta_i^0)\,G(du)\Bigr\| +\Bigl\|\int_{V_i\setminus \widehat U_i}(u-\theta_i^0)\,G(du)\Bigr\|\\
    &\le\sqrt d\,A\exp(-c\Delta_i^2t)+D\beta\le(\sqrt d+D)\beta 
\end{align*}
In addition, from the fact that $\widehat U_i\subseteq V_i$, we have 
\[
\int_{\widehat U_i}\|u-\theta_i^0\|^2\,G(du)\le d\beta,
\]
Dividing the two above bounds by $G(\widehat U_i)\ge p_i^0/2$ gives the bounds \eqref{eqn:prop2_statement}

\end{proof}

\section{Proofs for Section~\ref{sec:rates}}\label{app:rates}

\paragraph{Existence of the NPMLE.} The set $\{(p_G(X_1),\ldots,p_G(X_n)):G\in\cM(\Theta)\}$ is the convex hull of the compact curve $\{k(\theta):\theta\in\Theta\}$, $k(\theta)=(\phi_\Sigma(X_j-\theta))_{j\le n}$, and the log-likelihood is a continuous, strictly concave function of this vector. A maximizing vector $v$ therefore exists and is unique, and by Carath\'eodory's theorem applied in the supporting hyperplane at $v$ it is attained by a measure with at most $n$ atoms \citep{Lindsay1983}. The map $(\theta_{1:n},w)\mapsto\sum_i\log\sum_jw_j\phi_\Sigma(X_i-\theta_j)$ is continuous on the compact set $\Theta^n\times\{w\in[0,1]^n:\sum_jw_j=1\}$, so the measurable maximum theorem \citep[Theorem~18.19]{AliprantisBorder2006} gives a measurable selection.

\paragraph{Proposition~\ref{prop:npmle-density}.} \citet[Theorem~2.1 and Corollary~2.2]{SahaGuntuboyina2020} prove the bound for standard Gaussian kernels and compactly supported mixing distributions. Noting that by applying the transformation $x\mapsto\Sigma^{-1/2}x$ to the observations $X$, we can reduce the known-covariance case to the standard Gaussian kernel, such that Hellinger distance is preserved. In addition, we can choose a linear map which maps $\Theta$ to a compact set contained in a ball of radius $R\sqrt{d/\lambda_-}$. Therefore, we can apply their Theorem~2.1 to our transformed problem and receive the result in Proposition~\ref{prop:npmle-density}. 

\begin{proof}[Proof of Theorem~\ref{thm:npmle}]
Let $\cE_n=\{h(p_{\widehat G_n},p_{G_0})\le n^{-1/4}\}$. Using Markov's inequality and Proposition~\ref{prop:npmle-density}, we obtain uniformly over $G_0\in\cM(\Theta)$ that
$$P_{G_0}^n(\cE_n^c)\le n^{1/2}\E_{G_0}h^2\le C_2n^{-1/2}(\log n)^{d+1}.$$ 
Let $n_0 = \lceil \varepsilon_0^{-4} \rceil$ such that $n^{-1/4}\le\varepsilon_0$ for $n\ge n_0$. On $\cE_n$, Corollary~\ref{cor:transfer} with $\kappa=1/4$ gives $\widehat G_n\in\cL_{G_0}(a_n/4;A,c)$, which proves~(i). For~(ii), on $\cE_n$, Theorem~\ref{thm:global} and $L_{n^{-1/4}}\ge a_n/4$ give $$\Wp(\widehat G_n,G_0)\le2C_1a_n^{-1/2}$$ for every $G_0\in\cM(\Theta)$. Moreover on $\cE_n^c$ Lemma~\ref{lem:orlicz-basic} gives $\Wp(\widehat G_n,G_0)\le W_\infty/\sqrt{\log2}\le D/\sqrt{\log2}$. Hence, there exists a universal positive constant $C_3$ such that 
$$\E_{G_0}\Wp(\widehat G_n,G_0)\le2C_1a_n^{-1/2}+DC_2n^{-1/2}(\log n)^{d+1}/\sqrt{\log2}\le C_3a_n^{-1/2}.$$
This completes our proof. 
\end{proof}


\begin{proof}[Proof of the statements in Remark~\ref{rem:tests}]
We first prove that the inequality related to mass. On $\cE_n=\{h(p_{\widehat G_n},p_{G_0})\le n^{-1/4}\}$,
Theorem~\ref{thm:global} and the fact that $L_{n^{-1/4}}\ge a_n/4$ give
\[
\Wp(\widehat G_n,G_0)\le C_1(a_n/4)^{-1/2}=:w_n
\]
for all sufficiently large $n$. For every $w>w_n$, Lemma~\ref{lem:tail}(b) gives a coupling
$\gamma_w\in\Gamma(\widehat G_n,G_0)$ such that
\[
\gamma_w\{\|u-v\|\ge b\}\le\min\{1,\tau_b(w)\},
\qquad b>0.
\]

Applying Lemma~\ref{lem:forced}(a) to $\gamma_w$ yields
\begin{equation}
\label{eqn:dung_first_equation_proof_of_remark_3}
    G_0(U_{2a}(K))-\min\{1,\tau_a(w)\}
\le \widehat G_n(U_a(K))
\le G_0(\Theta\setminus K)+\min\{1,\tau_a(w)\}.
\end{equation}
Since $\dist(A,B)\ge\Delta$ and $G_0(A\cup B)=1$,
Lemma~\ref{lem:forced}(b), applied with $U=V_{A|B}$ and
distance $\Delta/2$, gives
\begin{equation}
\label{eqn:dung_second_equation_proof_of_remark_3}
    |\widehat G_n(V_{A|B})-G_0(A)|
\le\gamma_w\{\|u-v\|\ge\Delta/2\}
\le\min\{1,\tau_{\Delta/2}(w)\}.
\end{equation}

Since these inequalities \eqref{eqn:dung_first_equation_proof_of_remark_3} and \eqref{eqn:dung_second_equation_proof_of_remark_3} hold for every $w>w_n$ and their mass
terms do not depend on $w$, continuity allows us to let
$w\downarrow w_n$. Using
\[
\min\{1,\tau_b(w_n)\}
\le e\exp(-b^2/w_n^2)=\rho_n(b),
\qquad b>0,
\]
we obtain the asserted mass bounds.

We prove the properties of the hypothesis test proposed in this remark. For each fixed $b>0$, since $\log\log n=o(a_n)$,
\[
\frac{\rho_n(b)}{r_n}
=\exp\left\{1+\log\log n-\frac{b^2a_n}{4C_1^2}\right\}
\longrightarrow0.
\]
Thus $\rho_n(b)=o(r_n)$. Under $H_0$, we have
$G_0(\Theta\setminus K)=0$, so on $\cE_n$,
$\widehat G_n(U_a(K))\le\rho_n(a)<r_n$ for all sufficiently
large $n$. 
Under any alternative satisfying
$G_0(U_{2a}(K))\ge2r_n$, on $\cE_n$ we instead have
\[
\widehat G_n(U_a(K))\ge 2r_n-\rho_n(a)>r_n.
\]
Thus the rejection probability under the null and the
nonrejection probability under the stated alternatives are
both bounded by $P_{G_0}^n(\cE_n^c)$. Similarly, since
$\rho_n(\Delta/2)<r_n$ for all sufficiently large $n$,
\[
\bigl\{G_0(A)\notin
[\widehat G_n(V_{A|B})-r_n,\widehat G_n(V_{A|B})+r_n]\bigr\}
\subseteq\cE_n^c.
\]
The size, power, and coverage claims follow from the uniform
bound $P_{G_0}^n(\cE_n^c)\le C_2n^{-1/2}(\log n)^{d+1}$.
The same proof applies to any sequence $r_n\to0$ satisfying
$e^{-ca_n}=o(r_n)$ for every $c>0$, since this condition gives
$\rho_n(b)=o(r_n)$ for each fixed $b>0$.
\end{proof}

\begin{proof}[Proof of Theorem~\ref{thm:dp}]
Let $M$ be as in Proposition~\ref{prop:dp-density}. For $n$ large, $M\varepsilon_n\le n^{-1/4}\le\varepsilon_0$, and by Corollary~\ref{cor:transfer} with $\kappa=1/4$ every $G$ with $h(p_G,p_{G_0})\le M\varepsilon_n$ belongs to $\cL_{G_0}(a_n/4;A,c)$. Therefore, we have $$\Pi\{G\notin\cL_{G_0}(a_n/4;A,c)\mid X_{1:n}\}\le\Pi\{h(p_G,p_{G_0})>M\varepsilon_n\mid X_{1:n}\},$$
which tends to zero in probability. This completes our proof. 
\end{proof}

\section{Proofs for Section~\ref{sec:lower}}\label{app:lower}

Throughout this appendix, $d\ge1$ is fixed, $\Sigma$ is known and positive definite, and $K,A,\Theta,V$ are as in~\eqref{eq:multi-geometry}. The argument has two ingredients. A polynomial reproducing kernel represents evaluations outside the nuisance cube by signed measures inside it, with exponentially bounded size. A multivariate Gaussian identity then turns cancellation of all moments through degree $m$ into a factorial Hellinger bound. Keeping the signed corrections small relative to a fixed reference measure preserves positivity. The construction uses total polynomial degree, rather than cancelling only moments of a single projection.

\subsection{Polynomial evaluation from a remote cube}

Let $P_j$ be the Legendre polynomial normalized by $P_j(1)=1$. The polynomials
\[
 L_\alpha(u)=\prod_{r=1}^d\sqrt{2\alpha_r+1}\,P_{\alpha_r}(2u_r+1),
 \qquad \alpha\in\N_0^d,
\]
form an orthonormal basis of $L^2(U_K)$; see \citet[Chapter~IV]{Szego1975}. For $m\ge1$, define
\begin{equation}\label{eq:multi-kernel}
 R_m(s,u)=\sum_{|\alpha|\le m}L_\alpha(s)L_\alpha(u).
\end{equation}

\begin{lemma}[Reproduction and exponential bounds]\label{lem:multi-reproducer}
For every polynomial $P$ of total degree at most $m$,
\begin{equation}\label{eq:multi-reproduction}
 \int_K P(u)R_m(s,u)\,U_K(du)=P(s),\qquad s\in\R^d.
\end{equation}
With $D_m$ as in~\eqref{eq:multi-scale},
\begin{equation}\label{eq:multi-kernel-bound}
 \sup_{s\in A,u\in K}|R_m(s,u)|+
 \sup_{s\in A,u\in K}\|\nabla_sR_m(s,u)\|\le D_m,
 \qquad D_m\le(33\cdot6^d)^m.
\end{equation}
There is a finite probability measure $Q_m$ on $K$ such that~\eqref{eq:multi-reproduction} also holds with $Q_m$ in place of $U_K$. The probability measure
\begin{equation}\label{eq:multi-discrete-reference}
 H_*:=\sum_{l\ge1}2^{-l}Q_l
\end{equation}
is countably discrete, has support $K$, and satisfies $H_*\ge2^{-m}Q_m$ for every $m$.
\end{lemma}

\begin{proof}
We prove the equality~\eqref{eq:multi-reproduction}. Since $\{L_\alpha:|\alpha|\le m\}$ is an orthonormal basis of
the polynomial space of total degree at most $m$, write
\[
P=\sum_{|\alpha|\le m}c_\alpha L_\alpha,
\qquad
c_\alpha=\int_K P(u)L_\alpha(u)\,U_K(du).
\]
Using $R_m(s,u)=\sum_{|\alpha|\le m}L_\alpha(s)L_\alpha(u)$,
we obtain
\[
\begin{aligned}
\int_K P(u)R_m(s,u)\,U_K(du)
&=\int_K P(u)
  \sum_{|\alpha|\le m}L_\alpha(s)L_\alpha(u)\,U_K(du) =\sum_{|\alpha|\le m}L_\alpha(s)
  \int_K P(u)L_\alpha(u)\,U_K(du)\\
&=\sum_{|\alpha|\le m}L_\alpha(s)
  \sum_{|\beta|\le m}c_\beta
  \int_K L_\beta(u)L_\alpha(u)\,U_K(du)\\
&=\sum_{|\alpha|\le m}c_\alpha L_\alpha(s)
=P(s),\qquad s\in\R^d,
\end{aligned}
\]
where the penultimate equality follows from orthonormality. Thus equation~\eqref{eq:multi-reproduction} holds. 

We bound the kernel and its gradient in equation~\eqref{eq:multi-kernel-bound} explicitly. For a univariate
polynomial, we continue to use $\|\cdot\|_1$ as the sum of the absolute
monomial coefficients. The recurrence
\[
(j+1)P_{j+1}(x)=(2j+1)xP_j(x)-jP_{j-1}(x)
\]
gives
\[
\|P_{j+1}\|_1
\le \frac{2j+1}{j+1}\|P_j\|_1
   +\frac{j}{j+1}\|P_{j-1}\|_1
\le 2\cdot3^j+3^{j-1}\le3^{j+1}.
\]
Together with $P_0=1$ and $P_1=x$, this proves
$\|P_j\|_1\le3^j$ by induction. For $s_r \in [1,5/4]$, we have $2s_r+1 \in [3,7/2]$. In addition, by writing
$P_j(x)=\sum_{k=0}^j a_{jk}x^k$, for $|x|\le7/2$ we obtain
\[
|P_j(x)|\le\sum_{k=0}^j|a_{jk}|(7/2)^k
\le(21/2)^j\le11^j,
\]
and, for $j\ge1$,
\[
|P_j'(x)|
\le\sum_{k=1}^j k|a_{jk}|(7/2)^{k-1}
\le j3^j(7/2)^{j-1}\le j11^j.
\]
Therefore, applying the chain rule gives
\[
|P_j(2s_r+1)|\le11^j,\qquad
\left|\frac{d}{ds_r}P_j(2s_r+1)\right|\le2j11^j.
\]
On the other hand, for $x=\cos t\in[-1,1]$, the integral representation
\[
P_j(\cos t)=\frac1\pi\int_0^\pi
(\cos t+i\sin t\cos z)^j\,dz
\]
implies $|P_j(x)|\le1$, as
$|\cos t+i\sin t\cos z|^2
=\cos^2t+\sin^2t\cos^2z\le1$. Moreover, for $|\alpha|\le m$, set
\[
T_\alpha(s,u)=L_\alpha(s)L_\alpha(u)
=\prod_{r=1}^d(2\alpha_r+1)
 P_{\alpha_r}(2s_r+1)P_{\alpha_r}(2u_r+1).
\]
The preceding bounds imply, uniformly over $s\in A$ and $u\in K$,
\[
|T_\alpha(s,u)|
\le\prod_{r=1}^d(2\alpha_r+1)11^{\alpha_r}
\le(2m+1)^d11^m.
\]
Differentiating the $r$th factor similarly gives
\[
|\partial_{s_r}T_\alpha(s,u)|
\le2\alpha_r(2m+1)^d11^m,
\qquad
\|\nabla_sT_\alpha(s,u)\|
\le\sum_{r=1}^d|\partial_{s_r}T_\alpha(s,u)|
\le2m(2m+1)^d11^m.
\]
There are $\binom{m+d}{d}\le(m+1)^d$ indices with $|\alpha|\le m$.
Summing over these indices yields
\[
\sup_{s\in A,u\in K}|R_m(s,u)|
+\sup_{s\in A,u\in K}\|\nabla_sR_m(s,u)\|
\le(1+2m)(m+1)^d(2m+1)^d11^m=D_m.
\]
Finally, for $m\ge1$, the inequalities
$1+2m\le3^m$, $m+1\le2^m$, and $2m+1\le3^m$ give
\[
D_m\le3^m2^{dm}3^{dm}11^m=(33\cdot6^d)^m.
\]
We construct $Q_m$ and prove that it satisfies the reproduction
identity. Let $x_0,\ldots,x_m\in(-1,0)$ be the roots of
$\pi_{m+1}(x)=P_{m+1}(2x+1)$, and define
\[
\ell_j(x)=\prod_{k\ne j}\frac{x-x_k}{x_j-x_k},
\qquad
w_j=\int_{-1}^0\ell_j(x)\,dx.
\]
For any polynomial $q$ of degree at most $2m+1$, polynomial
division gives $q=\pi_{m+1}s+r$, where $\deg s,\deg r\le m$.
Since $\deg s\le m$, orthogonality gives
$\int_{-1}^0\pi_{m+1}(x)s(x)\,dx=0$. Moreover, since $\deg r\le m$,
interpolation gives $r(x)=\sum_{j=0}^m r(x_j)\ell_j(x)$.
Thus
\[
\begin{aligned}
\int_{-1}^0q(x)\,dx
&=\int_{-1}^0\pi_{m+1}(x)s(x)\,dx+\int_{-1}^0r(x)\,dx=\sum_{j=0}^m r(x_j)\int_{-1}^0\ell_j(x)\,dx\\
&=\sum_{j=0}^m w_jr(x_j)
=\sum_{j=0}^m w_jq(x_j),
\end{aligned}
\]
where the last equality follows from $\pi_{m+1}(x_j)=0$.
Applying this identity to $\ell_j^2$ and to $1$ gives
\[
w_j=\int_{-1}^0\ell_j(x)^2\,dx>0,
\qquad
\sum_{j=0}^m w_j=1.
\]
Thus $q_m:=\sum_{j=0}^m w_j\delta_{x_j}$ is a probability measure.
Its tensor product $Q_m=q_m^{\otimes d}$ integrates exactly every
polynomial of coordinatewise degree at most $2m+1$. In particular,
if $|\alpha|\le m$ and $\deg P\le m$, then $PL_\alpha$ has
coordinatewise degree at most $2m$, so
\[
\begin{aligned}
\int_K P(u)R_m(s,u)\,Q_m(du)
&=\sum_{|\alpha|\le m}L_\alpha(s)
  \int_K P(u)L_\alpha(u)\,Q_m(du)\\
&=\sum_{|\alpha|\le m}L_\alpha(s)
  \int_K P(u)L_\alpha(u)\,U_K(du)
=P(s).
\end{aligned}
\]

We next prove that $H_*$ has support $K$. For any $f\in C(K)$
and $\eta>0$, choose a polynomial $p$ with
$\|f-p\|_{\infty,K}<\eta$. For all sufficiently large $m$,
exactness gives $\int p\,dQ_m=\int p\,dU_K$, and hence
\[
\left|\int f\,dQ_m-\int f\,dU_K\right|
\le 2\|f-p\|_{\infty,K}<2\eta.
\]
Therefore $Q_m$ convergences weakly to $U_K$. Every nonempty relatively open
set $O\subseteq K$ has $U_K(O)>0$, so the Portmanteau theorem gives
\[
\liminf_{m\to\infty}Q_m(O)\ge U_K(O)>0.
\]
Consequently, $H_*(O)=\sum_{\ell\ge1}2^{-\ell}Q_\ell(O)>0$,
which proves $\supp(H_*)=K$. Finally, $H_*$ is a probability
measure concentrated on the countable set
$\bigcup_{\ell\ge1}\supp(Q_\ell)$, and
\[
H_*(B)\ge2^{-m}Q_m(B)
\]
for every Borel set $B$ and every $m\ge1$.
\end{proof}

\subsection{Gaussian closeness after mixed-moment cancellation}

For a signed measure $\nu$, write $|\nu|(\R^d)$ for its total variation norm, distinguishing it from the distance $\TV$ between probability measures.

\begin{lemma}[Multivariate factorial bound]\label{lem:multi-factorial}
Let $F_0,F_1$ be probability measures on a fixed compact set and let $\nu=F_1-F_0$. Suppose $\int P\,d\nu=0$ for every polynomial $P$ such that $\mathrm{deg}(P) \leq m$, and $p_{F_0}(x)\ge\beta\,\phi_\Sigma(x-c)$, for $x\in\R^d$, and
for some $\beta>0$ and $c \in K$. If $\|\Sigma^{-1/2}(u-c)\|\le R_0$ on the support of $\nu$, then
\begin{equation}\label{eq:multi-factorial}
 h^2(p_{F_1},p_{F_0})
 \le\frac{|\nu|(\R^d)^2}{2\beta}
 \frac{e^{R_0^2}(R_0^2)^{m+1}}{(m+1)!}.
\end{equation}
In particular, on $\Theta=[-1,2]^d$, the required domination $p_{F_0}(x)\ge\beta\,\phi_\Sigma(x-c)$ holds uniformly whenever $F_0\ge aH$ for fixed $a>0$ and a probability measure $H$ on $K$: one may take 
\begin{equation}
    \label{eqn:dung_constant_setting}
    c=\int u\,H(du), \quad \beta=a\exp\{-d/(2\lambda_-)\},
\end{equation}
where $\lambda_-$ is the smallest eigenvalue of $\Sigma$.
\end{lemma}

\begin{proof}
We first prove the estimation~\eqref{eq:multi-factorial}. As the linear transformation $T: x\mapsto\Sigma^{-1/2}(x-c)$ preserves Hellinger distance, total variation norm, the ratio $p_{F_0}/\phi_{\Sigma}(\cdot -c)$ and polynomial moment cancellation, we can reduce the problem to the case when $\Sigma$ is the identity matrix and $c = 0$. For simplicity, denote the standard $d$-variate Gaussian density by $\phi_d$. Using the hypothesis that $F_0$ and $F_1$ are probability measures on a compact set, and the fact that $\phi_d(x-u)\phi_d(x-v) = e^{u^\top v}\phi_d(x)\phi_d(x-u-v)$, we have 
\[
\begin{aligned}
\int\frac{(\phi_d*\nu)^2}{\phi_d}\,dx
&=\iint\left\{
 \int\frac{\phi_d(x-u)\phi_d(x-v)}{\phi_d(x)}\,dx
 \right\}\nu(du)\nu(dv)\\
&=\iint e^{u^\top v}
 \left\{\int\phi_d(x-u-v)\,dx\right\}
 \nu(du)\nu(dv)
=\iint e^{u^\top v}\,\nu(du)\nu(dv).
\end{aligned}
\]
Expanding $e^{u^\top v}=\sum_{\alpha\in\N_0^d}
u^\alpha v^\alpha/\alpha!$ gives
\begin{equation}
\label{eqn:dung_extension_of_e_u_v}
\iint e^{u^\top v}\,\nu(du)\nu(dv)
=\sum_{\alpha\in\N_0^d}\frac1{\alpha!}
 \left(\int u^\alpha\,\nu(du)\right)
 \left(\int v^\alpha\,\nu(dv)\right)=\sum_{\alpha\in\N_0^d}\frac1{\alpha!}
 \left(\int u^\alpha\,\nu(du)\right)^2.
\end{equation}
All the application of Fubini above and the power-series interchange are justified by the bound $e^{|u^\top v|}\le e^{R_0^2}$. Moreover, from the hypothesis, we have 
\begin{equation*}
    \int u^{\alpha} \nu(du) = 0, \quad \forall |\alpha| \leq m. 
\end{equation*}
Therefore in equation~\eqref{eqn:dung_extension_of_e_u_v} we only need to consider the term corresponding to $\alpha$ such that $|\alpha|>m$. For these terms, the multinomial formula \[
(u^\top v)^k
=\left(\sum_{r=1}^d u_rv_r\right)^k
=\sum_{|\alpha|=k}\frac{k!}{\alpha!}u^\alpha v^\alpha.
\] gives
\[
 \sum_{|\alpha|=k}\frac1{\alpha!}
 \left(\int u^\alpha\,d\nu\right)^2
 =\frac1{k!}\iint(u^\top v)^k\,\nu(du)\nu(dv)
 \le\frac{|\nu|(\R^d)^2R_0^{2k}}{k!}.
\]
Therefore we obtain the following bound
\begin{equation*}
    \int\frac{(\phi_d*\nu)^2}{\phi_d}\,dx = \sum_{\alpha\in\N_0^d}\frac1{\alpha!}
 \left(\int u^\alpha\,\nu(du)\right)^2 \leq |\nu|(\R^d)^2\left(\sum_{k>m}\frac{R_0^{2k}}{k!}\right) \leq |\nu|(\R^d)^2\frac{R_0^{2m+2}e^{R_0^2}}{(m+1)!}.
\end{equation*}
In addition, as $p_{F_0}(x) \geq \beta \phi_d(x)$, we obtain ~\eqref{eq:multi-factorial} as 
\begin{equation*}
    h^2(p_{F_1},p_{F_2})\le\frac12\int\frac{(p_{F_1}-p_{F_2})^2}{p_{F_1}}\,dx \leq \frac12\int\frac{(\phi_d*\nu)^2}{\beta\phi_d}\,dx\leq \frac{|\nu|(\R^d)^2}{2\beta}
 \frac{e^{R_0^2}(R_0^2)^{m+1}}{(m+1)!}.
\end{equation*}
To prove that $p_{F_0}(x)\ge\beta\,\phi_\Sigma(x-c)$ with the constant defined in~\eqref{eqn:dung_constant_setting}, by writing $Z=U-c$ and $U\sim H$, we have 
\[
 \frac{p_H(x)}{\phi_\Sigma(x-c)}
 =\E\exp\{(x-c)^\top\Sigma^{-1}Z-\tfrac12Z^\top\Sigma^{-1}Z\}
 \ge\exp\{-\tfrac12\E Z^\top\Sigma^{-1}Z\}
 \ge e^{-d/(2\lambda_-)}.
\]
The first inequality is Jensen's inequality $\mathbb E[f(x)] \geq f(\mathbb E[X])$ where $f(x) = e^x$ convex, and uses $\E Z=0$, while the last uses $\|Z\|^2\le d$. Moreover $c\in K$ and $u\in\Theta$ imply $\|\Sigma^{-1/2}(u-c)\|\le3\sqrt{d/\lambda_-}$.
\end{proof}

\subsection{Positive alternatives and their target separations}

\begin{proof}[Proof of Theorem~\ref{thm:fixed-truth}]
For $\mathcal H=\mathcal H_1$, fix $H_0=f_0U_K$ with
$3/4\le f_0\le5/4$ and put the measure $M_m=U_K$. For
$\mathcal H=\mathcal H_2$, fix $H_0=H_*$ from
\eqref{eq:multi-discrete-reference} and put the measure $M_m=Q_m$.
Lemma~\ref{lem:multi-reproducer} gives, in both cases,
\[
\int_K P(u)R_m(s,u)\,M_m(du)=P(s),
\qquad \deg P\le m.
\]
Recall from \eqref{eq:multi-scale} that
$b_mD_m=2^{-m}/16\le1/32$ and $b_m\le1/32$.

\emph{(a).} We construct mass alternatives with matching moments and verify
their membership in $\mathcal F_M(B;\mathcal H)$.
Fix $B\in\cM(A)$, with $R_m$ defined in equation~\eqref{eq:multi-kernel}, let 
\[
r_m^B(u)=\int_A R_m(s,u)\,B(ds),
\qquad
G_m^B=G_0^B+b_m\{B-r_m^BM_m\},
\qquad
G_0^B=\frac12B+\frac12H_0.
\]
For every polynomial $P$ of total degree at most $m$,
Fubini's theorem and reproduction give
\[
\begin{aligned}
\int_K P(u)r_m^B(u)\,M_m(du)
=\int_A\left\{\int_K P(u)R_m(s,u)\,M_m(du)\right\}B(ds)=\int_A P(s)\,B(ds).
\end{aligned}
\]
Consequently,
\[
\int P\,d(G_m^B-G_0^B)=0,
\qquad \deg P\le m.
\]
Taking $P=1$ shows that $\int r_m^B\,dM_m=1$, so the measure
\[
H_m^B
=\frac{\tfrac12H_0-b_mr_m^BM_m}{\tfrac12-b_m}
\]
has total mass one. We verify its nonnegativity the fact that $H_m^B \in \mathcal{H}$. When $\mathcal H=\mathcal H_1$, the density of $H_m^B$
with respect to $U_K$ is
\[
f_m(x)=\frac{\tfrac12f_0(x)-b_mr_m^B(x)}{\tfrac12-b_m}.
\]
By equation~\eqref{eq:multi-kernel-bound},
$\|r_m^B\|_{\infty,K}\le D_m$. Therefore, $U_K$-almost everywhere,
\[
\frac{11}{32}
\le\frac12f_0-b_mr_m^B\le\frac{21}{32},
\qquad
\frac{15}{32}\le\frac12-b_m\le\frac12.
\]
It follows that $11/16\le f_m\le7/5$, and hence
$H_m^B\in\mathcal H_1$. When $\mathcal H=\mathcal H_2$, Lemma~\ref{lem:multi-reproducer}
gives $2^{-m}Q_m\le H_0$. Thus, for every Borel set $E\subseteq K$,
\[
\begin{aligned}
\left(\frac12H_0-b_mr_m^BQ_m\right)(E)
&\ge\frac12H_0(E)-b_mD_mQ_m(E)=\frac12H_0(E)-\frac1{16}2^{-m}Q_m(E)\\
&\ge\frac7{16}H_0(E).
\end{aligned}
\]
Hence $H_m^B$ is nonnegative, countably discrete, and has support
exactly $K$, so $H_m^B\in\mathcal H_2$.

In either case,
\[
G_m^B=\left(\frac12+b_m\right)B+\left(\frac12-b_m\right)H_m^B
\in\mathcal F_M(B;\mathcal H).
\]
Since $B(A)=1$ and $H_0(A)=H_m^B(A)=0$, we have $T_M(G_m^B)-T_M(G_0^B)=b_m$.

To bound the Hellinger distance, note that $G_0^B\ge H_0/2$,
$|G_m^B-G_0^B|(\R^d)\le2$, and the moments of $G_0^B$ and $G_m^B$ through degree $m$
agree. Lemma~\ref{lem:multi-factorial}, with
\[
c=\int_K u\,H_0(du),\qquad
\beta=\tfrac12e^{-d/(2\lambda_-)},
\qquad
R_0=3\sqrt{d/\lambda_-},
\]
therefore yields
\[
h^2(p_{G_m^B},p_{G_0^B})
\le\frac{2}{\beta}
 \frac{e^{R_0^2}R_0^{2(m+1)}}{(m+1)!}
\le\frac{C^2B_0^{2(m+1)}}{(m+1)!},
\]
for constants $C,B_0\ge1$ depending only on $d$ and $\Sigma$.
This proves part~(a).

\emph{(b).} We construct location $G_{m,v}$ with matching moments and verify their membership in $\mathcal F_\theta(\mathcal H)$.
Fix a unit vector $v$ and put $s=s_0+b_mv$. Since
$s_0=(9/8)\one$ and $b_m\le1/32$, both $s$ and the segment
$[s_0,s]$ lie in $A$. Define
\begin{equation}
\label{eqn:dung_definition_of_alternative_prop_5}
    d_{m,v}(u)=R_m(s,u)-R_m(s_0,u),
\qquad
H_{m,v}=H_0-d_{m,v}M_m.
\end{equation}
Using the equality~\eqref{eq:multi-reproduction} with $P=1$ gives
$\int d_{m,v}\,dM_m=1-1=0$, so $H_{m,v}(K)=1$.
Moreover, \eqref{eq:multi-kernel-bound} and the fundamental theorem
of calculus give
\[
\begin{aligned}
|d_{m,v}(u)|= \left|\int_0^1
 \nabla_sR_m(s_0+tb_mv,u)^\top b_mv\,dt\right|\le b_mD_m=\frac{2^{-m}}{16},
\qquad u\in K.
\end{aligned}
\]
We demonstrate that $H_{m,v} \in \mathcal{H}$. When $\mathcal H=\mathcal H_1$,
$H_{m,v}=(f_0-d_{m,v})U_K$, and
\[
\frac34-\frac1{32}
\le f_0-d_{m,v}\le\frac54+\frac1{32}.
\]
These bounds lie in $[1/2,3/2]$, so
$H_{m,v}\in\mathcal H_1$. When $\mathcal H=\mathcal H_2$, for every Borel set $E\subseteq K$,
\[
H_{m,v}(E)
\ge H_0(E)-\frac{2^{-m}}{16}Q_m(E)
\ge\frac{15}{16}H_0(E).
\]
Thus $H_{m,v}$ is nonnegative, countably discrete, and has support
$K$, which proves $H_{m,v}\in\mathcal H_2$.

As we have all ingredients in hands, we give a precise construction of $G^\theta_{m,v}$ and $G_0^\theta$ as 
\[
G_{m,v}^\theta=\tfrac12\delta_s+\tfrac12H_{m,v},
\qquad
G_0^\theta=\tfrac12\delta_{s_0}+\tfrac12H_0.
\]
For every polynomial $P$ with $\deg P\le m$, the equality~\eqref{eq:multi-reproduction} gives
\[
\int_K P(u)d_{m,v}(u)\,M_m(du)=P(s)-P(s_0),
\]
and hence
\[
\int P\,d(G_{m,v}^\theta-G_0^\theta)
=\frac12\{P(s)-P(s_0)\}
 -\frac12\int_K P\,d_{m,v}\,dM_m=0.
\]
Therefore $G_{m,v}^\theta\in\mathcal F_\theta(\mathcal H)$,
its moments through degree $m$ agree with those of $G_0^\theta$,
and
\[
T_\theta(G_{m,v}^\theta)-T_\theta(G_0^\theta)=s-s_0=b_mv.
\]
Since $G_0^\theta\ge H_0/2$ and
$|G_{m,v}^\theta-G_0^\theta|(\R^d)\le2$,
Lemma~\ref{lem:multi-factorial} applies with the same constants as
in part~(a), giving
\[
h(p_{G_{m,v}^\theta},p_{G_0^\theta})
\le\frac{CB_0^{m+1}}{\sqrt{(m+1)!}}.
\]
This proves part~(b).

Lastly, we prove that we can choose $m$ and $v$ such that the Hellinger distance is at most $\varepsilon$. By equation~\eqref{eq:multi-scale} and
Lemma~\ref{lem:multi-reproducer}, we have 
\[
-\log b_m=\log16+m\log2+\log D_m\le C_dm.
\]
For $L=\log(1/\varepsilon)$, choose
$m=\lceil4L/\log L\rceil$. The bound
$(m+1)!\ge\{(m+1)/e\}^{m+1}$ gives
\[
\log\left\{\frac{CB_0^{m+1}}{\sqrt{(m+1)!}}\right\}
\le-\frac12(m+1)\log(m+1)+O_{d,\Sigma}(m)
=-(2+o(1))L\le-L
\]
for sufficiently small $\varepsilon$. Thus both Hellinger
distances in both scenarios (a) and (b) of Theorem~\ref{thm:fixed-truth} are at most $\varepsilon$. Since
$m\le5L_\varepsilon$ for small $\varepsilon$, $b_m\ge e^{-C_dm}\ge e^{-CL_\varepsilon}$. This completes our proof. 
\end{proof}

\subsection{Minimax risks on the same known-window classes}

\begin{proof}[Proof of Theorem~\ref{thm:minimax}]
\emph{Lower bounds.}
We first prove the lower bounds for absolute error and Euclidean
error. Applying Theorem~\ref{thm:fixed-truth}(a) and (b) with
$\varepsilon=(8n)^{-1/2}$ gives, in each case, a pair
$(G_{0,n},G_{1,n})$ in the corresponding parameter class such that $nh^2(p_{G_{0,n}},p_{G_{1,n}})\le\frac18.$ The Bernoulli's inequality $1-(1-x)^n \leq nx$ for $x \in [0,1]$ give
\[
h^2(P_{G_{0,n}}^n,P_{G_{1,n}}^n)
=1-\{1-h^2(p_{G_{0,n}},p_{G_{1,n}})\}^n
\le nh^2(p_{G_{0,n}},p_{G_{1,n}})
\le\frac18.
\]
Consequently, we have $\TV(P_{G_{0,n}}^n,P_{G_{1,n}}^n)
\le\sqrt2\,h(P_{G_{0,n}}^n,P_{G_{1,n}}^n)
\le\frac12.$
For a target map $T$ taking values in a metric space with
metric $\rho$, write $T_{j,n}=T(G_{j,n})$.
Le Cam's two-point argument \citep[Chapter~2]{Tsybakov2009}
gives
\[
\max_{j=0,1}\E_{G_{j,n}}
 \rho(\widetilde T_n,T_{j,n})
\ge\frac12\rho(T_{0,n},T_{1,n})
 \{1-\TV(P_{G_{0,n}}^n,P_{G_{1,n}}^n)\}
\ge\frac14\rho(T_{0,n},T_{1,n}).
\]
For $T=T_M$ and $\rho(t,t')=|t-t'|$,
Theorem~\ref{thm:fixed-truth}(a) gives
\[
|T_M(G_{1,n})-T_M(G_{0,n})|=b_{m_n}.
\]
For $T=T_\theta$ and $\rho(s,s')=\|s-s'\|$,
Theorem~\ref{thm:fixed-truth}(b) gives
\[
\|T_\theta(G_{1,n})-T_\theta(G_{0,n})\|
=\|b_{m_n}v\|=b_{m_n}.
\]
For each fixed unit vector $v$, the same pair satisfies
\[
|v^\top T_\theta(G_{1,n})
  -v^\top T_\theta(G_{0,n})|
=|b_{m_n}v^\top v|=b_{m_n},
\]
so the preceding argument also applies to
$T(G)=v^\top T_\theta(G)$ with absolute error.
By the final assertion of Theorem~\ref{thm:fixed-truth}, we have $b_{m_n}\ge \exp(-CL_{(8n)^{-1/2}})
\ge e^{-Ca_n}$,
after modifying $C$. Taking the infimum over estimators proves these three lower bounds.

We next prove the lower bound for $\mathcal R_V$.
For any probability-measure estimator $\widetilde G_n$, define
\[
\widetilde s_n=
\begin{cases}
\displaystyle
\frac{\int_Vu\,\widetilde G_n(du)}{\widetilde G_n(V)},
&\widetilde G_n(V)>0,\\
s_0,&\widetilde G_n(V)=0.
\end{cases}
\]
If $\widetilde G_n(V)>0$, Jensen's inequality gives
\[
\|\widetilde s_n-T_\theta(G)\|^2
\le
\frac{\int_V\|u-T_\theta(G)\|^2\,\widetilde G_n(du)}
     {\widetilde G_n(V)}
=\mathcal R_V(\widetilde G_n,G)^2.
\]
If $\widetilde G_n(V)=0$, the same inequality holds because
\[
\|s_0-T_\theta(G)\|
\le\frac{\sqrt d}{8}
\le3\sqrt d
=\mathcal R_V(\widetilde G_n,G).
\]
Thus the lower bound in equation~\eqref{eqn:dung_mean_minimax_bound} implies the lower bound for $\mathcal R_V$.

\emph{Upper bounds.}
Proposition~\ref{prop:npmle-density} gives
\[
\sup_{G\in\cM(\Theta)}
\E_Gh^2(p_{\widehat G_n},p_G)
\le Cn^{-1}(\log n)^{d+1}.
\]
For each $G$, define $\mathcal E_n(G) =\{h(p_{\widehat G_n},p_G)\le n^{-1/4}\}$. Markov's inequality and Theorem~\ref{thm:global} imply,
uniformly in $G$,
\[
P_G^n\{\mathcal E_n(G)^c\}
\le Cn^{-1/2}(\log n)^{d+1},
\qquad
\Wp(\widehat G_n,G)\le Ca_n^{-1/2}
\quad\text{on }\mathcal E_n(G).
\]

We first bound $|\widehat T_{M,n}-T_M(G)|$.
Fix $G=wB+(1-w)H$ with $B\in\cM(A)$ and $H\in\cM(K)$.
On $\mathcal E_n(G)$, by using Lemma~\ref{lem:tail}(ii)
to $\widehat G_n$ and $G$, for every
$w'>Ca_n^{-1/2}$, there exists a coupling
$\gamma_{w'}\in\Gamma(\widehat G_n,G)$ satisfying
\[
\gamma_{w'}\{\|u-v\|\ge1/2\}
\le\min\left\{1,\frac1{\exp\{1/(4w'^2)\}-1}\right\}.
\]
By equation~\eqref{eq:multi-geometry}, $A\subset V$,
$\dist(A,\Theta\setminus V)\ge1/2$, and
$\dist(K,V)\ge1/2$. Since $G(A\cup K)=1$,
\[
\begin{aligned}
|\widehat G_n(V)-G(V)| =|\gamma_{w'}(V\times V^c)
       -\gamma_{w'}(V^c\times V)| \le\gamma_{w'}\{\|u-v\|\ge1/2\}.
\end{aligned}
\]
Letting $w'\downarrow Ca_n^{-1/2}$ and using
$\min\{1,(e^x-1)^{-1}\}\le e^{1-x}$ gives the uniform bound over $B\in\cM(A)$ and $H\in\cM(K)$ as 
\[
|\widehat T_{M,n}-T_M(G)|
=|\widehat G_n(V)-G(V)|
\le Ce^{-ca_n}
\quad\text{on }\mathcal E_n(G).
\]
We next bound $\|\widehat T_{\theta,n}-T_\theta(G)\|$
and $\mathcal R_V(\widehat G_n,G)$.
Let $G=\frac12\delta_s+\frac12H$ with $s\in A$
and $H\in\cM(K)$.
We apply Lemma~\ref{lem:localized} with
$\theta_0=s$, $p=1/2$, $U=V$, and $r=1/8$, noting that we can \textcolor{black}{verify} all the \textcolor{black}{conditions} of this \textcolor{black}{lemma} from the fact that $B(s,1/4)\subset V$ and $\dist(K,V)\ge1/2$.
Since $L_{n^{-1/4}}\ge a_n/4$ for all sufficiently large $n$,
the lemma yields, on $\mathcal E_n(G)$,
\[
\max_{|\alpha|\le2}
\left|
\int_V(u-s)^\alpha\,\widehat G_n(du)
-\frac12\mathbf1_{\{\alpha=0\}}
\right|
\le\delta_n,
\qquad \delta_n:=Ce^{-ca_n}.
\]
In particular, for all sufficiently large $n$, we have $\widehat G_n(V)\ge 1/2-\delta_n\ge1/4$. Applying the preceding moment bounds with
$\alpha=e_r$ and $\alpha=2e_r$, respectively, gives
\[
\begin{aligned}
\|\widehat T_{\theta,n}-s\|
&=\frac{\left\|\int_V(u-s)\,\widehat G_n(du)\right\|}
        {\widehat G_n(V)}
\le4\sqrt d\,\delta_n,\\
\mathcal R_V(\widehat G_n,G)^2
&=\frac{\sum_{r=1}^d\int_V(u_r-s_r)^2\,\widehat G_n(du)}
        {\widehat G_n(V)}
\le4d\delta_n.
\end{aligned}
\]
Moreover, for every unit vector $v$, we have $|v^\top\widehat T_{\theta,n}-v^\top s|
\le\|\widehat T_{\theta,n}-s\|$. Each of these NPMLE losses is bounded by $3\sqrt d$
on $\mathcal E_n(G)^c$. Hence, after decreasing $c$,
their expected values are bounded uniformly by
\[
Ce^{-ca_n}
+C n^{-1/2}(\log n)^{d+1}
\le e^{-c'a_n}
\]
for all sufficiently large $n$, where $c'>0$ is a model
constant. Finally, each minimax risk is no larger than
the corresponding NPMLE risk because the displayed
NPMLE-based estimates are admissible measurable estimators.
\end{proof}

\begin{proof}[Proof of Proposition~\ref{prop:global-lower}]
Use the same $M_m,H_0$ as in the proof of Theorem~\ref{thm:fixed-truth}, and put
\begin{equation}
\label{eqn:G_m_construction}
    G_m=H_0+b_m\{\delta_{s_0}-R_m(s_0,\cdot)M_m\} = b_m\delta_{s_0}+
\{H_0-b_mR_m(s_0,\cdot)M_m\}.
\end{equation}

We verify that $G_m$ is nonnegative. In the continuous case, $H_0-b_mR_m(s_0,\cdot)M_m$ has density
\[
f_0(u)-b_mR_m(s_0,u)
\ge\frac34-b_mD_m
\ge\frac34-\frac1{32}>0
\]
with respect to $U_K$.
In the discrete case, $M_m=Q_m$ and $H_0=H_*$, so
\[
H_0-b_mR_m(s_0,\cdot)Q_m
\ge H_0-\frac{2^{-m}}{16}Q_m
\ge\frac{15}{16}H_0.
\]
Moreover, using equation~\eqref{eq:multi-reproduction} with the constant polynomial $P\equiv1$
gives
\[
G_m(\Theta)
=1+b_m\left\{1-\int_K R_m(s_0,u)\,M_m(du)\right\}
=1.
\]
Thus $G_m$ is a probability measure. Since $s_0\notin K$
and both $H_0$ and $M_m$ are supported on $K$,
\[
G_m(\{s_0\})=b_m,\qquad G_m(K)=1-b_m.
\]

In the discrete case $G_m$ is countably discrete. Its moments through total degree $m$ equal those of $H_0$. Hence Lemma~\ref{lem:multi-factorial} gives
\[
h(p_{G_m},p_{H_0})
\le \frac{CB_0^{m+1}}{\sqrt{(m+1)!}}.
\]
Since $G_m(\{s_0\})=b_m$ and $H_0(K)=1$, every coupling
$\pi\in\Gamma(G_m,H_0)$ satisfies
$\pi(\{s_0\}\times K)=b_m$. On this set,
$\|u-v\|\ge\dist(s_0,K)\ge1$. Thus every feasible radius $r$
in the definition in~\eqref{eq:psi2-orlicz-wasserstein} satisfies
\[
1\ge\int\left(e^{\|u-v\|^2/r^2}-1\right)\,d\pi(u,v)
\ge b_m(e^{1/r^2}-1),
\]
which implies $r\ge\{\log(1+b_m^{-1})\}^{-1/2}$.
Taking the infimum over feasible radii and couplings gives
\[
\Wp(G_m,H_0)\ge\{\log(1+b_m^{-1})\}^{-1/2}
\ge cm^{-1/2},
\]
where the last inequality follows from
$b_m^{-1}=16\cdot2^mD_m\le e^{Cm}$ and hence
$\log(1+b_m^{-1})\le C'm$ for $m\ge1$.
Choose $m = \lceil4L_{\varepsilon}\rceil$ as in the proof of Theorem~\ref{thm:fixed-truth} to obtain the deterministic claims. With $\varepsilon=(8n)^{-1/2}$, the Le Cam two-point argument as above proves the global risk lower bound~\eqref{eqn:dung_minimax_rate_prop_5}. 
\end{proof}

\paragraph{Finite smoothness.}
The same lower bounds remain valid in the case of continuous density, when the density nuisance class $\mathcal{H}_1$ is restricted to a class with bounded derivative condition. To see this, for an integer $r\ge1$, define
\[
\mathcal H_{1,r}
:=\left\{fU_K\in\mathcal H_1:
f\in C^r(K),\
\|\partial^\beta f\|_\infty\le1
\text{ for }1\le|\beta|\le r\right\}.
\]
In construction~\eqref{eqn:G_m_construction}, we replace $H_0=U_K$ and modify the perturbation sizes $b_m$ so that all alternative nuisance
distributions belong to $\mathcal H_{1,r}$. Choose $D_{m,r}\ge1$ satisfying
\[
1+\max_{|\beta|\le r}\sup_{s\in A,u\in K}
\left\{
|\partial_u^\beta R_m(s,u)|
+\|\nabla_s\partial_u^\beta R_m(s,u)\|
\right\}
\le D_{m,r}\le C_{d,r}^m.
\]
Such a bound follows from the coefficient estimate
$\|P_j\|_1\le3^j$ in Lemma~\ref{lem:multi-reproducer}. Replace $b_m$ throughout the continuous constructions by
\[
b_{m,r}:=\frac{2^{-m}}{32D_{m,r}},
\qquad b_{m,r}D_{m,r}\le\frac1{64}.
\]
For the alternatives in Theorem~\ref{thm:fixed-truth}(a),
the nuisance density becomes
\[
f_m^B(u)
=\frac{\tfrac12-b_{m,r}r_m^B(u)}
       {\tfrac12-b_{m,r}},
\qquad
r_m^B(u)=\int_A R_m(s,u)\,B(ds).
\]
For $1\le|\beta|\le r$,
\[
\|\partial^\beta f_m^B\|_\infty
\le\frac{b_{m,r}D_{m,r}}{\tfrac12-b_{m,r}}
\le\frac{3}{64}<1.
\]
Moreover,
\[
|f_m^B(u)-1|
\le\frac{b_{m,r}(1+D_{m,r})}{\tfrac12-b_{m,r}}
\le\frac{3}{32},
\]
so $f_m^BU_K\in\mathcal H_{1,r}$.

For the alternatives in Theorem~\ref{thm:fixed-truth}(b),
put $s=s_0+b_{m,r}v$. From the construction in~\eqref{eqn:dung_definition_of_alternative_prop_5}, noting that $H_0$ here is replaced by \textcolor{black}{$U_K$}, their nuisance density of $G_{m,v}$ is
\[
f_{m,v}(u)
=1-\{R_m(s,u)-R_m(s_0,u)\}.
\]
The line segment from $s_0$ to $s$ lies in $A$, so the
gradient bound gives, for every $|\beta|\le r$,
\[
\sup_{u\in K}
|\partial_u^\beta\{R_m(s,u)-R_m(s_0,u)\}|
\le b_{m,r}D_{m,r}\le\frac1{64}.
\]
Hence $f_{m,v}U_K\in\mathcal H_{1,r}$ as well.
Reproduction property in~\eqref{eq:multi-reproduction} guarantees that $G_{m,v}$ is a probability measure and moment matching of $G_{m,v}$ with $G_0$ up to order $m$.

The same modification applies to Proposition~\ref{prop:global-lower}.
Set
\[
G_m=b_{m,r}\delta_{s_0}+(1-b_{m,r})H_m,
\qquad H_m=f_mU_K,\qquad
f_m(u)=\frac{1-b_{m,r}R_m(s_0,u)}{1-b_{m,r}}.
\]
By the same bounds, $H_m\in\mathcal H_{1,r}$; in particular,
\[
\|\partial^\beta f_m\|_\infty
\le\frac{b_{m,r}D_{m,r}}{1-b_{m,r}}<1,
\qquad 1\le|\beta|\le r.
\]
Finally, the moment cancellations and the Hellinger bounds
\[
h(p_{G_m},p_{G_0})
\le\frac{CB_0^{m+1}}{\sqrt{(m+1)!}}
\]
remain unchanged. Since
\[
-\log b_{m,r}
=\log32+m\log2+\log D_{m,r}
\le C_{d,r}'m,
\]
the modified perturbations retain the same exponential order
in $m$. Choosing $m$ as in the original proofs therefore
gives the same lower rates, with constants that may now
depend on $r$.



\begin{proof}[Proof of Proposition~\ref{prop:light-atoms}]
By the definition of $G_\delta$, $G_\delta-G_0=\delta(\delta_z-G_0)$, therefore
\[
\TV(G_\delta,G_0)
=\delta\,\TV(\delta_z,G_0)\le\delta.
\]
Since squared Hellinger distance is bounded by total variation
and convolution with the Gaussian density contracts total
variation, we obtain
\[
h^2(p_{G_\delta},p_{G_0})
\le\TV(p_{G_\delta},p_{G_0})
\le\TV(G_\delta,G_0)
\le\delta.
\]
We next verify the location and weight of the added atom.
Since $s_0=(9/8)\mathbf1$ and $z=s_0+\frac14e_1$,
\[
z_1=\frac{11}{8},\qquad
z_r=\frac98\quad(r\ge2),\qquad
\|z-s_0\|=\frac14.
\]
Thus $z\in\Theta\cap V$. Moreover, $\supp H\subseteq K$,
and every $u\in K$ satisfies $u_1\le0$, so
\[
\|z-u\|\ge|z_1-u_1|\ge\frac{11}{8}
>\frac14=\|z-s_0\|.
\]
Hence $z$ is strictly closer to $s_0$ than to any point of
$\supp H$, placing it strictly inside the Voronoi cell of
$s_0$. Finally, $z\notin\{s_0\}\cup\supp H=\supp G_0$,
and therefore
\[
G_\delta(\{z\})
=(1-\delta)G_0(\{z\})+\delta\delta_z(\{z\})
=\delta.
\]
This completes our proof. 
\end{proof}

\begingroup\color{black}
\section{Proofs for Section~\ref{sec:unknown}}\label{app:unknown}

The main difference from Appendix~\ref{app:global} and Appendix~\ref{app:local} is that the two observation laws need not have the same Gaussian covariance. We first bound the covariance error by testing even moments. This allows us to write both laws with a common covariance and additional latent Gaussian displacements. We replace these displacements by compactly supported quadrature distributions with the same low-order moments. The Bernstein argument of Appendix~\ref{app:global} then gives the global bound, and localization gives the corrected moments. We then study the selector and prove the lower bounds. Throughout this appendix, $C$ and $c$ denote positive model constants, which may change from line to line. As in Appendix~\ref{app:global}, $\|P\|_1$ denotes the sum of the absolute values of the coefficients of a polynomial $P$.

\subsection{Polynomial testing and the covariance bound}\label{app:unknown-moments}

For a symmetric positive semidefinite matrix $\Omega$, let $Z_\Omega\sim N(0,\Omega)$ and define two operators $ \mathsf H_\Omega$ and $\mathsf P_\Omega$ such that for each polynomial $P$, 
\begin{equation}\label{eq:unknown-hermite-operator}
 \mathsf H_\Omega P(x):=\E P(x+\mathrm iZ_\Omega),\qquad\mathsf P_\Omega P(x):=\E P(x+Z_\Omega),\qquad\mathrm i^2=-1,
\end{equation}
Then $\mathsf H_\Omega P$ and $\mathsf P_{\Omega} P$ are real polynomial when $P$ has real coefficients. We can express $\mathsf H_\Omega P$ and $\mathsf P_{\Omega} P$ as
\begin{equation*}
    \mathsf H_\Omega P=\exp\{-\frac12\sum_{r,r'}\Omega_{rr'}\partial_r\partial_{r'}\}P, \quad \mathsf P_\Omega P=\exp\{\frac12\sum_{r,r'}\Omega_{rr'}\partial_r\partial_{r'}\}P.
\end{equation*}
where both exponential operators are indeed finite sums on polynomials. For instance, $\mathsf H_\Omega x_r=\mathsf P_\Omega x_r = x_r$ while $\mathsf H_\Omega(x_rx_{r'})=x_rx_{r'}-\Omega_{rr'}$, and $\mathsf P_\Omega(x_rx_{r'})=x_rx_{r'}+\Omega_{rr'}$. In particular, when $d=1$ and $v>0$, we have $\mathsf H_vx^k=v^{k/2}\He_k(x/\sqrt v)$, which is the scaled probabilists' Hermite polynomial $Q_k$ of the proof of Lemma~\ref{lem:moments} with $\sigma^2=v$.

\begin{lemma}\label{lem:unknown-testing}
Let $0\preceq\Omega\preceq\lambda_+I_d$, and let $P$ be a polynomial of total degree at most $M$. For every $(G,\Sigma)\in\mathcal T$,
\begin{equation}\label{eq:unknown-testing-l2}
 \left\{\int|\mathsf H_\Omega P(x)|^2p_{G,\Sigma}(x)\,dx\right\}^{1/2}\le\|P\|_1\exp\{C(M+1)\log(M+2)\}.
\end{equation}
If $\Sigma-\Omega\succeq0$, then
\begin{equation}\label{eq:unknown-testing-mean}
 \int\mathsf H_\Omega P(x)\,p_{G,\Sigma}(x)\,dx=\int P\,d\{G*N(0,\Sigma-\Omega)\}.
\end{equation}
Consequently, if $(G,\Sigma),(H,\Sigma')\in\mathcal T$ satisfy $\Omega\preceq\Sigma$ and $\Omega\preceq\Sigma'$, then
\begin{equation}\label{eq:unknown-testing}
 \left|\int P\,d\{G*N(0,\Sigma-\Omega)-H*N(0,\Sigma'-\Omega)\}\right|\le C\,h(p_{G,\Sigma},p_{H,\Sigma'})\,\|P\|_1\exp\{C(M+1)\log(M+2)\}.
\end{equation}
\end{lemma}

\begin{proof}
Let $X=\theta+Z_\Sigma$ with $\theta\sim G$, and take $Z_\Omega\sim N(0,\Omega)$ independent of $\theta$ and $Z_\Sigma$. Recall that $\|\theta\|\le R\sqrt d$ and that the eigenvalues of $\Sigma$ and $\Omega$ are at most $\lambda_+$. Write $\|Y\|_{L^q}=(\E|Y|^q)^{1/q}$.
For $Z\sim N(0,I_d)$, Minkowski's inequality gives
\[
\|\|Z\|\|_{L^{2M}}^2
=\left\|\sum_{r=1}^dZ_r^2\right\|_{L^M}
\le\sum_{r=1}^d(\E|Z_r|^{2M})^{1/M}
=d\{(2M-1)!!\}^{1/M}\le2dM.
\]
Since $\|\theta\|\le R\sqrt d$ and
$\|\Sigma^{1/2}\|_{\rm op},\|\Omega^{1/2}\|_{\rm op}
\le\sqrt{\lambda_+}$, another application of Minkowski's
inequality yields
\[
\begin{aligned}
\{\E(1+\|X\|+\|Z_\Omega\|)^{2M}\}^{1/(2M)}
&\le1+R\sqrt d
+\|\|Z_\Sigma\|\|_{L^{2M}}
+\|\|Z_\Omega\|\|_{L^{2M}}\\
&\le1+R\sqrt d+2\sqrt{2d\lambda_+M}
\le C\sqrt{M+1},
\end{aligned}
\]
where $C$ depends only on $d,R,\lambda_+$. Write $P(x)=\sum_{|\alpha|\le M}c_\alpha x^\alpha$.
For every $|\alpha|\le M$,
\[
|(X+\mathrm iZ_\Omega)^\alpha|
\le(\|X\|+\|Z_\Omega\|)^{|\alpha|}
\le(1+\|X\|+\|Z_\Omega\|)^M.
\]
Thus, summing over the coefficients gives $|P(X+\mathrm iZ_\Omega)|
\le\|P\|_1(1+\|X\|+\|Z_\Omega\|)^M.$ Since $\mathsf H_\Omega P(X)
=\E[P(X+\mathrm iZ_\Omega)\mid X]$, conditional Jensen's
inequality and the preceding moment bound imply
\[
\begin{aligned}
\left\{\E|\mathsf H_\Omega P(X)|^2\right\}^{1/2}
&\le\left\{\E|P(X+\mathrm iZ_\Omega)|^2\right\}^{1/2}  \le\|P\|_1
 \left\{\E(1+\|X\|+\|Z_\Omega\|)^{2M}\right\}^{1/2}\\
&\le\|P\|_1\{C\sqrt{M+1}\}^{M} \le\|P\|_1\exp\{C'(M+1)\log(M+2)\}.
\end{aligned}
\]
This proves equation~\eqref{eq:unknown-testing-l2} for $M\ge1$;
the case $M=0$ follows directly because $P$ is constant. To prove \eqref{eq:unknown-testing-mean}, we consider the generating function of $X+\mathrm iZ_\Omega$ conditioned on $\theta$ as
\[
 \E\exp\{z^\top(X+\mathrm iZ_\Omega)\}=\exp\{z^\top\theta+\tfrac12z^\top(\Sigma-\Omega)z\},\qquad z\in\R^d,
\]
which is the generating function of $\theta+N(0,\Sigma-\Omega)$. Differentiating the generating-function identity at $z=0$
gives, for every multi-index $\alpha$, we have $\E[(X+\mathrm iZ_\Omega)^\alpha\mid\theta]
=\E[(\theta+Z_{\Sigma-\Omega})^\alpha\mid\theta].$ By linearity, the same identity holds with the monomial
replaced by $P$. Taking expectation over $\theta\sim G$
therefore yields
\[
\int\mathsf H_\Omega P(x)\,p_{G,\Sigma}(x)\,dx
=\E P(\theta+Z_{\Sigma-\Omega})
=\int P\,d\{G*N(0,\Sigma-\Omega)\},
\]
which proves equation~\eqref{eq:unknown-testing-mean}.
Finally, let $Q=\mathsf H_\Omega P$, $p=p_{G,\Sigma}$ and $q=p_{H,\Sigma'}$. As in the proof of Lemma~\ref{lem:moments}, the Cauchy--Schwarz inequality and the fact that $(\sqrt p+\sqrt q)^2\le2(p+q)$ give
\[
 \Bigl|\int Q(p-q)\,dx\Bigr|\le2h(p,q)\Bigl\{\int Q^2(p+q)\,dx\Bigr\}^{1/2}.
\]
Applying~\eqref{eq:unknown-testing-l2} and~\eqref{eq:unknown-testing-mean} to both laws yields~\eqref{eq:unknown-testing}.
\end{proof}

The covariance assertion of the next lemma is the covariance part of \citet[Theorem~5]{BarilettoLeRinaldoHo2026}, which is stated there for the $L^1$ distance. The proof there also tests even moments in the direction of a leading eigenvector of $\Sigma-\Sigma'$. We include a proof in our notation, because the threshold and the constants of the lemma are used below.

\begin{lemma}[Covariance control]\label{lem:unknown-covariance}
There exist model constants $\varepsilon_0\in(0,e^{-e})$ and $C$ such that, for all $(G,\Sigma),(H,\Sigma')\in\mathcal T$ with $0<\varepsilon=h(p_{G,\Sigma},p_{H,\Sigma'})\le\varepsilon_0$,
\[
 \|\Sigma-\Sigma'\|_{\rm op}\le CL_\varepsilon^{-1}.
\]
If $p_{G,\Sigma}=p_{H,\Sigma'}$, then $\Sigma=\Sigma'$ and $G=H$.
\end{lemma}

\begin{proof}
We first consider two univariate mixtures whose mixing distributions are supported in $[-\bar R,\bar R]$, with variances $v\ge v'$ in $[\lambda_-,\lambda_+]$. Let the difference $t=v-v'$. Using the binomial expansion, we have 
\[
 \E(U+\sqrt tZ)^{2j}=\sum_{r=0}^j\binom{2j}{2r}t^r\,\E Z^{2r}\,\E U^{2j-2r}
\]

Every term in the expansion is nonnegative, so retaining the
term $r=j$ gives
$\E(U+\sqrt tZ)^{2j}\ge t^j(2j-1)!!$.
Moreover, estimation~\eqref{eq:unknown-testing} in Lemma~\ref{lem:unknown-testing}, applied with
$\Omega=v'$ and $P(u)=u^{2j}$, yields
\[
\begin{aligned}
t^j(2j-1)!!
&\le \E(U+\sqrt tZ)^{2j} \le \int u^{2j}\,H(du)
   +C\varepsilon\exp\{Cj\log(j+1)\}\\
&\le \bar R^{2j}
   +C\varepsilon\exp\{Cj\log(j+1)\},
\end{aligned}
\]
where the last inequality uses
$\supp H\subseteq[-\bar R,\bar R]$.
Let $j=\lfloor c_0L_\varepsilon\rfloor$ with $c_0>0$ small enough that
\[
 Cj\log(j+1)\le\log(1/\varepsilon)/2
\]
for all small $\varepsilon$. This is possible because $\log(j+1)\le\log\log(1/\varepsilon)$ for small $\varepsilon$. Decreasing the threshold $\varepsilon_0$ if necessary, we have $j\ge1$, and $C\varepsilon\exp\{Cj\log(j+1)\}\leq 1$. Moreover,
\[
 (2j-1)!!\ge j!\ge(j/e)^j,\qquad\bar R^{2j}+1\le(\bar R^2+1)^j,
\]
so taking $j$th roots gives $t\le e(\bar R^2+1)/j\le CL_\varepsilon^{-1}.$ When $v<v'$, we interchange the two mixtures.

We next consider general $d$. Since $\Sigma-\Sigma'$ is
symmetric, there is a unit vector $\xi \in \mathbb R^d$  such that $|\xi^\top(\Sigma-\Sigma')\xi|=\|\Sigma-\Sigma'\|_{\rm op}.$
Let $G_\xi=(u\mapsto\xi^\top u)_\#G$ and define $H_\xi$
similarly. The projected observation laws are Gaussian mixtures
with mixing distributions $G_\xi,H_\xi$ and variances $v_\xi=\xi^\top\Sigma\xi$, and
$v_\xi'=\xi^\top\Sigma'\xi$, which belong to $[\lambda_-,\lambda_+]$.
Moreover, $|\xi^\top u|\le\|u\|\le R\sqrt d$ on $\Theta$,
so both projected mixing distributions are supported in
$[-\bar R,\bar R]$, where $\bar R=R\sqrt d$.

By the data-processing inequality for Hellinger distance,
the projected densities satisfy
\[
h(p_{G_\xi,v_\xi},p_{H_\xi,v_\xi'})
\le h(p_{G,\Sigma},p_{H,\Sigma'})
=\varepsilon.
\]
Thus the preceding univariate argument applies with support
radius $\bar R$, using $\varepsilon$ as an upper bound
for the projected Hellinger distance. In particular, we also achieve 
\begin{equation*}
    |v_\xi-v_\xi'|^{j}\leq \bar R^{2j}
   +C\varepsilon\exp\{Cj\log(j+1)\}.
\end{equation*}
Using similar argument with $j=\lfloor c_0L_\varepsilon\rfloor$ as before gives
\[
\|\Sigma-\Sigma'\|_{\rm op}
=|v_\xi-v_\xi'|
\le CL_\varepsilon^{-1}.
\]

Finally, we prove the identifiability assertion. If the two densities are equal, then for every $j$, we have $C\varepsilon\exp\{Cj\log(j+1)\} = 0.$ Letting $j\to\infty$, we see that $|\xi^{\top}\Sigma\xi - \xi^{\top}\Sigma'\xi| = 0$ for all unit vector $\xi$, so $\Sigma=\Sigma'$. With $\Sigma=\Sigma'$, taking Fourier transforms of
$\phi_\Sigma*G=\phi_\Sigma*H$ gives
\[
e^{-\frac12t^\top\Sigma t}\widehat G(t)
=e^{-\frac12t^\top\Sigma t}\widehat H(t),
\qquad t\in\R^d.
\]
The Gaussian factor is strictly positive, so
$\widehat G(t)=\widehat H(t)$ for every $t$.
Uniqueness of characteristic functions therefore implies $G=H$.
\end{proof}

\subsection{Quadrature and compact proxies}\label{app:unknown-quadrature}

The next lemma replaces a small Gaussian displacement by a compactly supported one with the same polynomial moments up to a given degree. Its exponential moment bound is essential: a bound on the support alone would only give a displacement of order $(qt)^{1/2}$ rather than $t^{1/2}$.

\begin{lemma}[Sub-Gaussian quadrature]\label{lem:unknown-quadrature}
For every integer $q\ge2$ and every symmetric positive semidefinite matrix $\Omega$ with $t:=\|\Omega\|_{\rm op}>0$, there is a probability measure $Q_{q,\Omega}$ on $\R^d$, called \emph{sub-Gaussian quadrature} such that
\begin{enumerate}[label=(\alph*)]
\item its polynomial moments up to total degree $2q-1$ coincide with those of $N(0,\Omega)$;
\item its support is contained in the ball of radius $2\sqrt{dqt}$ around the origin;
\item for a constant $C_Q$ depending only on $d$, $\int\exp\{\|z\|^2/(C_Qt)\}\,Q_{q,\Omega}(dz)\le2$.
\end{enumerate}
We use the convention that $Q_{q,0}=\delta_0$. In particular, $Q_{q,\Omega}$ has mean zero and covariance $\Omega$, and $\Wp(F,F*Q_{q,\Omega})\le C_Q'\|\Omega\|_{\rm op}^{1/2}$ for every probability measure $F$ on a compact set, with $C_Q':=\sqrt{C_Q}$. In addition, when $d=1$ and $\Omega=t>0$, the measure can be
chosen so that, for every integer $k\ge0$,  
\begin{equation}
\label{eqn:dung_moment_estimation}
    \int z^{2k}\,Q_{q,t}(dz)\le t^k(2k-1)!!,
\end{equation}
with equality for $k<q$ and the convention $(-1)!!=1$.
\end{lemma}

\begin{proof}
We first construct a discrete distribution on $\R$ whose
moments through degree $2q-1$ agree with those of $N(0,1)$ and state its important properties. Let $z_1,\ldots,z_q$ be the zeros of $\He_q$.
The Gauss--Hermite quadrature formula provides weights
$w_1,\ldots,w_q>0$ such that
\begin{equation}
\label{eqn:dung_exactness_quadrupture}
\sum_{\ell=1}^q w_\ell P(z_\ell)
=\int_\R P(x)\phi(x)\,dx,
\qquad \deg P\le2q-1
\end{equation}
see \citet{Szego1975,WuYang2020}.
Taking $P\equiv1$ gives $\sum_{\ell=1}^q w_\ell=1$,
so we may define $Z_q$ by
$\Pr(Z_q=z_\ell)=w_\ell$. To bound its support, consider the symmetric matrix $J_q$ defined by
\[
(J_q)_{k,k+1}=(J_q)_{k+1,k}=\sqrt{k},
\qquad k=1,\ldots,q-1,
\]
with all other entries zero. The Hermite recurrence
$\He_{k+1}(x)=x\He_k(x)-k\He_{k-1}(x)$ implies
$\det(xI_q-J_q)=\He_q(x)$.
Thus each $z_\ell$ is an eigenvalue of $J_q$, and
\[
|z_\ell|
\le\|J_q\|_{\rm op}
\le\max_{1\le k\le q}\sum_{j=1}^q|(J_q)_{kj}|
\le2\sqrt q.
\]
Hence $|Z_q|\le2\sqrt q$ almost surely.

We next compare the even moments of $Z_q$ with those of the standard normal distribution. For $r\ge q$, let $J$ be the polynomial of degree at most $2q-1$ that interpolates $x^{2r}$ and its derivative at the $q$ nodes $z_1,\ldots,z_q$. The Hermite interpolation remainder is
\[
 x^{2r}-J(x)=\frac{(x^{2r})^{(2q)}(\xi_x)}{(2q)!}\prod_{l=1}^q(x-z_l)^2\ge0,
\]
since the $(2q)$th derivative of $x^{2r}$ is a nonnegative multiple of an even power. Integrating against the law of $Z\sim N(0,1)$ and using exactness for $J$, we obtain $\E Z_q^{2r}\le\E Z^{2r} = (2k-1)!!$ for $r\ge q$, while equality holds for $r<q$, which proves the estimation~\eqref{eqn:dung_moment_estimation}. Expanding the exponentials, monotone convergence then gives
\[
 \E e^{sZ_q^2}\le\E e^{sZ^2}=(1-2s)^{-1/2}
\]
for $0\le s<1/2$.

We return to the construction of $Q_{q,\Omega}$. Let $Z_q^{(d)}$ have $d$ independent coordinates distributed as $Z_q$, and let $Q_{q,\Omega}$ be the law of $\Omega^{1/2}Z_q^{(d)}$. A polynomial of total degree at most $2q-1$ in $\Omega^{1/2}Z_q^{(d)}$ has coordinate degrees at most $2q-1$. Hence the equation~\eqref{eqn:dung_exactness_quadrupture} applied to each coordinate and independence give~(a). The node bound and $\|\Omega^{1/2}\|_{\rm op}=\sqrt t$ give~(b). Moreover, for a sufficiently large $C_Q$, we have  $\|\Omega^{1/2}Z_q^{(d)}\|^2\le t\|Z_q^{(d)}\|^2=t\sum_{r=1}^d Z_{q,r}^2$, thus
\[
 \E\exp\{\|\Omega^{1/2}Z_q^{(d)}\|^2/(C_Qt)\}\le\prod_{r=1}^d\E\exp\{Z_{q,r}^2/C_Q\}\le(1-2/C_Q)^{-d/2}\le2,
\]
which proves~(c). It remains to prove the last bound. Let $U\sim F$, and let $Z\sim Q_{q,\Omega}$ be independent of $U$. By~(c), the coupling of $U$ with $U+Z$ satisfies the constraint in~\eqref{eq:psi2-orlicz-wasserstein} with $w=\sqrt{C_Qt}$, which proves the claim.
\end{proof}

\begin{lemma}[Compact proxies]\label{lem:unknown-proxies}
Let $(G,\Sigma),(H,\Sigma')\in\mathcal T$ with $0<\varepsilon=h(p_{G,\Sigma},p_{H,\Sigma'})\le\varepsilon_0$.  Let $E:=\Sigma-\Sigma'=E_+-E_-$ be the decomposition
into its positive and negative spectral parts, and set
$t:=\|E\|_{\rm op}$. For an integer $q\ge2$, let $\underline\Sigma:=\Sigma-E_+=\Sigma'-E_-$ and define two \emph{compact proxies} of $G$ and $H$ to be $G^{(q)}$ and $H^{(q)}$, respectively, as 
\[
 G^{(q)}:=G*Q_{q,E_+},\qquad H^{(q)}:=H*Q_{q,E_-}.
\]
For a sufficiently small model constant $\varepsilon_0$, we have $\lambda_-I_d/2\preceq\underline\Sigma\preceq\lambda_+I_d$. Moreover, if $q\le C_0L_\varepsilon$, then $G^{(q)}$ and $H^{(q)}$ are supported in a fixed cube $\Theta_*:=[-R_*,R_*]^d$, where $R_*$ depends only on model constants and $C_0$, and for every polynomial $P$ of total degree $M\le2q-1$,
\begin{equation}\label{eq:unknown-proxies}
 \left|\int P\,d(G^{(q)}-H^{(q)})\right|\le C\varepsilon\|P\|_1\exp\{C(M+1)\log(M+2)\}.
\end{equation}
\end{lemma}

\begin{proof}
By Lemma~\ref{lem:unknown-covariance}, we have $t\le C/L_\varepsilon$, so $t\le\lambda_-/2$ for sufficiently small $\varepsilon$. Together with $0\preceq E_+,E_-\preceq tI_d$, we have $\lambda_-I_d/2\preceq\underline\Sigma\preceq\lambda_+I_d$. By Lemma~\ref{lem:unknown-quadrature}(b), the supports of $Q_{q,E_\pm}$ have radius at most $2\sqrt{dqt}$. This radius is bounded uniformly when $q\le C_0L_\varepsilon$, which implies a universal constant $R_*$ such that $G^{(q)}$ and $H^{(q)}$ are supported in $\Theta_*=[-R_*,R_*]^d$. 

It remains to prove~\eqref{eq:unknown-proxies}. By Lemma~\ref{lem:unknown-quadrature}(a) and the binomial expansion, $G^{(q)}$ and $G*N(0,E_+)$ have the same moments up to degree $2q-1$. Indeed, for every multi-index $\alpha$ with $|\alpha|\le2q-1$,
the multivariate binomial expansion gives
\[
\begin{aligned}
\int x^\alpha\,G^{(q)}(dx)
&=\iint(u+z)^\alpha\,G(du)Q_{q,E_+}(dz)=\sum_{\beta\le\alpha}\binom{\alpha}{\beta}
 \left(\int u^{\alpha-\beta}\,G(du)\right)
 \left(\int z^\beta\,Q_{q,E_+}(dz)\right)\\
&=\sum_{\beta\le\alpha}\binom{\alpha}{\beta}
 \left(\int u^{\alpha-\beta}\,G(du)\right)
 \left(\int z^\beta\,N(0,E_+)(dz)\right)=\int x^\alpha\,\{G*N(0,E_+)\}(dx),
\end{aligned}
\]
where the third equality follows from
Lemma~\ref{lem:unknown-quadrature}(a), since
$|\beta|\le|\alpha|\le2q-1$.
Similarly, $H^{(q)}$ and $H*N(0,E_-)$ have the same moments up to this degree. Thus, for any polynomial $P$ of total degree $M\leq 2q-1$, the left-hand-side of equation~\eqref{eq:unknown-proxies} can be expressed as 
\begin{equation*}
    \left|\int Pd\left\{G*N(0,E_+)-H*N(0,E_-)\right\}\right|
\end{equation*}
Moreover, we have $\Sigma-\underline\Sigma=E_+$ and $\Sigma'-\underline\Sigma=E_-$.
Therefore, Lemma~\ref{lem:unknown-testing} with $\Omega=\underline\Sigma$ proves~\eqref{eq:unknown-proxies}, with the original Hellinger distance $\varepsilon$ on the right side.
\end{proof}

\begin{proof}[Proof of Theorem~\ref{thm:unknown-global}]
The covariance bound and the identifiability assertion are proved in Lemma~\ref{lem:unknown-covariance}. It remains to bound $\Wp(G,H)$, so let $0<\varepsilon=h(p_{G,\Sigma},p_{H,\Sigma'})\le\varepsilon_0$. We apply the proof of Theorem~\ref{thm:global} to the compact proxies $G^{(p)}$ and $H^{(p)}$ constructed in Lemma~\ref{lem:unknown-proxies}.

Let $m=\lfloor c_0L_\varepsilon\rfloor$ and $q=(d+2)m+2$, where $0<c_0\le1$ is fixed below. Since $q\le2(d+3)L_\varepsilon$, we can apply Lemma~\ref{lem:unknown-proxies} with $C_0=2(d+3)$. This lemma asserts that there exists a cube $\Theta_*=[-R_*,R_*]^d$ that does not depend on $c_0$ such that $G^{(q)}$ and $H^{(q)}$ are supported in $\Theta_*$. Let $T_*(x)=(x+R_*\one)/(2R_*)$, which maps $\Theta_*$ onto $[0,1]^d$. Let $G'=T_{*\#}G^{(q)}$ and $H'=T_{*\#}H^{(q)}$, and let $\delta_m=\TV(B_mG',B_mH')$, with the Bernstein operator $B_m$ of Appendix~\ref{app:global}. As in the proof of Theorem~\ref{thm:global}, the triangle inequality, Lemma~\ref{lem:bern-coupling} and the last bound of Lemma~\ref{lem:orlicz-basic} give
\[
 \Wp(G',H')\le\frac{2C_d}{\sqrt m}+\frac{\sqrt d}{\sqrt{\log(1+1/\delta_m)}}.
\]

We next bound $\delta_m$. With the Bernstein basis polynomials $b_j$ of the proof of Lemma~\ref{lem:bern-tv}, we have
\[
 B_mG'(\{j/m\})=\int b_j\,dG'=\int b_j\circ T_*\,dG^{(q)}.
\]
The coefficient norms of the coordinates of $T_*$ and of $\one-T_*$ are at most the model constant $\beta_0:=(1+R_*)/(2R_*)$. Hence submultiplicativity and the binomial identity give
\[
 \sum_j\|b_j\circ T_*\|_1\le(2\beta_0)^{dm}.
\]
Each $b_j\circ T_*$ has degree at most $dm\le2q-1$. Therefore, by Lemma~\ref{lem:unknown-proxies},
\[
 \delta_m=\frac12\sum_j\Bigl|\int b_j\circ T_*\,d(G^{(q)}-H^{(q)})\Bigr|\le C\varepsilon\exp\{Cm\log(m+1)\}.
\]

As in the proof of Theorem~\ref{thm:global}, we have $m\log(m+1)\le c_0\log(1/\varepsilon)$ for small $\varepsilon$. Choosing $c_0$ small enough, we get $\delta_m\le e^{-\log(1/\varepsilon)/2}$,
so that $\log(1+1/\delta_m)\ge\log(1/\varepsilon)/2\ge L_\varepsilon/2$, while $m\ge c_0L_\varepsilon/2$ after decreasing $\varepsilon_0$. Thus
\[
 \Wp(G',H')\le CL_\varepsilon^{-1/2}.
\]
The affine map $T_*$ multiplies distances by $1/(2R_*)$ (compare~\eqref{eq:reduction}), so
\[
 \Wp(G^{(q)},H^{(q)})=2R_*\Wp(G',H')\le CL_\varepsilon^{-1/2}.
\]
Finally, we compare the proxies with $G$ and $H$. By Lemma~\ref{lem:unknown-quadrature} and $\|E_\pm\|_{\rm op}\le t\le C/L_\varepsilon$, we have
\[
 \Wp(G,G^{(q)})+\Wp(H,H^{(q)})\le2C_Q'(C/L_\varepsilon)^{1/2}.
\]
The triangle inequality for $\Wp$ (Lemma~\ref{lem:orlicz-basic}) completes the proof.
\end{proof}

\subsection{Localization with the covariance correction}\label{app:unknown-local}

The next lemma is the analogue of Lemma~\ref{lem:localized} for two different covariances. It compares the forward Gaussian moments $\mathsf P_{E_+}f$ and $\mathsf P_{E_-}f$ of a polynomial $f$, defined in~\eqref{eq:unknown-hermite-operator}. When $\Sigma=\Sigma_0$, both operators are the identity.

\begin{lemma}[Corrected localized moments]\label{lem:unknown-localized}
Fix an integer $J\ge2$. Then there exist constants $\varepsilon_0\in(0,e^{-e})$, $C_J$ and $c_J>0$, depending only on $J$ and on model constants, such that the following holds for every $G_0$ as in~\eqref{eq:truth}, every isolated atom $\theta_i^0$ of $G_0$, every $\Sigma_0\in\mathcal S$, and every $(G,\Sigma)\in\mathcal T$ with $h(p_{G,\Sigma},p_{G_0,\Sigma_0})\le\varepsilon\le\varepsilon_0$. With $E:=\Sigma-\Sigma_0=E_+-E_-$, for every polynomial $f$ of degree at most $J$,
\begin{equation}\label{eq:unknown-localized}
 \left|\int_{V_i}\mathsf P_{E_+}f\,dG-p_i^0\,\mathsf P_{E_-}f(\theta_i^0)\right|\le C_J\|f\|_1\exp(-c_J\Delta_i^2L_\varepsilon).
\end{equation}
\end{lemma}

\begin{proof}
By homogeneity, we may assume $\|f\|_1\le1$. We may also assume $h(p_{G,\Sigma},p_{G_0,\Sigma_0})>0$: otherwise $(G,\Sigma)=(G_0,\Sigma_0)$ by Theorem~\ref{thm:unknown-global}, and the left side of~\eqref{eq:unknown-localized} vanishes, as $G_0$ restricted to $V_i$ is $p_i^0\delta_{\theta_i^0}$. Notice that $\Delta_i\le D\le D_0$, since $G_0$ has at least two atoms. Put $r=\Delta_i/32$, $\theta_0=\theta_i^0$, $p=p_i^0$ and $t=\|E\|_{\rm op}$. Using Theorem~\ref{thm:unknown-global}, equation~\eqref{eq:remote-control} and the same argument as in the proof of Theorem~\ref{thm:local}(a), we have
\begin{equation}\label{eq:unknown-local-inputs}
 t\le C/L_\varepsilon,\qquad G(\cO_a)\le C\exp(-ca^2L_\varepsilon),\qquad a>0.
\end{equation}
We approximate both terms on the left side of~\eqref{eq:unknown-localized} by integrals of a localized polynomial against compact proxies. To do this, let $m=\lfloor c_0L_\varepsilon\rfloor$ and $q=(d+2)m+J+2$, where $0<c_0\le1$ is fixed below and the threshold $\varepsilon_0$ is small enough that $m\ge1$. Since $q\le C_JL_\varepsilon$, Lemma~\ref{lem:unknown-proxies} places $G^{(q)}=G*Q_{q,E_+}$ and $G_0^{(q)}=G_0*Q_{q,E_-}$ in a fixed cube $\Theta_*$ with diameter $D_*$. This cube is chosen before $c_0$ is decreased. Let $Z_+\sim Q_{q,E_+}$ and $Z_-\sim Q_{q,E_-}$ be independent of $\theta\sim G$. Noting that for $2q-1\ge J$, Lemma~\ref{lem:unknown-quadrature}(a) gives
\[
 \E f(\theta+Z_+)=\mathsf P_{E_+}f(\theta),\qquad\E f(\theta_0+Z_-)=\mathsf P_{E_-}f(\theta_0).
\]
Therefore, the left side of equation~\eqref{eq:unknown-localized} becomes 
\begin{equation}
\label{eqn:dung_another_expression_for_LHS}
    \left|\int_{V_i}\mathsf P_{E_+}f\,dG-p_i^0\,\mathsf P_{E_-}f(\theta_i^0)\right| = \left|\int_{V_i}\mathbb{E} f(\cdot + Z_+)\,dG-p_i^0\cdot\E f(\theta_0+Z_-)\right|.
\end{equation}
We estimate each terms in the right side of equation~\eqref{eqn:dung_another_expression_for_LHS}. Let $S$ be the polynomial of Lemma~\ref{lem:localizer}, applied on $\Theta_*$ rather than $\Theta$, with center $\theta_0$ and radius $2r$, as the proof of that lemma only uses that the set is bounded and contains $\theta_0$, with $D$ replaced by $D_*$, moreover, we have $\theta_0\in\Theta\subseteq\Theta_*$ and $2r=\Delta_i/16\le D_0/16\le D_*/2.$ Thus $S$ has degree at most $2m$, $0\le S\le1$ on $\Theta_*$ and $\|S\|_1\le B_*^m$ for a model constant $B_*$. Moreover, with $\kappa=4c_Sr^2/D_*^2$, we have
\[
 |1-S(x)|\le e^{-\kappa m}\quad\text{if }\|x-\theta_0\|\le2r,\qquad S(x)\le e^{-\kappa m}\quad\text{if }\|x-\theta_0\|\ge4r,\qquad x\in\Theta_*.
\]
For the integral of $\mathbb Ef(\theta + Z_{+})$, Markov's inequality and~\eqref{eq:unknown-local-inputs} give
\[
 \Pr(\|Z_+\|>r)\le2\exp\{-r^2/(C_Qt)\}\le2\exp(-cr^2L_\varepsilon),
\]
and this probability is zero when $E_+=0$. Similarly, we obtain the bound $\Pr(\|Z_{-}\|>r)\leq 2\exp(-cr^2L_\varepsilon)$. Now we partition $\Theta$ into
\[
 N_1=\{\|\theta-\theta_0\|\le r\},\qquad N_2=\{r<\|\theta-\theta_0\|\le5r\},\qquad N_3=\{\|\theta-\theta_0\|>5r\}.
\]
Denote $O_J(\eta)$ a quantity bounded in absolute value by $C_J\eta$. On $N_1\cap\{\|Z_+\|\le r\}$, the displaced location $\theta+Z_+$ is within $2r$ of $\theta_0$, so $|f(\theta)S(\theta+Z_+)| \leq O_J(e^{-\kappa m})$. On $N_3\cap\{\|Z_+\|\le r\}$, the displaced location is farther than $4r$ from $\theta_0$, therefore $|f(\theta)S(\theta+Z_+)| \leq O_J(e^{-\kappa m})$. Every $\theta\in N_2$ is at distance more than $r$ from $\theta_0$ and at least $\Delta_i-5r=27r$ from $S_0\setminus\{\theta_0\}$. Thus $N_2\subseteq\cO_r$, and~\eqref{eq:unknown-local-inputs} gives
\[
 G(N_2)\le C\exp(-cr^2L_\varepsilon).
\]
Consequently, we obtain
\begin{equation}
\label{eqn:dung_estimation_for_fS_dG_q}
 \int fS\,dG^{(q)}=\int \mathbb{E}f(\theta + Z_+)\,G(d\theta)  = \int_{N_1}\E f(\theta+Z_+)\,G(d\theta)+O_J(\eta),\qquad   
\end{equation}
where $\eta:=e^{-\kappa m}+\exp(-cr^2L_\varepsilon)$. In addition, since $r<\Delta_i/2$, we have $N_1\subseteq V_i$. Moreover, every $\theta\in V_i\setminus N_1$ satisfies $\dist(\theta,S_0)>r$, since $\theta_0$ is its closest point of $S_0$. It then follows from~\eqref{eq:unknown-local-inputs} that
\[
 G(V_i\setminus N_1)\le C\exp(-cr^2L_\varepsilon).
\]
Since $\E f(\theta+Z_+)$ is bounded for $\theta\in\Theta$, equation~\eqref{eqn:dung_estimation_for_fS_dG_q} implies 
\begin{equation}
\label{eqn:dung_final_estimation_for_fS_dG_q}
    \int_{V_1}\E f(\theta+Z_+)\,G(d\theta) = \int fS\,dG^{(q)} + O_J(\eta). 
\end{equation}
For the term $p_i^0\cdot\E f(\theta_0+Z_-)$, noting that $\theta_0 \in N_1$ while every other point of $S_0$ is at distance at least $\Delta_i=32r$ from $\theta_0$, hence, on $\{\|Z_-\|\le r\}$, outside the outer ball. Thus the same argument gives
\begin{equation}
\label{eqn:dung_second_term_fS_integral}
    \int fS\,dG_0^{(q)}=p_1^{0}\,\E f(\theta_0+Z_-)+O_J(\eta).
\end{equation}
The polynomial $fS$ has degree at most $2m+J\le2q-1$ and $\|fS\|_1\le B_*^m$, so Lemma~\ref{lem:unknown-proxies} gives
\begin{equation}\label{eq:unknown-local-observation}
 \Bigl|\int fS\,d(G^{(q)}-G_0^{(q)})\Bigr|\le C_J\varepsilon\exp\{C_J(m+1)\log(m+2)\}\le C_J\varepsilon^{1/2}
\end{equation}
for all small $\varepsilon$, after decreasing $c_0$, where the constants do not depend on $\theta_0$ or $r$, since $\theta_0$ ranges over the bounded set $\Theta$.

Combining the estimations in \eqref{eqn:dung_final_estimation_for_fS_dG_q}, \eqref{eqn:dung_second_term_fS_integral} and \eqref{eq:unknown-local-observation}, we obtain the upper bound for left side of equation~\eqref{eq:unknown-localized} as $C_J\{\varepsilon^{1/2}+e^{-\kappa m}+\exp(-cr^2L_\varepsilon)\}.$ Here $m\ge c_0L_\varepsilon/2$, $r=\Delta_i/32$ and $D_*$ is fixed. Moreover, since $\Delta_i\le D_0$, we have $\varepsilon^{1/2}\le\exp(-c\Delta_i^2L_\varepsilon)$ for all small $\varepsilon$, uniformly in the gap. This proves~\eqref{eq:unknown-localized}.


\end{proof}

\begin{proof}[Proof of Theorem~\ref{thm:unknown-local}]
We use the notation as in Lemma~\ref{lem:unknown-localized}. If $h(p_{G,\Sigma},p_{G_0,\Sigma_0})=0$, then $(G,\Sigma)=(G_0,\Sigma_0)$ by Theorem~\ref{thm:unknown-global}, and all claims are trivial. We therefore suppose otherwise. By Theorem~\ref{thm:unknown-global}, we have
\[
 \|\Sigma-\Sigma_0\|_{\rm op}\le C_4L_\varepsilon^{-1},\qquad\Wp(G,G_0)\le w:=C_4L_\varepsilon^{-1/2}.
\]
As in the proof of Theorem~\ref{thm:local}, Proposition~\ref{prop:mass-control} and the inequality $\min\{1,(e^x-1)^{-1}\}\le e^{1-x}$ give
\[
 G(\cO_a)\le e\exp(-a^2L_\varepsilon/C_4^2),\qquad|G(V_\cC)-G_0(\cC)|\le e\exp\{-\Delta_\cC^2L_\varepsilon/(4C_4^2)\},
\]
which proves~(a) and~(b).

We next prove~(c). Lemma~\ref{lem:unknown-localized} holds for $\varepsilon\le\varepsilon_1$, with a threshold $\varepsilon_1\le\varepsilon_0$ that depends only on model constants. For $\varepsilon_1<\varepsilon\le\varepsilon_0$, the bounds in~(c) hold after enlarging $A$, because in this range $L_\varepsilon\le L_{\varepsilon_1}$ and $\Delta_i\le D_0$, so $\exp(-c\Delta_i^2L_\varepsilon)$ is bounded below by a positive model constant. Moreover, we have
\[
 |M_i(G)-p_i^0|\le1,\qquad\|b_i(G)\|\le D_0,\qquad\|\Xi_i(G)+M_i(G)(\Sigma-\Sigma_0)\|_{\rm op}\le D_0^2+\lambda_+.
\]
We may therefore assume $\varepsilon\le\varepsilon_1$. We apply Lemma~\ref{lem:unknown-localized} with $J=2$ to the polynomials $1$, $u_r-\theta_{i,r}^0$ and $(u_r-\theta_{i,r}^0)(u_{r'}-\theta_{i,r'}^0)$. Their coefficient norms are bounded, since $\theta_i^0\in\Theta$. Their forward Gaussian moments are
\[
 \mathsf P_\Omega1=1,\qquad\mathsf P_\Omega(u_r-\theta_{i,r}^0)=u_r-\theta_{i,r}^0,\qquad
 \mathsf P_\Omega\{(u_r-\theta_{i,r}^0)(u_{r'}-\theta_{i,r'}^0)\}=(u_r-\theta_{i,r}^0)(u_{r'}-\theta_{i,r'}^0)+\Omega_{rr'}.
\]
Hence the three comparisons in~\eqref{eq:unknown-localized} are, respectively, $M_i(G)-p_i^0$, the $r$th coordinate of $b_i(G)$ and the $(r,r')$ entry of $\Xi_i(G)+M_i(G)E_+-p_i^0E_-$. Bounding the entries, we obtain
\[
 |M_i(G)-p_i^0|+\|b_i(G)\|+\|\Xi_i(G)+M_i(G)E_+-p_i^0E_-\|_{\rm op}\le C\exp(-c\Delta_i^2L_\varepsilon).
\]
Finally, we have the exact identity
\[
 \Xi_i(G)+M_i(G)E=\Xi_i(G)+M_i(G)E_+-p_i^0E_-+(p_i^0-M_i(G))E_-.
\]
Together with $\|E_-\|_{\rm op}\le\lambda_+$, this proves~(c), including the sign of the correction.

For~(d), the bound $\delta_i\le p_i^0/2$ and the mass bound in~(c) give $M_i(G)\ge p_i^0/2.$ Dividing the first-moment and corrected second-moment bounds in the bounds~\eqref{eqn:dung_moment_bound_unknown_variance} by $M_i(G)$ yields~\eqref{eq:unknown-normalized}. For every unit vector $\xi$, we have $\xi^\top\Xi_i(G)\xi\ge0$, so that
\[
 \xi^\top E\xi\le\xi^\top\{\Xi_i(G)/M_i(G)+E\}\xi\le2\delta_i/p_i^0.
\]
Taking the supremum over $\xi$ gives the first bound in~\eqref{eq:unknown-one-sided}. Taking the trace in~\eqref{eq:unknown-normalized}, we get
\[
 |R_i(G)^2+\operatorname{tr}E|\le2d\delta_i/p_i^0.
\]
Since $|\operatorname{tr}E|\le d\|E\|_{\rm op}$, this gives the second bound in~\eqref{eq:unknown-one-sided}. Using Theorem~\ref{thm:unknown-global}, we obtain final assertion.
\end{proof}

\begin{proof}[Proof of the bounds~\eqref{eq:unknown-transfer}]
On $\cE_n$, for $n$ sufficiently large, we have $h(p_{\widetilde G_n,\widetilde\Sigma_n},p_{G_0,\Sigma_0})\le n^{-\kappa}\le\varepsilon_0$. Moreover, as in the proof of Corollary~\ref{cor:transfer}, we have $L_{n^{-\kappa}}\ge\kappa a_n.$ Hence, since $L_\varepsilon$ decreases in $\varepsilon$, Theorem~\ref{thm:unknown-global} and Theorem~\ref{thm:unknown-local} hold on $\cE_n$ with $L_\varepsilon$ replaced by $\kappa a_n$. In particular, we have
\[
 \delta_i\le\delta_{i,n}^{(\kappa)}\le p_i^0/2.
\]
On $\cE_n^c$, the losses are bounded on the compact parameter set: 
\begin{equation*}
    |M_i(\widetilde G_n)-p_i^0| \leq 1, \quad \|\bar\theta_i(\widetilde G_n)-\theta_i^0\| \leq D, \quad \|\widetilde\Sigma_n-\Sigma_0\|_{\rm op} \leq D^2. 
\end{equation*}
Splitting each expectation on $\cE_n$ and on its complement, as in the proof of Theorem~\ref{thm:npmle}, gives~\eqref{eq:unknown-transfer}, where the bound for $\E_{G_0,\Sigma_0}R_i(\widetilde G_n)^2$ uses the last inequality in~\eqref{eq:unknown-one-sided}.
\end{proof}

The next lemma gives the corrected moments on the window of Section~\ref{sec:unknown-lower}, uniformly over the class $\mathcal F_\Sigma$. Throughout it, $d=1$ and $\Theta,K,A,V,s_0$ are as in Section~\ref{sec:unknown-lower}.

\begin{lemma}\label{lem:unknown-window}
There are numerical constants $C$, $c$ and $\varepsilon_0>0$ such that, for every $(G_0,v_0)\in\mathcal F_\Sigma$ with $G_0=w\delta_s+(1-w)H$, and every $(G,v)\in\cM(\Theta)\times[1/2,2]$ with $0<\varepsilon=h(p_{G,v},p_{G_0,v_0})\le\varepsilon_0$, the quantities
\[
 M_V:=G(V),\qquad b_V:=\int_V(u-s)\,G(du),\qquad\Xi_V:=\int_V(u-s)^2\,G(du)
\]
satisfy
\[
 |M_V-w|+|b_V|+|\Xi_V+M_V(v-v_0)|\le C\exp(-cL_\varepsilon).
\]
\end{lemma}
\begin{proof}
We first obtain corrected polynomial moments on $V$, and then
evaluate them for $1$, $u-s$, and $(u-s)^2$.
Put
\[
r=\frac1{32},\qquad
e_+=(v-v_0)_+,\qquad e_-=(v_0-v)_+,
\qquad t=|v-v_0|.
\]
Theorem~\ref{thm:unknown-global} and the transport-tail bound give $t\le \frac{C}{L_\varepsilon}$, and $G\{u:\dist(u,\supp G_0)>r\}
\le C e^{-cL_\varepsilon}$. Uniformly over $s\in A$, we have $B(s,5r)\subset V$ and
$\dist(s,K)\ge32r$. In particular, with
$N=\{u\in\Theta:|u-s|\le r\}$, we have $G(V\setminus N)\le C e^{-cL_\varepsilon}$,
because every point of $V\setminus N$ has distance greater
than $r$ from $s$ and greater than $1/2$ from $K$. Choose $m=\lfloor c_0L_\varepsilon\rfloor$ and $q=3m+4$,
where $c_0>0$ is sufficiently small, and define $G^{(q)}=G*Q_{q,e_+}$ and
$G_0^{(q)}=G_0*Q_{q,e_-}$. Lemma~\ref{lem:unknown-proxies} places both measures in a fixed compact interval $\Theta_*$. Let $S$ be the polynomial
localizer used in the proof of Lemma~\ref{lem:unknown-localized},
centered at $s$, so that
\[
\deg S\le2m,\qquad \|S\|_1\le B_*^m,\qquad 0\le S\le1,
\]
and, on $\Theta_*$,
\[
|1-S(x)|\le e^{-\kappa m}\quad\text{if }|x-s|\le2r,
\qquad
S(x)\le e^{-\kappa m}\quad\text{if }|x-s|\ge4r,
\]
where $\kappa>0$ is fixed.

For any of the three polynomials
$f(u)=1$, $u-s$, or $(u-s)^2$, the same argument as
in Lemma~\ref{lem:unknown-localized} gives
\[
\begin{aligned}
\left|\int fS\,dG^{(q)}
      -\int_V\mathsf P_{e_+}f(u)\,G(du)\right|
\le Ce^{-cL_\varepsilon}, \quad \left|\int fS\,dG_0^{(q)}
      -w\,\mathsf P_{e_-}f(s)\right|
\le Ce^{-cL_\varepsilon}.
\end{aligned}
\]

Since $\deg(fS)\le2m+2\le2q-1$ and the coefficient norms of
these three $f$ are uniformly bounded,
Lemma~\ref{lem:unknown-proxies} yields
\[
\left|\int fS\,d(G^{(q)}-G_0^{(q)})\right|
\le C\varepsilon\exp\{C(m+1)\log(m+2)\}
\le C\varepsilon^{1/2},
\]
after decreasing $c_0$. Combining these estimates gives
\[
\left|\int_V\mathsf P_{e_+}f(u)\,G(du)
      -w\,\mathsf P_{e_-}f(s)\right|
\le Ce^{-cL_\varepsilon}.
\]

For $e\ge0$, the operator $\mathsf P$ defined in \eqref{eq:unknown-hermite-operator} applied to these polynomials satisfies
\[
\mathsf P_e1=1,\qquad
\mathsf P_e(u-s)=u-s,\qquad
\mathsf P_e\{(u-s)^2\}=(u-s)^2+e.
\]
Applying the preceding comparison to the three polynomials
therefore gives
\[
|M_V-w|+|b_V|
+|\Xi_V+M_Ve_+-we_-|
\le Ce^{-cL_\varepsilon}.
\]
Finally, since $e_+-e_-=v-v_0$,
\[
\Xi_V+M_V(v-v_0)
=\Xi_V+M_Ve_+-we_-+(w-M_V)e_-.
\]
The additional term is bounded by
$\frac32|M_V-w|$, because $e_-\le|v-v_0|\le3/2$.
Absorbing this term into the constant proves the claim.

\end{proof}


\subsection{Gaussian smoothing of moment-matched clusters}\label{app:unknown-compensation}

The constructions of Proposition~\ref{prop:unknown-obstruction} and of Lemma~\ref{lem:unknown-variance} below compare Gaussian convolutions of measures with unbounded support. We therefore use the following version of the factorial bound of Lemma~\ref{lem:multi-factorial}, which only requires an absolute moment.

\begin{lemma}[Integrated Taylor remainder]\label{lem:unknown-taylor}
Let $F,F'$ be probability measures on $\R$ with finite absolute moments of order $r\ge1$, whose moments of order up to $r-1$ coincide. Then, for every $v>0$,
\[
 \int|\phi_v*F-\phi_v*F'|\,dx\le\frac{v^{-r/2}}{\sqrt{r!}}\left\{\int|u|^r\,F(du)+\int|u|^r\,F'(du)\right\},
\]
and $h^2(\phi_v*F,\phi_v*F')$ is at most half the right side.
\end{lemma}

\begin{proof}
For fixed $x$ and $u$, Taylor's formula with integral remainder gives
\[
 \phi_v(x-u)=\sum_{j=0}^{r-1}\frac{(-u)^j}{j!}\phi_v^{(j)}(x)+\underbrace{\frac{(-u)^r}{(r-1)!}\int_0^1(1-s)^{r-1}\phi_v^{(r)}(x-su)\,ds}_{=:R_r(x,u)}.
\]
The polynomial terms cancel after integration against $F-F'$ as $F$ and $F'$ have coincide moment up to order $r-1$. The absolute value of the remaining signed integral $\phi_v * (F-F')$ is at most the sum of the two absolute remainder integrals $R_r(x,u)$. Tonelli's theorem gives
\[
\begin{aligned}
\int_\R|\phi_v*F-\phi_v*F'|(x)\,dx
&\le \int_\R\int_\R |R_r(x,u)|\,(F+F')(du)\,dx\\
&\le \frac1{(r-1)!}
\int_\R |u|^r
\left[
\int_0^1(1-s)^{r-1}
\left\{\int_\R|\phi_v^{(r)}(x-su)|\,dx\right\}ds
\right](F+F')(du)\\
&=\frac{1}{r!}\int|\phi_v^{(r)}|\,dx
\int_\R |u|^r\,(F+F')(du).
\end{aligned}
\]
Since $\phi_v^{(r)}(x)=(-1)^rv^{-r/2}\He_r(x/\sqrt v)\phi_v(x)$, the Cauchy--Schwarz inequality and the orthogonality of the Hermite polynomials give, with $Z\sim N(0,1)$,
\[
 \int|\phi_v^{(r)}|\,dx=v^{-r/2}\E|\He_r(Z)|\le v^{-r/2}\sqrt{r!}.
\]
This proves the first bound, and the last assertion follows from $h^2\le\TV$.
\end{proof}

\begin{proof}[Proof of Proposition~\ref{prop:unknown-obstruction}]
We first construct $G_\star$ and the pairs $(G_m,v_m)$, and then prove the density bound and the Wasserstein bound. Let
\[
 H_\infty:=\sum_{j\ge1}2^{-j}\delta_{-1/2-1/(2j)},\qquad G_\star:=\tfrac12\delta_1+\tfrac12H_\infty.
\]
The atoms of $H_\infty$ lie in $[-1,-1/2)$ and accumulate at $-1/2$. The Voronoi cell of the atom $\theta_1^0=1$ is therefore $V_1=[1/4,2]$, since the point $1/4$ is equidistant from $1$ and from the set other atoms $\{-1/2-1/(2j),1\leq j< \infty\}$. Let $t=t_m=(256m)^{-1}$ and $v_m=1-t$, let $Q=Q_{m,t}$ be the scalar quadrature distribution of Lemma~\ref{lem:unknown-quadrature}, and let $G_m:=G_\star*Q$. By Lemma~\ref{lem:unknown-quadrature}(b), the support of $Q$ lies in
\[
 [-2\sqrt{mt},2\sqrt{mt}]=[-1/8,1/8].
\]
Thus $G_m$ is supported in $[-9/8,9/8]\subseteq\Theta$. The cluster around $1$ lies in $[7/8,9/8]\subseteq V_1$, and the shifted nuisance atoms lie in $[-9/8,-3/8]$, outside $V_1$. Moreover, $G_m$ is countably discrete with infinitely many atoms. Since $Q$ has mean zero and variance $t$, we have
\[
 M_1(G_m)=1/2,\qquad\bar\theta_1(G_m)=1,\qquad R_1(G_m)^2=t.
\]

\emph{Density bound.} We compare $Q$ with $N(0,t)$ before convolving with $G_\star$. By Lemma~\ref{lem:unknown-quadrature}(a), their moments up to order $2m-1$ coincide. Hence using the same argument as in proof of Lemma~\ref{lem:unknown-taylor}, with $r=2m$ and kernel variance $v_m$, gives
\[
 \int|\phi_{v_m}*Q-\phi_{v_m}*N(0,t)|\,dx\le\left(\frac{1}{(2m)!}\int|\phi_{v_m}^{(2m)}|\,dx\right)\cdot\Bigl\{\int u^{2m}\,Q(du)+t^m(2m-1)!!\Bigr\}.
\]
As in that proof, $\int|\phi_{v_m}^{(2m)}|\,dx\le v_m^{-m}\sqrt{(2m)!}$. The even-moment domination~\eqref{eqn:dung_moment_estimation} in the proof of Lemma~\ref{lem:unknown-quadrature} bounds the term in braces by $2t^m(2m-1)!!$. Since $\phi_{v_m}*N(0,t)=\phi_1$ and $(2m-1)!!=(2m)!/(2^mm!)$, we obtain
\[
 \int|\phi_{v_m}*Q-\phi_1|\,dx\le2\Bigl(\frac t{v_m}\Bigr)^m\frac{\sqrt{(2m)!}}{2^mm!}\le2\Bigl(\frac t{v_m}\Bigr)^m,
\]
where the last step uses $\binom{2m}m\le4^m$. Since convolution with $G_\star$ does not increase the $L^1$ distance, we get, using $v_m\ge1/2$,
\[
 h^2(p_{G_m,v_m},p_{G_\star,1})\le\TV(p_{G_m,v_m},p_{G_\star,1})\le(t/v_m)^m\le(128m)^{-m}.
\]

\emph{Wasserstein bound.} Let $U\sim Q$, so that $\E_Q|U|=\int_\R|u|\,Q(du)$. Let $f(x)=\dist(x,\supp G_\star)$, which is $1$-Lipschitz and vanishes on $\supp G_\star$. On the cluster around $1$, we have $x=1+u$ with $|u|\le1/8$, so $f(x)=|u|$, and $f\ge0$ elsewhere. By the Kantorovich duality, we obtain
\[
 W_1(G_m,G_\star)\ge\int f\,dG_m\ge\frac12\E_Q|U|.
\]
For $m\ge3$, moment matching property gives $\E_QU^2=t$ and $\E_QU^4=3t^2$. Using H\"older's inequality $\E U^2\le(\E|U|)^{2/3}(\E U^4)^{1/3}$, we get
\[
 \E_Q|U|\ge(\E_QU^2)^{3/2}(\E_QU^4)^{-1/2}=\sqrt{t/3}.
\]
Therefore $W_1(G_m,G_\star)\ge\sqrt{t/12}$.
\end{proof}

\paragraph{The logarithm in the inverse modulus.}
Proposition~\ref{prop:unknown-obstruction} shows why the
logarithmic factor in the inverse modulus behind
Theorem~\ref{thm:unknown-global} cannot be removed: an
inequality of the form
\[
\int|p_{G,v}-p_{H,v'}|\,dx
\ge c\exp\{-C/W_1(G,H)^2\}
\]
cannot hold uniformly over the model of
Proposition~\ref{prop:unknown-obstruction}.
Indeed, for the pairs constructed there, the $L^1$ distance
is at most $2(128m)^{-m}$, whereas
$W_1(G_m,G_\star)^2\ge(3072m)^{-1}$ would make the right
side at least $c\exp(-3072Cm)$. The proposed inequality
would therefore require
\[
2(128m)^{-m}\ge c\exp(-3072Cm),
\]
which is impossible for sufficiently large $m$, since
$m\log(128m)-3072Cm\to\infty$.

The recovery rate in Theorem~\ref{thm:unknown-global}
corresponds instead to an inverse bound with exponent
$\log(1/W_1)/W_1^2$ for small $W_1$.
This is also the form obtained in the proof of the isotropic
bound of \citet[Theorem~6]{BarilettoLeRinaldoHo2026}, namely
\[
\int|p_{G,v}-p_{H,v'}|\,dx
\ge c\exp\{-M\log(1/W_1)/W_1^2\},
\]
for small $W_1=W_1(G,H)$.
Consequently, an $L^1$ density error bounded by $\omega$
implies
\[
W_1(G,H)\le
C\left\{\frac{\log\log(1/\omega)}
{\log(1/\omega)}\right\}^{1/2}.
\]
This agrees with the recovery rate in
Theorem~\ref{thm:unknown-global}, rather than
$\{\log(1/\omega)\}^{-1/2}$.
The near-polynomial variance rate in
Theorem~\ref{thm:unknown-minimax} concerns a specific estimator
over a class in which every true mixing distribution has
an isolated atom, so it does not contradict the obstruction
to a uniform inverse bound established above.

\subsection{Pilot, measurability and trace selection}\label{app:unknown-selector}

\begin{proof}[Proof of Proposition~\ref{prop:unknown-pilot}]
Write $p=p_{G_0,\Sigma_0}$ so that
\[
 \E\widetilde p_n=p*\phi_{b_n^2I_d}=p_{G_0,\Sigma_0+b_n^2I_d}.
\]
For $0\le u\le1$, we have
\[
 \frac{\partial}{\partial u}\phi_{\Sigma_0+uI_d}(x)=\frac12\phi_{\Sigma_0+uI_d}(x)\bigl\{x^\top(\Sigma_0+uI_d)^{-2}x-\operatorname{tr}(\Sigma_0+uI_d)^{-1}\bigr\},
\]
whose integral in absolute value is at most $\operatorname{tr}(\Sigma_0+uI_d)^{-1}\le d/\lambda_-$. Integrating over $u\in[0,b^2]$ and over the mixing distribution, we obtain $$\int|\E\widetilde p_n-p|\,dx\le Cb_n^2.$$ By independence and the Cauchy--Schwarz inequality,
\[
 \E|\widetilde p_n(x)-\E\widetilde p_n(x)|\le n^{-1/2}\{\E\phi_{b_n^2I_d}(x-X)^2\}^{1/2}.
\]
Using the identity $\phi_{b_n^2I_d}^2=(4\pi b_n^2)^{-d/2}\phi_{b_n^2I_d/2}$, we get
\[
 \E\int|\widetilde p_n-\E\widetilde p_n|\le Cn^{-1/2}b_n^{-d/2}\int\bigl\{(p*\phi_{b_n^2I_d/2})(x)\bigr\}^{1/2}\,dx.
\]
The density $p*\phi_{b_n^2I_d/2}$ is a mixture over $\Theta$ of Gaussian densities with covariance eigenvalues between $\lambda_-$ and $\lambda_++1/2$. Using $\|x-\theta\|^2\ge\|x\|^2/2-\|\theta\|^2$, we see that $p*\phi_{b_n^2I_d/2}(x) \leq C\exp(-c\|x\|^2)$, so 
\begin{equation*}
    \int \bigl\{(p*\phi_{b_n^2I_d/2})(x)\bigr\}^{1/2}\,dx \leq C
\end{equation*} 
From the above estimations, we obtain
\[
 \E\int|\widetilde p_n-p|\,dx\leq \E\int|\widetilde p_n-\E\widetilde p_n|\,dx + \int|\E\widetilde p_n-p|\,dx\le C\{b^2+(nb^d)^{-1/2}\}=2Cn^{-2/(d+4)}.
\]
Since $h^2(\widetilde p_n,p)\le\TV(\widetilde p_n,p)=\frac12\int|\widetilde p_n-p|$, this proves the first bound, and Markov's inequality at $(r_n^+)^2=n^{-1/(d+4)}$ gives the second.
\end{proof}

\begin{lemma}[Measurable selection]\label{lem:unknown-measurable}
For every $n$, the set $\widehat{\mathcal T}_n$ is compact, the event that it is nonempty is Borel, and there is a Borel measurable choice of a maximizer in~\eqref{eq:unknown-selector} on this event. The same holds in the scalar model and for the set $\widehat{\mathcal T}_n^{\,b}$ of~\eqref{eq:unknown-smoothed-set}. The masses, centers and concentrations of the selected mixing distribution on fixed Borel sets, its covariance error and its $\Wp$ distance to a fixed $G_0$ are measurable functions of the sample.
\end{lemma}

\begin{proof}
We first prove the assertions on $\widehat{\mathcal T}_n$ and on the maximizer in \eqref{eq:unknown-selector}. Equip $\cM(\Theta)$ with the weak topology and $\mathcal S$ with the matrix topology, so that $\mathcal T$ is a compact metric space. If $(G_j,\Sigma_j)\to(G,\Sigma)$, the continuity of the Gaussian kernel gives pointwise convergence of the mixture densities. Using the Dominated Convergence Theorem with the common envelope $C\exp(-c\|x\|^2)$ gives $L^1$, hence Hellinger, convergence of $p_{G_j,\Sigma_j}$ to $p_{G,\Sigma}$. 

For fixed $n$, consider the function $\mathsf h_n(x_{1:n};G,\Sigma):=h(p_{G,\Sigma},\widetilde p_n[x_{1:n}])$ which is jointly continuous. Its sublevel set $\widehat{\mathcal T}_n$ is closed in $\mathcal T$, hence compact. Moreover, $\widehat{\mathcal T}_n$ is nonempty exactly when the minimum of $\mathsf h_n$ over $\mathcal T$, which is continuous in $x_{1:n}$, is at most $r_n^+$. Now let $O\subseteq\mathcal T$ be open, and write it as an increasing union of compact sets $K_j\subseteq O$. Then we have
\[
 \{\widehat{\mathcal T}_n \cap O \neq \varnothing\} = \bigcup_{j}\, \{\min_{K_j}\mathsf h_n(x_{1:n};\cdot)\le r_n^+\},
\]
such that each of $\{\min_{K_j}\mathsf h_n(x_{1:n};\cdot)\le r_n^+\}$ is Borel, so the correspondence $x_{1:n}\mapsto\widehat{\mathcal T}_n$ is measurable with compact values. Thus the measurable maximum theorem \citep[Theorem~18.19]{AliprantisBorder2006} gives a measurable maximizer of the continuous function $\operatorname{tr}\Sigma$. On the Borel event $\{\widehat{\mathcal T}_n=\varnothing\}$,
define the estimator to equal a fixed pair
$(G_{\rm ref},\Sigma_{\rm ref})\in\mathcal T$. Then, the fixed pair on the complementary event completes the estimator. The same argument applies to the scalar model and to the smoothed set in equation~\eqref{eq:unknown-smoothed-set}.

We next prove the measurability of the losses. For every bounded Borel function $f$ on $\Theta$, the map $G\mapsto\int f\,dG$ is Borel for the weak topology: this holds for bounded continuous functions, then for indicators of open sets by monotone approximation, and then for all bounded Borel functions by the monotone class theorem. This gives the measurability of masses, centers and concentrations on fixed Borel sets, with fixed values on the event where the set has no mass. The map $\Sigma\mapsto\|\Sigma-\Sigma_0\|_{\rm op}$ is continuous. Finally, we show that $G\mapsto\Wp(G,G_0)$ is lower semicontinuous for the weak topology, hence Borel. Let $G_j\to G$ weakly, pass to a subsequence along which $\Wp(G_j,G_0)$ converges to its limit inferior $\ell$, and fix $w>\ell$. For all large $j$, some coupling $\gamma_j\in\Gamma(G_j,G_0)$ satisfies
\[
 \int\psi_2(\|u-v\|/w)\,\gamma_j(du,dv)\le1.
\]
These couplings live on the compact set $\Theta\times\Theta$, so a further subsequence converges weakly to some $\gamma\in\Gamma(G,G_0)$. Since $\psi_2(\|u-v\|/w)$ is bounded and continuous on $\Theta\times\Theta$, we get
\[
 \int\psi_2(\|u-v\|/w)\,\gamma(du,dv)\le1.
\]
Hence $\Wp(G,G_0)\le w$ for every $w>\ell$, which proves the lower semicontinuity.
\end{proof}

The next lemma isolates the matrix argument behind the selector.

\begin{lemma}[Trace argument]\label{lem:unknown-trace}
Let $\Xi$ be a positive semidefinite $d\times d$ matrix, let $E$ be symmetric, and let $M>0$, $\beta\ge0$ and $\zeta\ge0$ satisfy
\[
 \|\Xi+ME\|_{\rm op}\le\beta,\qquad\operatorname{tr}E\ge-\zeta.
\]
Then $-\zeta-(d-1)\beta/M \leq \lambda_{\min}(E)\leq \lambda_{\max}(E) \leq \beta/M$, $\|E\|_{\rm op}\le d\beta/M+\zeta$ and $0\le\operatorname{tr}\Xi\le d\beta+M\zeta$.
\end{lemma}

\begin{proof}
For a unit vector $\xi$, the norm bound and $\Xi\succeq0$ give $M\xi^\top E\xi\le\xi^\top(\Xi+ME)\xi\le\beta.$ Taking the supremum over $\xi$ gives the upper eigenvalue bound. If $\lambda_1,\ldots,\lambda_d$ are the eigenvalues of $E$, then, for every $r$, we have
\[
 \lambda_r=\operatorname{tr}E-\sum_{r'\ne r}\lambda_{r'}\ge-\zeta-(d-1)\beta/M.
\]
The two eigenvalue bounds together give the bound on $\|E\|_{\rm op}$. Finally, since $|\operatorname{tr}(\Xi+ME)|\le d\beta$, we obtain
\[
 0\le\operatorname{tr}\Xi=\operatorname{tr}(\Xi+ME)-M\operatorname{tr}E\le d\beta+M\zeta.
\]
\end{proof}

\begin{proof}[Proof of Theorem~\ref{thm:unknown-selector}]
\emph{(a).} On $\cE_n^+$, the true pair belongs to $\widehat{\mathcal T}_n$, which is therefore nonempty. Hence the selected trace is at least the true one. Moreover, the triangle inequality for $h$ gives
\begin{equation}
\label{eqn:dung_feasibility_of_density}
    h(p_{\widehat G_n^+,\widehat\Sigma_n^+},p_{G_0,\Sigma_0})\le h(p_{\widehat G_n^+,\widehat\Sigma_n^+},\tilde{p}_n) +h(\tilde{p}_n,p_{G_0,\Sigma_0})  \leq 2r_n^+.
\end{equation}
Since $2r_n^+$ is a fixed power of $1/n$ up to a constant factor, for all sufficiently large $n$ we have
\[
 2r_n^+\le\varepsilon_0,\qquad L_{2r_n^+}\ge a_n/\{4(d+4)\}.
\]
If the selected density equals the true one, Theorem~\ref{thm:unknown-global} gives zero errors. Otherwise, it gives, on $\cE_n^+$ and uniformly over $\mathcal T$, Theorem~\ref{thm:unknown-global} yields
\[
 \Wp(\widehat G_n^+,G_0)\le Ca_n^{-1/2},\qquad\|\widehat\Sigma_n^+-\Sigma_0\|_{\rm op}\le Ca_n^{-1}.
\]
On the complement of $\cE_n^+$, we have
\[
 \Wp(\widehat G_n^+,G_0)\le D/\sqrt{\log2},\qquad\|\widehat\Sigma_n^+-\Sigma_0\|_{\rm op}\le\lambda_+,
\]
where the first bound follows from Lemma~\ref{lem:orlicz-basic}. By Proposition~\ref{prop:unknown-pilot}, the probability of the complement is at most $C_5n^{-1/(d+4)}$, which is smaller than $a_n^{-1}$ for large $n$. This gives the expected global errors.

\emph{(b).} On $\cE_n^+$, we apply Theorem~\ref{thm:unknown-local} with $\varepsilon=2r_n^+$ and write $E=\widehat\Sigma_n^+-\Sigma_0$. Since $L_{2r_n^+}\ge a_n/\{4(d+4)\}$, it gives the mass and first-moment bounds and
\[
 \|\Xi_i(\widehat G_n^+)+M_i(\widehat G_n^+)E\|_{\rm op}\le\delta_{i,n},
\]
where $\delta_{i,n}=A\exp(-c\Delta_i^2a_n)$ after adjusting $c$. Since $\operatorname{tr}E\ge0$ by~(a), Lemma~\ref{lem:unknown-trace} with $\beta=\delta_{i,n}$ and $\zeta=0$ gives, when $M_i(\widehat G_n^+)>0$, we have $\operatorname{tr}\Xi_i(\widehat G_n^+)\le d\delta_{i,n}.$ This bound holds trivially when $M_i(\widehat G_n^+)=0$, since then $\Xi_i(\widehat G_n^+)=0$. By Theorem~\ref{thm:unknown-local}(c), specifically
equation~\eqref{eqn:dung_moment_bound_unknown_variance},
and $L_{2r_n^+}\ge a_n/\{4(d+4)\}$, we obtain
\[
|M_i(\widehat G_n^+)-p_i^0|\le\delta_{i,n},
\qquad
\|b_i(\widehat G_n^+)\|\le\delta_{i,n}, \quad \|\Xi_i(\widehat G_n^+)+M_i(\widehat G_n^+)E\|_{\rm op}
\le\delta_{i,n},
\]
where $\delta_{i,n}=A\exp(-c\Delta_i^2a_n)$,
after adjusting $c$.
In addition, Lemma~\ref{lem:unknown-trace} gives $\|E\|_{\rm op}\le2d\delta_{i,n}/p_i^0$ and
\[
 R_i(\widehat G_n^+)^2=\operatorname{tr}\Xi_i(\widehat G_n^+)/M_i(\widehat G_n^+)\le2d\delta_{i,n}/p_i^0.
\]
In the scalar model, we also have $\widehat v_n^+\ge v_0$, and the same argument applies.

\emph{Expected local errors.} We finally prove the expected local-error bounds stated
immediately after the theorem. Suppose that $\Delta_i\ge\Delta_*>0$ and $p_i^0\ge p_*>0$.
Then $\delta_{i,n}=A\exp(-c\Delta_i^2a_n)\le p_i^0/2$
for all sufficiently large $n$. Write $\pi_n:=P_{G_0,\Sigma_0}^n((\cE_n^+)^c)
\le C_5n^{-1/(d+4)}.$ Splitting each expectation over $\cE_n^+$ and its complement,
and using the preceding bounds, gives
\[
\begin{aligned}
\E_{G_0,\Sigma_0}|M_i(\widehat G_n^+)-p_i^0|
\le\delta_{i,n}+\pi_n,\quad \E_{G_0,\Sigma_0}
 \|\bar\theta_i(\widehat G_n^+)-\theta_i^0\|
\le\frac{2\delta_{i,n}}{p_i^0}+D\pi_n,\\
\E_{G_0,\Sigma_0}
 \|\widehat\Sigma_n^+-\Sigma_0\|_{\rm op}
\le\frac{2d\delta_{i,n}}{p_i^0}+\lambda_+\pi_n,\quad
\E_{G_0,\Sigma_0}R_i(\widehat G_n^+)^2
\le\frac{2d\delta_{i,n}}{p_i^0}+D^2\pi_n.
\end{aligned}
\]
Here, on $(\cE_n^+)^c$, the respective losses are bounded
by $1$, $D$, $\lambda_+$, and $D^2$, using the prescribed
values when the cell has no fitted mass. Since $a_n=\log n/\log\log n$, for every fixed $c'>0$,
\[
n^{-1/(d+4)}e^{c'a_n}
=\exp\left\{
-\frac{\log n}{d+4}
+c'\frac{\log n}{\log\log n}
\right\}\longrightarrow0.
\]
Thus $\pi_n \ll \delta_{i,n}$, which implies that each expected error above is bounded by $Ce^{-c'a_n}$
for a sufficiently small $c'>0$, uniformly under the stated lower bounds on $\Delta_i$ and $p_i^0$.
Finally, the Cauchy--Schwarz inequality gives
\[
\E_{G_0,\Sigma_0}R_i(\widehat G_n^+)
\le
\left\{\E_{G_0,\Sigma_0}R_i(\widehat G_n^+)^2\right\}^{1/2}
\le C^{1/2}e^{-c'a_n/2},
\]
which proves the expected concentration bound after adjusting
the constants.
\end{proof}

\begin{proof}[Proof of Remark~\ref{rem:unknown-approx}]
On $\cE_n^+$, the true pair $\Sigma_0 \in \widehat{\mathcal{T}}_n$, so the hypothesis gives $\operatorname{tr}(\check\Sigma_n-\Sigma_0)\ge-\zeta_n$. Moreover, the same argument as in equation~\eqref{eqn:dung_feasibility_of_density} gives a density error $2r_n^+$. Therefore the mass and first-moment bounds, and the corrected second-moment bound, hold as in the proof of Theorem~\ref{thm:unknown-selector}. Since the mass is at most one, Lemma~\ref{lem:unknown-trace} with $\beta=\delta_{i,n}$ and $\zeta=\zeta_n$ gives, when $M_i(\check G_n)>0$, we have $\operatorname{tr}\Xi_i(\check G_n)\le d\delta_{i,n}+\zeta_n.$
Applying Lemma~\ref{lem:unknown-trace} again with
$M=M_i(\check G_n)$, $\Xi=\Xi_i(\check G_n)$,
$E=\check\Sigma_n-\Sigma_0$, $\beta=\delta_{i,n}$ and
$\zeta=\zeta_n$, since $M\ge p_i^0/2>0$, it gives
\[
\|E\|_{\rm op}\le\frac{d\delta_{i,n}}M+\zeta_n
\le\frac{2d\delta_{i,n}}{p_i^0}+\zeta_n,
\qquad
R_i(\check G_n)^2
=\frac{\operatorname{tr}\Xi}{M}
\le\frac{d\delta_{i,n}}M+\zeta_n
\le\frac{2d\delta_{i,n}}{p_i^0}+\zeta_n.
\]
This completes the proof of this remark. 
\end{proof}

\begin{proof}[Proof of Proposition~\ref{prop:unknown-smoothed}]
We first prove the risk bound. Write $p=p_{G_0,\Sigma_0+b^2I_d}=\E\widetilde p_n^{\,b}$. Since $(\sqrt{\widetilde p_n^{\,b}}+\sqrt p)^2\ge p$, we have
\[
 h^2(\widetilde p_n^{\,b},p)=\frac12\int\frac{(\widetilde p_n^{\,b}-p)^2}{(\sqrt{\widetilde p_n^{\,b}}+\sqrt p)^2}\,dx\le\frac12\int\frac{(\widetilde p_n^{\,b}-p)^2}{p}\,dx.
\]
By independence, we have $\E\{\widetilde p_n^{\,b}(x)-p(x)\}^2\le n^{-1}\E\phi_{b^2I_d}(x-X)^2$, and the identity $\phi_{b^2I_d}^2=(4\pi b^2)^{-d/2}\phi_{b^2I_d/2}$ gives $\E\phi_{b^2I_d}(x-X)^2=(4\pi b^2)^{-d/2}q(x)$ with $q=p_{G_0,\Sigma_0+b^2I_d/2}$. Tonelli's theorem therefore gives
\[
 \E h^2(\widetilde p_n^{\,b},p)\le\frac{(4\pi b^2)^{-d/2}}{2n}\int\frac{q(x)}{p(x)}\,dx.
\]
To bound the ratio in this integral, let $\Omega_1=\Sigma_0+b^2I_d/2$ and $\Omega_2=\Sigma_0+b^2I_d$. These matrices commute, and with $\kappa=b^2/\{4(\lambda_++b^2)^2\}$ we have
\[
 \Omega_1^{-1}-\Omega_2^{-1}=(b^2/2)\Omega_1^{-1}\Omega_2^{-1}\succeq2\kappa I_d,\qquad\det\Omega_2/\det\Omega_1\le2^d.
\]
Therefore, for every $y$, we get $\phi_{\Omega_1}(y)/\phi_{\Omega_2}(y)\le2^{d/2}e^{-\kappa\|y\|^2}.$ A ratio of two mixtures over the same $G_0$ is at most the supremum of the ratio of their integrands. Thus
\[
 \frac{q(x)}{p(x)}\le2^{d/2}\sup_{\theta\in\Theta}e^{-\kappa\|x-\theta\|^2}\le2^{d/2}\exp\{-\kappa\dist(x,[-R,R]^d)^2\},
\]
whose integral depends only on $d$, $R$ and $\kappa$. This proves the risk bound, and Markov's inequality at $(r_n^b)^2$ gives the probability bound.

We next prove the conclusions for the selector. Let $\mathcal S_b=\{\Sigma+b^2I_d:\Sigma\in\mathcal S\}$, whose eigenvalues lie in $[\lambda_-+b^2,\lambda_++b^2]$. A pair $(G,\Sigma)$ belongs to $\widehat{\mathcal T}_n^{\,b}$ exactly when the density of $(G,\Sigma+b^2I_d)\in\cM(\Theta)\times\mathcal S_b$ satisfies $h(p_{G,\Sigma+b^2I_d},\widetilde p_n^{\,b})\leq r_n^b$, and $\operatorname{tr}(\Sigma+b^2I_d)=\operatorname{tr}\Sigma+db^2$. Thus, on the event that the feasible set is nonempty,
\[
(\widehat G_n^{\,b},\widehat\Sigma_n^{\,b}+b^2I_d)
\in\operatorname*{arg\,max}_{\substack{
(G,\Lambda)\in\cM(\Theta)\times\mathcal S_b\\
h(p_{G,\Lambda},\widetilde p_n^{\,b})\le r_n^b}}
\operatorname{tr}\Lambda.
\]
Lemma~\ref{lem:unknown-measurable} ensures that the maximizer
can be chosen measurably. On $\cE_n^b$, the true shifted pair
$(G_0,\Sigma_0+b^2I_d)$ is feasible. Therefore, trace
maximization and the triangle inequality give
\[
\operatorname{tr}(\widehat\Sigma_n^{\,b}-\Sigma_0)\ge0,
\qquad
h(p_{\widehat G_n^{\,b},\widehat\Sigma_n^{\,b}+b^2I_d},
  p_{G_0,\Sigma_0+b^2I_d})
\le2r_n^b.
\]
We may thus apply Theorems~\ref{thm:unknown-global}
and~\ref{thm:unknown-local} to the shifted model
$\cM(\Theta)\times\mathcal S_b$.
Since $r_n^b=c_rn^{-\gamma}$, we have
$L_{2r_n^b}\ge c_\gamma a_n$ for all sufficiently large $n$.
The proof of Theorem~\ref{thm:unknown-selector} consequently
gives the same bounds on $\cE_n^b$.
The covariance errors are unchanged by the shift, since
\[
(\widehat\Sigma_n^{\,b}+b^2I_d)-(\Sigma_0+b^2I_d)
=\widehat\Sigma_n^{\,b}-\Sigma_0.
\]
Finally, splitting expectations in Theorem~\ref{thm:unknown-selector} over $\cE_n^b$ and its
complement, as in the proof of this theorem, gives the expected-error bounds, because the
losses are uniformly bounded on $(\cE_n^b)^c$ and
\[
P_{G_0,\Sigma_0}^n((\cE_n^b)^c)
\le C_bc_r^{-2}n^{2\gamma-1},
\]
which decreases polynomially as $\gamma<1/2$. This completes the proof of this proposition. 
\end{proof}

\subsection{Computing the selector}\label{app:unknown-computation}

Throughout this subsection, we work in the scalar model. We write $p_{G,v}:=p_{G,vI_d}$, $\phi_v:=\phi_{vI_d}$ and $\mathsf A_v(G):=\int(\widetilde p_n\,p_{G,v})^{1/2}\,dx$, so that $h^2(p_{G,v},\widetilde p_n)=1-\mathsf A_v(G)$ and $\varphi_n(v)^2=1-\max_G\mathsf A_v(G)$.

\begin{lemma}[Optimality condition]\label{lem:unknown-kkt}
Let $v\in[\lambda_-,\lambda_+]$ and $G\in\cM(\Theta)$, and let $\mathsf D_G(\theta):=\int\{\widetilde p_n(x)/p_{G,v}(x)\}^{1/2}\phi_v(x-\theta)\,dx$ for $\theta\in\Theta$. Then $G$ minimizes $h(p_{G,v},\widetilde p_n)$ over $\cM(\Theta)$ if and only if $\mathsf D_G(\theta)\le\mathsf A_v(G)$ for every $\theta\in\Theta$. Moreover, if $\mu\ge0$ and $\mathsf D_G(\theta)\le(1+2\mu^2)\mathsf A_v(G)$ for every $\theta\in\Theta$, then $h(p_{G,v},\widetilde p_n)\le\varphi_n(v)+\mu$.
\end{lemma}

\begin{proof}
Since $\theta\in\Theta\subseteq[-R,R]^d$, we have
\[
 p_{G,v}(x)\ge(2\pi v)^{-d/2}\exp\{-(\|x\|+R\sqrt d)^2/(2v)\},
\]
while $\widetilde p_n$ is bounded, so the integrand $\{\widetilde p_n(x)/p_{G,v}(x)\}^{1/2}\phi_v(x-\theta)$ of $\mathsf D_G(\theta)$ is at most a multiple of $\exp\{-\|x\|^2/(4v)+C\|x\|\}$, where the multiple depends on $n$ through $\sup_x\widetilde p_n(x)$. Thus $\mathsf D_G(\theta)$ is finite.

For $H\in\cM(\Theta)$, put $G_t=(1-t)G+tH$ and
$p_t=(1-t)p_{G,v}+tp_{H,v}$. Then
\[
\frac{\mathsf A_v(G_t)-\mathsf A_v(G)}{t}
=\int\sqrt{\widetilde p_n}\,
\frac{p_{H,v}-p_{G,v}}{\sqrt{p_t}+\sqrt{p_{G,v}}}\,dx.
\]
For each fixed $x$, the function $t\mapsto\sqrt{p_t(x)}$
is concave, so the function
$\{\sqrt{p_t(x)}-\sqrt{p_{G,v}(x)}\}/t$
increase as $t\downarrow0$.
Multiplication by $\sqrt{\widetilde p_n(x)}\ge0$ preserves
this monotonicity.
Monotone convergence, followed by Tonelli's theorem, gives
\[
\begin{aligned}
\left.\frac{d}{dt}\mathsf A_v(G_t)\right|_{t=0+}
&=\frac12\left\{
\int\left(\frac{\widetilde p_n}{p_{G,v}}\right)^{1/2}
p_{H,v}\,dx-\mathsf A_v(G)\right\}\\
&=\frac12\int
\{\mathsf D_G(\theta)-\mathsf A_v(G)\}\,H(d\theta).
\end{aligned}
\]
By concavity, we have 
$$\mathsf A_v(H)-\mathsf A_v(G) \leq \frac12\int
\{\mathsf D_G(\theta)-\mathsf A_v(G)\}\,H(d\theta).$$
Hence, if $\mathsf D_G\le\mathsf A_v(G)$ on $\Theta$, then $G$ maximizes $\mathsf A_v$, that is, minimizes $h(p_{G,v},\widetilde p_n)$. Conversely, if $G$ is a maximizer, then the derivative in the direction of every $\delta_\theta$ is nonpositive. Under the weaker condition, the same bound gives
\[
 \max_H\mathsf A_v(H)-\mathsf A_v(G)\le\mu^2\mathsf A_v(G)\le\mu^2.
\]
Therefore
\[
 h^2(p_{G,v},\widetilde p_n)\le\varphi_n(v)^2+\mu^2,
\]
and hence $h(p_{G,v},\widetilde p_n)\le\varphi_n(v)+\mu$.
\end{proof}
\begin{lemma}[Grid search]\label{lem:unknown-grid}
Let $\lambda_-=g_0<g_1<\cdots<g_N=\lambda_+$ with
$g_k-g_{k-1}\le\mu$, and let
$\omega_\mu:=\sqrt{\max(2,d)}\,\mu/(4\lambda_-)$.
For each $k$, let $G_k$ be measurable and satisfy the
approximate optimality condition
\[
\mathsf D_{G_k}(\theta)
\le(1+2\mu^2)\mathsf A_{g_k}(G_k),
\qquad \theta\in\Theta,
\]
where $\mathsf D_{G_k}$ is evaluated at $v=g_k$, which implies
$h(p_{G_k,g_k},\widetilde p_n)\le\varphi_n(g_k)+\mu$ by Lemma~\ref{lem:unknown-kkt}. 
Let $\check v_n$ be the largest $g_k$ satisfying $h(p_{G_k,g_k},\widetilde p_n) \le r_n^++\omega_\mu+\mu$,
let $\check G_n$ be the corresponding $G_k$, and use a fixed
pair if no grid point qualifies. Then, on $\cE_n^+$,
\[
\check v_n\ge v_0-\mu,
\qquad
h(p_{\check G_n,\check v_n},p_{G_0,v_0})
\le2r_n^++\omega_\mu+\mu.
\]

If moreover $\mu\le r_n^+$, the expected global-error bounds
in Theorem~\ref{thm:unknown-selector}(a) hold for
$(\check G_n,\check v_nI_d)$, with
$\|\check v_nI_d-v_0I_d\|_{\rm op}=|\check v_n-v_0|$.
The trace comparison on $\cE_n^+$ becomes
\[
\operatorname{tr}(\check v_nI_d-v_0I_d)
=d(\check v_n-v_0)\ge-d\mu.
\]
Furthermore, for every isolated atom $\theta_i^0$, put
$\delta_{i,n}:=A\exp(-c\Delta_i^2a_n)$, with adjusted model
constants $A,c$. Then, on $\cE_n^+$,
\[
\int_{V_i}\|u-\theta_i^0\|^2\,\check G_n(du)
\le d\delta_{i,n}+d\mu.
\]
If additionally $\delta_{i,n}\le p_i^0/2$, then
\[
|M_i(\check G_n)-p_i^0|\le\delta_{i,n},
\qquad
\|\bar\theta_i(\check G_n)-\theta_i^0\|
\le\frac{2\delta_{i,n}}{p_i^0},
\]
and
\[
|\check v_n-v_0|+R_i(\check G_n)^2
\le\frac{4d\delta_{i,n}}{p_i^0}+2d\mu.
\]
\end{lemma}

\begin{proof}
For $v,v'\in[\lambda_-,\lambda_+]$, we have $h^2(\phi_v,\phi_{v'})=1-\rho^{d/2}$, where $\rho:=2\sqrt{vv'}/(v+v')$ satisfies
\[
 1-\rho=(\sqrt v-\sqrt{v'})^2/(v+v')\le(v-v')^2/(8\lambda_-^2).
\]
Since $1-\rho^{d/2}\le\max(1,d/2)(1-\rho)$, we get, whenever $|v-v'|\le\mu$, $h(\phi_v,\phi_{v'})\le\omega_\mu.$ On $\cE_n^+$, consider the largest grid point $v_-$ not above $v_0$. The joint convexity of $h^2$ gives $h(p_{G_0,v_-},p_{G_0,v_0})\le h(\phi_{v_-},\phi_{v_0})\le\omega_\mu$,
so using triangle inequality property of Hellinger distance: 
\[
 \varphi_n(v_-)\le h(p_{G_0,v_-},\widetilde p_n)\leq  h(p_{G_0,v_-},\widetilde p_{G_0,v_0}) + h(\widetilde p_n,\widetilde p_{G_0,v_0})\le r_n^++\omega_\mu,
\]
The fitted mixture at the grid point $v_-=g_k$ therefore satisfies
\[
h(p_{G_k,v_-},\widetilde p_n)
\le\varphi_n(v_-)+\mu
\le r_n^++\omega_\mu+\mu,
\]
so $v_-$ qualifies for the grid search. Thus $v_-$ qualifies, so that $\check v_n\ge v_-\ge v_0-\mu$,
and the triangle inequality gives the density bound:
\begin{equation*}
    h(p_{\check G_n,\check v_n},p_{G_0,v_0}) \leq h(p_{\check G_n,\check v_n},\widetilde p_n) + h(\widetilde p_n,p_{G_0,v_0}) \le2r_n^++\omega_\mu+\mu.
\end{equation*}

Finally, if $\mu\le r_n^+$, then
$\omega_\mu\le C\mu$ and hence
\[
h(p_{\check G_n,\check v_n},p_{G_0,v_0})
\le2r_n^++\omega_\mu+\mu\le Cr_n^+.
\]
Thus Theorem~\ref{thm:unknown-local} gives the same moment
bounds as in the proof of Theorem~\ref{thm:unknown-selector},
after adjusting the constants in $\delta_{i,n}$, including $\|\Xi_{i}(\check G_n) + M_i(\check G_n)(\check v_nI_d-v_0I_d)\|_{\rm op} \leq \delta_{i,n}$. 
Moreover, $\check v_n\ge v_0-\mu$ implies $\operatorname{tr}(\check v_nI_d-v_0I_d)\ge-d\mu.$ Applying Lemma~\ref{lem:unknown-trace} with
$M=M_i(\check G_n)$, $\Xi=\Xi_i(\check G_n)$,
$E=(\check v_n-v_0)I_d$, $\beta=\delta_{i,n}$,
and $\zeta=d\mu$ gives
\[
\operatorname{tr}\Xi_i(\check G_n)
\le d\delta_{i,n}+M_i(\check G_n)d\mu
\le d\delta_{i,n}+d\mu.
\]
If $\delta_{i,n}\le p_i^0/2$, then
$M_i(\check G_n)\ge p_i^0/2$, and the same lemma yields
\[
|\check v_n-v_0|+R_i(\check G_n)^2
\le\frac{2d\delta_{i,n}}{M_i(\check G_n)}+2d\mu
\le\frac{4d\delta_{i,n}}{p_i^0}+2d\mu.
\]
Since $\mu\le r_n^+=n^{-1/\{2(d+4)\}}$, these additional
errors do not change the stated rates.
\end{proof}

\subsection{Variance alternatives and minimax bounds}\label{app:unknown-lower}

Throughout this subsection, $d=1$, and $\mathsf H_t$ and $\mathsf P_t$ are the operators~\eqref{eq:unknown-hermite-operator} with $\Omega=t>0$, that is, $\mathsf H_t=\exp\{-(t/2)\partial^2\}$ and $\mathsf P_t=\exp\{(t/2)\partial^2\}$ on polynomials. They are inverse to each other.

\begin{lemma}[Variance alternatives]\label{lem:unknown-variance}
There are a countably discrete probability measure $G_0^v$ on $[-1,1]$, with infinitely many atoms, mass $1/2$ at $1$ and all other atoms in $K=[-1,0]$, and countably discrete probability measures $G_m^v$, $m\ge1$, with the same properties and the same atom at $1$ with weight $1/2$, such that, with
\begin{equation}\label{eq:unknown-variance-size}
 t_m^v:=\frac{1}{100m^364^m},
\end{equation}
the first $m$ moments of $p_{G_m^v,1+t_m^v}$ and $p_{G_0^v,1}$ coincide, and
\begin{equation}\label{eq:unknown-variance-density}
 h(p_{G_m^v,1+t_m^v},p_{G_0^v,1})\le C\{(m+1)!\}^{-1/4}.
\end{equation}
\end{lemma}

\begin{proof}
For every integer $l\ge1$, let
\[
 U^{(l)}:=\frac1{l+1}\sum_{j=0}^l\delta_{-j/l},\qquad\check H:=\sum_{l\ge1}2^{-l}U^{(l)},\qquad G_0^v:=\tfrac12\delta_1+\tfrac12\check H.
\]
The measure $\check H$ is discrete on a countable dense subset of $K$, so its support is $K$, while the atom at $1$ is at distance one from it. Every point of the $m$th grid $\{-j/m:0\le j\le m\}$ receives mass at least $2^{-m}/\{2(m+1)\}$ from the summand $2^{-m-1}U^{(m)}$ of $G_0^v$.

We construct the discrete probability $G_m^v$. Let $x_j=-j/m$ for $j=0,\ldots,m$, and let
\[
 \ell_j(u)=\prod_{k\ne j}\dfrac{u-x_k}{x_j-x_k}
 \]
be the Lagrange basis polynomials. Each numerator factor has coefficient norm at most two, which implies $\|\prod_{k\neq j}(u-x_k)\|_1 \leq 2^{m-1}$ by using submultiplicative property of $\|\cdot\|_1$ norm. In addition, the denominator equals $j!(m-j)!/m^m$ in absolute value, which gives
\begin{equation}\label{eq:unknown-lagrange}
 \sum_{j=0}^m\|\ell_j\|_1\leq 2^{m}\sum_{j=0}^{m}\dfrac{j!(m-j)!}{m^{m}}\le\frac{(4m)^m}{m!}\le(4e)^m,
\end{equation}
using $\sum_j1/\{j!(m-j)!\}=2^m/m!$.
For a polynomial $P$ of degree at most $m$, we have
\[
 \mathsf H_tP=\sum_{k\le m/2}(-t/2)^kP^{(2k)}/k!.
\]
Differentiating $2k$ times multiplies the coefficient norm by at most $m^{2k}$, so
\[
 \|(\mathsf H_t-I)P\|_1\le(e^{tm^2/2}-1)\|P\|_1\le tm^2\|P\|_1\qquad\text{when }tm^2\le1.
\]
With $t=t_m^v$, we define
\begin{equation}\label{eq:unknown-heat-perturbation}
 d_j:=\int(\mathsf H_t-I)\ell_j\,dG_0^v,\qquad\nu_m:=\sum_{j=0}^md_j\delta_{x_j},\qquad G_m^v:=G_0^v+\nu_m.
\end{equation}
Since $|u|\le1$ on the support of $G_0^v$, the integral of a polynomial against $G_0^v$ is at most its coefficient norm. Therefore~\eqref{eq:unknown-lagrange} gives
\[
 \sum_{j=0}^m|d_j|\le t_m^vm^2\sum_{j=0}^m\|\ell_j\|_1\leq  t_m^vm^2(4e)^m=\frac{1}{100m}\Bigl(\frac e{16}\Bigr)^m<\frac{2^{-m}}{2(m+1)}.
\]
As a result, $G_m^v$ is a non-negative measure. Moreover, $\sum_j\ell_j=1$ and $\mathsf H_t1=1$ give $\sum_jd_j=0$, so $G_m^v$ is a probability measure. The perturbation $\nu_m$ is supported on the grid in $K$, so it leaves the atom at $1$ unchanged, and the fact that $G_m^v$ has infinitely atoms. 

We prove that $p_{G_m^v,1+t_m^v}$ and $p_{G_0^v,1}$ have identical moment up to degree $m$.  Recall that $G_m^v=G_0^v+\sum_{j=0}^m d_j\delta_{x_j}$,
where $d_j=\int(\mathsf H_t-I)\ell_j\,dG_0^v$.
For every polynomial $P$ of degree at most $m$,
Lagrange interpolation and linearity give
\[
\begin{aligned}
\int P\,dG_m^v
&=\int P\,dG_0^v+\sum_{j=0}^mP(x_j)d_j =\int P\,dG_0^v
+\int(\mathsf H_t-I)
 \left\{\sum_{j=0}^mP(x_j)\ell_j\right\}\,dG_0^v\\
&=\int P\,dG_0^v+\int(\mathsf H_t-I)P\,dG_0^v
=\int\mathsf H_tP\,dG_0^v.
\end{aligned}
\]
Therefore, we have
\begin{equation}\label{eq:unknown-heat-moments}
 \int P\,d\{G_m^v*N(0,t)\}=\int\mathsf P_tP\,dG_m^v=\int\mathsf H_t\mathsf P_tP\,dG_0^v=\int P\,dG_0^v.
\end{equation}
Let $U\sim F_m$, $U_0\sim G_0^v$, and let $Z\sim N(0,1)$
be independent of both. For $k\le m$, moment matching gives
\[
\E(U+Z)^k
=\sum_{j=0}^k\binom{k}{j}\E U^j\,\E Z^{k-j}
=\sum_{j=0}^k\binom{k}{j}\E U_0^j\,\E Z^{k-j}
=\E(U_0+Z)^k.
\]
Since
$\phi_1*F_m=\phi_{1+t}*G_m^v=p_{G_m^v,1+t}$
and $\phi_1*G_0^v=p_{G_0^v,1}$, the observation densities
therefore have identical moments through degree $m$. Moreover, for $m\ge2$, taking $P(u)=u$ and $P(u)=u^2$ in $\int P\,dG_m^v=\int\mathsf H_tP\,dG_0^v$ gives
\[
 \int u\,G_m^v(du)=\int u\,G_0^v(du),\qquad\int u^2\,G_m^v(du)=\int u^2\,G_0^v(du)-t_m^v.
\]
Thus the latent second moment decreases by exactly the increase of the noise variance.

We prove the Hellinger estimation~\eqref{eq:unknown-variance-density}. Let $F_m=G_m^v*N(0,t_m^v)$ and $r=m+1$. If $U\sim G_m^v$ and $Z\sim N(0,1)$ are independent, then $|U|\le1$. By Minkowski's inequality,
$\|U+\sqrt{t_m^v}Z\|_{L^r}\le\|U\|_{L^r}
+\sqrt{t_m^v}\|Z\|_{L^r}\le1+C\sqrt{t_m^vr}$,
using $|U|\le1$ and $(\E|Z|^r)^{1/r}\le C\sqrt r$.
Thus
\[
 \E|U+\sqrt{t_m^v}Z|^r\le\exp\{C\sqrt{t_m^vr^3}\}\le C,
\]
uniformly in $m$, since $t_m^v(m+1)^3$ is bounded. Moreover, $\int|u|^r\,G_0^v(du)\le1$, and by~\eqref{eq:unknown-heat-moments} the moments of $p_{G_m^v,1+t_m^v}$ and $p_{G_0^v,1}$ coincide up to order $m$. Hence Lemma~\ref{lem:unknown-taylor} with $v=1$ and $r=m+1$ gives
\[
 \int|\phi_1*F_m-\phi_1*G_0^v|\le\frac{1}{\sqrt{r!}}\left\{\int|u|^r\,F_m(du)+\int|u|^r\,G_0^v(du)\right\}\le\frac{C}{\sqrt{(m+1)!}}.
\]
Since $\phi_1*F_m=p_{G_m^v,1+t_m^v}$, the inequality $h^2\le\TV$ proves~\eqref{eq:unknown-variance-density}.
\end{proof}

\begin{proof}[Proof of Proposition~\ref{prop:unknown-fixed-variance}]
We use $G_0^v$ and the pairs $(G_m^v,1+t_m^v)$ constructed in Lemma~\ref{lem:unknown-variance}, which belong to $\mathcal F_\Sigma$ with $w=1/2$ and $s=1$. For small $\varepsilon$, let $L=\log(1/\varepsilon)$ and $m=\lceil5L_\varepsilon\rceil$. By Stirling's formula, we have, for all large $L$,
\[
 \log[C\{(m+1)!\}^{-1/4}]=-(5/4+o(1))L\le-L.
\]
Hence, by~\eqref{eq:unknown-variance-density}, the Hellinger distance is at most $\varepsilon$. At the same time, we have
\begin{equation}
\label{eqn:dung_estimation_of_t_m^v}
     -\log t_m^v=m\log64+3\log m+\log100\le CL_\varepsilon,
\end{equation}
which proves the variance separation. This completes our proof. 
\end{proof}

\begin{proof}[Proof of Theorem~\ref{thm:unknown-minimax}]
First we prove the upper bounds and middle inequalities in \eqref{eqn:dung_theorem_10_first_bound} and \eqref{eqn:dung_theorem_10_second_bound}. We use the scalar selector and the pilot event $\cE_n^+$ of Proposition~\ref{prop:unknown-pilot}, with $d=1$. On $\cE_n^+$, $(G,v)\in\widehat{\mathcal T}_n$ because
$h(p_{G,v},\widetilde p_n)\le r_n^+$. Hence variance
maximization gives $\widehat v_n^+\ge v$, and since both the fitted and true densities are within
Hellinger distance $r_n^+$ of $\widetilde p_n$, the triangle
inequality gives
$h(p_{\widehat G_n^+,\widehat v_n^+},p_{G,v})\le2r_n^+$. If the fitted density equals the true one, Theorem~\ref{thm:unknown-global} gives exact recovery. Otherwise, Lemma~\ref{lem:unknown-window} gives, uniformly over $\mathcal F_\Sigma$,
\[
|M_V-w|\le\beta_n,\qquad|b_V|\le\beta_n,\qquad|\Xi_V+M_V(\widehat v_n^+-v)|\le\beta_n,\qquad\beta_n:=Ce^{-ca_n},
\]
where the moments are computed under $\widehat G_n^+$ and centered at the true $s$. Since $w\ge1/4$, for all large $n$ such that $\beta_n \leq 1/8$ we have $M_V\ge w-\beta_n\ge1/8$,
so
\[
 |\widehat T_{M,n}^+-w|\le\beta_n,\qquad|\widehat T_{\theta,n}^+-s|=|b_V|/M_V\le8\beta_n.
\]
Both $\Xi_V$ and $M_V(\widehat v_n^+-v)$ are nonnegative, and their sum is at most $\beta_n$. Therefore
\[
 0\le\widehat v_n^+-v\le8\beta_n,\qquad\mathcal R_V(\widehat G_n^+,G)^2=\Xi_V/M_V\le8\beta_n.
\]
By Proposition~\ref{prop:unknown-pilot}, the complement of $\cE_n^+$ has probability at most $C_5n^{-1/5}$. On $(\cE_n^+)^c$, the mass error
$|M_V-w|$ is at most $1$, the variance error
$|\widehat v_n^+-v|$ is at most $3/2$, the location error
$|\widehat T_{\theta,n}^+-s|$ is at most $1$, and the
concentration loss $\mathcal R_V(\widehat G_n^+,G)$
is at most $3$.
Here $|\widehat T_{\theta,n}^+-s|=|b_V|/M_V$ when
$M_V>0$; when $M_V=0$, the prescribed value
$\widehat T_{\theta,n}^+=s_0$ gives
$|\widehat T_{\theta,n}^+-s|\le1/8$. Moreover, for every fixed $c>0$, we have $n^{-1/5}=o(e^{-ca_n})$. Therefore, all the upper bounds in \eqref{eqn:dung_theorem_10_first_bound} and \eqref{eqn:dung_theorem_10_second_bound} hold. 
In addition, the middle inequalities in \eqref{eqn:dung_theorem_10_first_bound} and \eqref{eqn:dung_theorem_10_second_bound} hold because the selector-based estimators are measurable, thanks to Lemma~\ref{lem:unknown-measurable}.

We prove the lower bounds for $T_M$, $T_\theta$, and
$\mathcal R_V$ in~\eqref{eqn:dung_theorem_10_first_bound}
and~\eqref{eqn:dung_theorem_10_second_bound}.
For either nuisance class $\mathcal H$ of
Theorem~\ref{thm:minimax}, we have
\[
\begin{aligned}
\mathcal F_M(\delta_{s_0};\mathcal H)\times\{1\}
&=\{(w\delta_{s_0}+(1-w)H,1):
w\in[1/4,3/4],\ H\in\mathcal H\}
\subseteq\mathcal F_\Sigma,\\
\mathcal F_\theta(\mathcal H)\times\{1\}
&=\{(\tfrac12\delta_s+\tfrac12H,1):
s\in A,\ H\in\mathcal H\}
\subseteq\mathcal F_\Sigma,
\end{aligned}
\]
because $s_0\in A$ and $\mathcal H\subseteq\cM(K)$.
On these subclasses, the observation model has known
variance $1$, and the targets and concentration loss
coincide with those of Theorem~\ref{thm:minimax}. For the loss $|\,\widetilde T_n-T_M(G)\,|$, set
$\mathcal F_0=\mathcal F_M(\delta_{s_0};\mathcal H)$;
for the location and concentration losses, set
$\mathcal F_0=\mathcal F_\theta(\mathcal H)$.
For either subclass $\mathcal F_0$ and its corresponding
loss $\ell$, inclusion $\mathcal{F}_0\subset \mathcal{F}_{\Sigma}$ gives
\[
\inf_{\widetilde T_n}
\sup_{(G,v)\in\mathcal F_\Sigma}
\E_{G,v}\ell(\widetilde T_n,G)
\ge
\inf_{\widetilde T_n}
\sup_{G\in\mathcal F_0}
\E_{G,1}\ell(\widetilde T_n,G)
\ge e^{-Ca_n},
\]
where the last inequality follows from
Theorem~\ref{thm:minimax}.

We prove the lower bound for estimating the variance $T_v(G,v)=v$. We use the reference pair $(G_0^v,1)$ and the alternatives
$(G_m^v,1+t_m^v)$ of Lemma~\ref{lem:unknown-variance}.
All these pairs belong to $\mathcal F_\Sigma$ and have
an atom at $1$ with weight $1/2$.
Set $m_n=\lceil3a_n\rceil$. Since
$a_n=\log n/\log\log n$, we have $m_n\log m_n=(3+o(1))\log n.$ By~\eqref{eq:unknown-variance-density} and Stirling's formula,
\[
\begin{aligned}
\log\left\{
nh^2(p_{G_{m_n}^v,1+t_{m_n}^v},p_{G_0^v,1})
\right\}
\le\log n-\frac12\log\{(m_n+1)!\}+O(1)=\left(-\frac12+o(1)\right)\log n.
\end{aligned}
\]
Thus the expression inside the logarithm tends to zero.
Writing $\mathbb P_{0,n}:=P_{G_0^v,1}^n$, and
$\mathbb P_{1,n}:=P_{G_{m_n}^v,1+t_{m_n}^v}^n$, the product identity for Hellinger distance gives
\[
\begin{aligned}
h^2(\mathbb P_{0,n},\mathbb P_{1,n})
=1-\left\{
1-h^2(p_{G_0^v,1},p_{G_{m_n}^v,1+t_{m_n}^v})
\right\}^n \le nh^2(p_{G_0^v,1},p_{G_{m_n}^v,1+t_{m_n}^v})
\longrightarrow0.
\end{aligned}
\]
Consequently,
$\TV(\mathbb P_{0,n},\mathbb P_{1,n})\le1/2$
for all sufficiently large $n$.

As in equation \eqref{eqn:dung_estimation_of_t_m^v}, the variance separation satisfies $-\log t_{m_n}^v
\le Ca_n,$
so $t_{m_n}^v\ge e^{-Ca_n}$.
Le Cam's two-point argument
\citep[Chapter~2]{Tsybakov2009} therefore gives, for every
measurable estimator $\widetilde v_n$,
\[
\begin{aligned}
&\max\left\{
\E_{G_0^v,1}|\widetilde v_n-1|,
\E_{G_{m_n}^v,1+t_{m_n}^v}
 |\widetilde v_n-(1+t_{m_n}^v)|
\right\}\ge
\frac{t_{m_n}^v}{2}
\{1-\TV(\mathbb P_{0,n},\mathbb P_{1,n})\}
\ge\frac{t_{m_n}^v}{4}
\ge e^{-C'a_n},
\end{aligned}
\]
after enlarging $C'$. Since both pairs belong to
$\mathcal F_\Sigma$, taking the infimum over estimators
proves the required minimax lower bound.
\end{proof}

\begin{proof}[Proof of Corollary~\ref{cor:unknown-global-minimax}]
For the upper bound, Theorem~\ref{thm:unknown-selector}(a), applied with
$d=1$, $\Theta=[-2,2]$ and $\mathcal S=[1/2,2]$, gives
\[
\sup_{(G,v)\in\mathcal T}
\E_{G,v}|\widehat v_n^+-v|\le Ca_n^{-1},
\qquad
\sup_{(G,v)\in\mathcal T}
\E_{G,v}\Wp(\widehat G_n^+,G)\le Ca_n^{-1/2}.
\]
The corresponding $W_1$ bound follows from
$W_1\le\Wp$ by Lemma~\ref{lem:orlicz-basic}.

For the lower bound, we take the pairs $(G_\star,1)$ and $(G_m,v_m)$ of
Proposition~\ref{prop:unknown-obstruction}, with
$m=\lceil2a_n\rceil$. Its density bound gives
\[
\begin{aligned}
\log\{nh^2(p_{G_m,v_m},p_{G_\star,1})\}
&\le\log n-m\log m+O(m)=(-1+o(1))\log n.
\end{aligned}
\]
Consequently,
\[
\TV(P_{G_m,v_m}^n,P_{G_\star,1}^n)
\le\sqrt{2n}\,h(p_{G_m,v_m},p_{G_\star,1})
\longrightarrow0.
\]
For all sufficiently large $n$, this distance is at most
$1/2$. Moreover,
\[
|v_m-1|=t_m=\frac1{256m}\ge ca_n^{-1},
\qquad
W_1(G_m,G_\star)\ge\sqrt{\frac{t_m}{12}}
\ge ca_n^{-1/2}.
\]
Le Cam's two-point argument therefore yields, for every
measurable variance estimator $\widetilde v_n$ and
mixing-distribution estimator $\widetilde G_n$,
\[
\begin{aligned}
\max\left\{
\E_{G_\star,1}|\widetilde v_n-1|,
\E_{G_m,v_m}|\widetilde v_n-v_m|
\right\}
&\ge\frac{t_m}{4}\ge ca_n^{-1},\\
\max\left\{
\E_{G_\star,1}W_1(\widetilde G_n,G_\star),
\E_{G_m,v_m}W_1(\widetilde G_n,G_m)
\right\}
&\ge\frac14W_1(G_m,G_\star)
\ge ca_n^{-1/2}.
\end{aligned}
\]
Taking the infimum over estimators proves the variance and
$W_1$ minimax lower bounds. Since $\Wp\ge W_1$, the same
lower bound holds for $\Wp$. 
\end{proof}
\endgroup

\begingroup\color{black}
\section{Numerical illustrations}\label{app:numerics}

This appendix illustrates on Example~\ref{ex:running} the contrast between global and local recovery by the NPMLE (Appendix~\ref{app:numerics-npmle}), the role of the gap (Appendix~\ref{app:numerics-gap}), the remote mass and the procedures of Proposition~\ref{prop:estimated-cells} and Remark~\ref{rem:tests} (Appendix~\ref{app:numerics-procedures}), the posterior of the DP mixture (Appendix~\ref{app:numerics-dp}) and the covariance selector of Section~\ref{sec:unknown} (Appendix~\ref{app:numerics-selector}), and it computes two-point lower bounds for the mass target of Section~\ref{sec:lower} (Appendix~\ref{app:numerics-lower}). The simulations illustrate the results but cannot test their rates. On logarithmic axes, the near-polynomial rate $\exp\{-c\log n/\log\log n\}$ has a slope between $-0.25c$ and $-0.22c$ for every $n$ between $10^3$ and $10^9$, so that no feasible range of sample sizes separates it from a power of $n$. The constructions behind the lower bounds of Section~\ref{sec:lower}, in turn, act at scales that no simulation can resolve (Appendix~\ref{app:numerics-lower}).

\subsection{NPMLE on the running example}\label{app:numerics-npmle}

\begin{figure}[t]
\centering
\includegraphics[width=\textwidth]{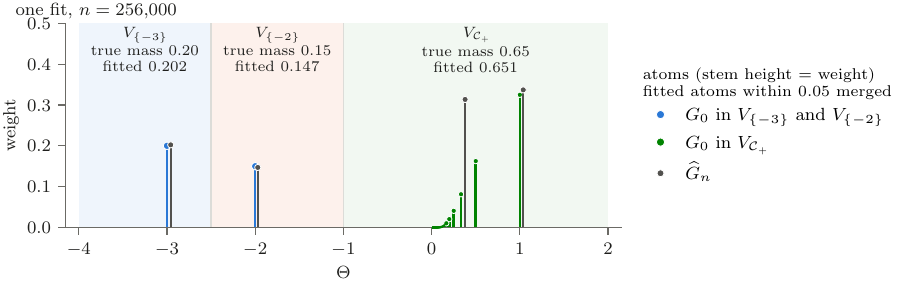}
\caption{\textcolor{black}{The NPMLE of the first replication with $n=256{,}000$ in Example~\ref{ex:running}, with $\Sigma=1$, together with the true and fitted mass of each cell. The atoms of $G_0$ are drawn as in Figure~\ref{fig:running}, and those of the NPMLE $\widehat G_n$ in gray. Fitted atoms closer than $0.05$ are drawn as one stem at their weighted mean location, carrying their total weight, and every fitted stem is shifted by $0.03$ to the right so as not to hide the true atoms.}}
\label{fig:numerics-fit}
\end{figure}

For each $n=1{,}000\cdot2^k$, $k=0,\ldots,8$, we draw $200$ samples from $p_{G_0}$, with $G_0$ the mixing distribution of Example~\ref{ex:running}, $\Theta=[-4,2]$ and $\Sigma=1$. The block is truncated at $j=60$, the remaining mass being added to the atom $1/60$, and its five largest atoms carry about $97\%$ of its mass. The NPMLE is computed from the exact likelihood by the constrained Newton method of \citet{Wang2007}, until its optimality condition \citep{Lindsay1983} holds to within $10^{-8}$, or for at most $500$ iterations. For each fit, we record $\Wp(\widehat G_n,G_0)$ and $W_1(\widehat G_n,G_0)$, computed with the quantile coupling, which is optimal on the real line \citep[Chapter~2]{Santambrogio2015}, the block-mass error $q_n:=|\widehat G_n(V_{\cC_+})-0.65|$, and, for the cell $V_1=V_{\{-3\}}=[-4,-5/2]$ of the atom $\theta_1^0=-3$, the errors of $M_1$ and $\bar\theta_1$ and the squared concentration $R_1^2$, which Theorem~\ref{thm:local}(c) and~(d) bound by multiples of $\delta_1$. A fitted atom at $-5/2$ is counted in $V_1$, and one at $-1$ in $V_{\cC_+}$.

Figure~\ref{fig:numerics-errors} in Section~\ref{sec:npmle} shows the contrast. From $n=1{,}000$ to $256{,}000$, the mean of $\Wp(\widehat G_n,G_0)$ only changes from $1.03$ to $0.86$, whereas the mean block-mass error falls from $0.028$ to $0.0073$, and the mean errors of the mass and center of $V_1$ and the mean of $R_1^2$ fall by factors of about $4.0$, $5.6$ and $13$. The distance $W_1$ falls from $0.36$ to $0.17$, by more than the factor $1.34$ of $(\log n)^{-1/2}$, which worst-case rates allow. The slow decrease of $\Wp$ cannot be avoided here: every coupling of $\widehat G_n$ and $G_0$ moves the mass $q_n$ over a distance of at least $1$, so that Proposition~\ref{prop:mass-control} gives $\Wp(\widehat G_n,G_0)\ge\{\log(1+1/q_n)\}^{-1/2}$ (the dash-dotted line in Figure~\ref{fig:numerics-errors}), and as long as the block-mass error decreases only polynomially, $\Wp(\widehat G_n,G_0)$ stays of order at least $(\log n)^{-1/2}$. The block mass is about three times more accurate than the mass of $V_1$ at every $n$, without the fine structure of the block being recovered: in the fit of the first sample at $n=256{,}000$ (Figure~\ref{fig:numerics-fit}), four atoms stand for the $60$ atoms of $\cC_+$, and their total mass is $0.6507$.

The local curves are concave on logarithmic axes. Their slopes are between $-0.44$ and $-0.23$ over the whole range, and between $-0.64$ and $-0.35$ over the last four sample sizes. This comes from the atoms at $-3$ and $-2$, only one noise standard deviation apart, which the NPMLE fails to separate in $73$ of the $200$ fits at $n=1{,}000$ and in none at $n=256{,}000$; the fits that do separate them are more accurate, and their own curve is concave as well. At the end of the range, the errors of the mass and center of $V_1$ decrease nearly like $n^{-1/2}$ (the dashed line in Figure~\ref{fig:numerics-errors}; $n^{1/2}$ times their mean changes by at most $9\%$ over the last three sample sizes). Fifty further samples at $n=512{,}000$ and $1{,}024{,}000$ (open markers in Figure~\ref{fig:numerics-errors}) continue these trends: the four local errors keep decreasing overall, with slopes between $-0.46$ and $-0.40$ from $n=128{,}000$ to $1{,}024{,}000$, and the mean of $\Wp(\widehat G_n,G_0)$ starts to decrease, to $0.80$. As explained above, such slopes cannot distinguish a near-polynomial rate from a power of $n$, and Theorem~\ref{thm:local} gives worst-case bounds, which do not predict the exponent for a single mixing distribution.

\subsection{Effect of the gap}\label{app:numerics-gap}

\begin{figure}[t]
\centering
\includegraphics[width=\textwidth]{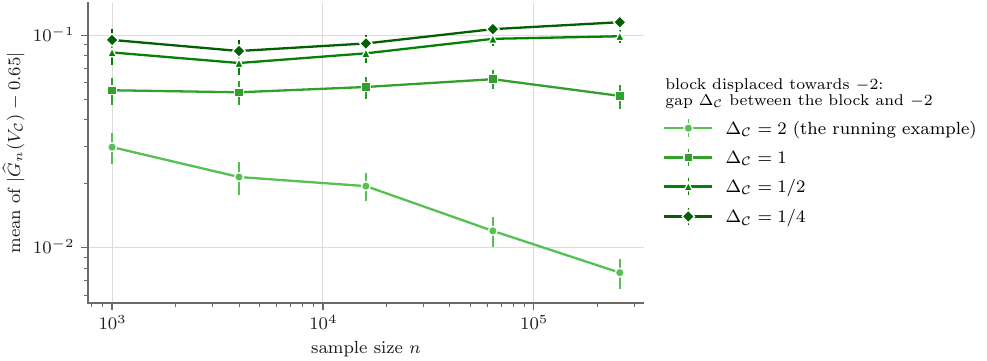}
\caption{\textcolor{black}{Mean block-mass error $|\widehat G_n(V_\cC)-0.65|$ of the NPMLE over $100$ samples for each $n$, with bars of two Monte Carlo standard errors, when the block of Example~\ref{ex:running} is moved toward $-2$ as in~\eqref{eq:numerics-gap}, for the gaps $\Delta_\cC=2,1,1/2,1/4$; the gap $\Delta_\cC=2$ corresponds to Example~\ref{ex:running}.}}
\label{fig:numerics-gap}
\end{figure}

In Theorem~\ref{thm:local}(b), the gap enters the exponent through $\Delta_\cC^2$. To see its effect, we move the block of Example~\ref{ex:running} toward the atom at $-2$: for $\Delta\in\{2,1,1/2,1/4\}$, let
\begin{equation}\label{eq:numerics-gap}
 G_0^{(\Delta)}:=0.20\,\delta_{-3}+0.15\,\delta_{-2}+0.65\sum_{j\ge1}2^{-j}\delta_{-2+\Delta+1/j},
\end{equation}
so that $G_0^{(2)}$ is the mixing distribution of Example~\ref{ex:running}. The block $\cC$ has mass $0.65$, gap $\Delta_\cC=\Delta$ and cell $V_\cC=[-2+\Delta/2,2]$. We compute the NPMLE as above for $100$ samples at each $n\in\{1{,}000,4{,}000,16{,}000,64{,}000,256{,}000\}$, with the same random numbers for every $\Delta$.

Figure~\ref{fig:numerics-gap} shows the mean block-mass error. For $\Delta=2$ it decreases from $0.030$ to $0.0076$ over this range, but not for $\Delta\le1$: at $n=256{,}000$ it is $0.052$, $0.099$ and $0.115$ for $\Delta=1$, $1/2$ and $1/4$, within the error bar of its value at $n=1{,}000$ for $\Delta=1$ and larger than at $n=4{,}000$ for $\Delta\le1/2$. What fails is the separation of the atom at $-2$ from the block, rather than the recovery of every mass with a small gap. For $\Delta\le1$, the NPMLE has no atom in the cell of $-2$ in $30$ to $71$ of the $100$ fits at each $n$, and the mass $0.15$ of this atom is then counted in $V_{\{-3\}}$ or in $V_\cC$. The coarser block $\{-2\}\cup\cC$, whose gap is $1$ for every $\Delta$, behaves as expected: its mass error decreases at every step of $n$ for each $\Delta$. The logarithm of the mean block-mass error is close to linear in $\Delta^2$ at each $n$, but its slope grows with $n$ much faster than $a_n$, so that no single pair $(A,c)$ describes these means as $A\exp(-c\Delta^2a_n)$; since $c$ is not explicit and the theorem gives an upper bound, the experiment does not test this exponent. Remark~\ref{rem:varying} discusses gaps that shrink with $n$.

To separate the gap from the resolution of $-2$, we also compute, without simulation, how far a cell mass can move at a given density accuracy when only the gap changes. For $\Delta$ between $1/2$ and $3$, let $G_0^{[\Delta]}:=0.35\,\delta_{-3}+0.65\sum_{j\ge1}2^{-j}\delta_{-3+\Delta+1/j}$, truncated as above, with the cell $V_1=[-4,-3+\Delta/2]$ of $-3$, and let
\[
 \omega_\Delta(\varepsilon):=\sup\bigl\{|G(V_1)-0.35|:\ G\in\cM(\Theta),\ \chi^2(p_G,p_{G_0^{[\Delta]}})\le8\varepsilon^2\bigr\},\qquad \chi^2(p,q):=\int\frac{(p-q)^2}{q},
\]
the largest change of the mass of $V_1$ at this density accuracy. The constraint implies $h\le2\varepsilon$, so that Theorem~\ref{thm:local}(c) bounds $\omega_\Delta(\varepsilon)$ by $A\exp(-c\Delta^2L_{2\varepsilon})$ for small $\varepsilon$. Over the $G$ supported on a fine grid, the supremum is the value of a convex program, which we solve by cutting planes with certified bounds, as in Appendix~\ref{app:numerics-lower}; the values are therefore lower bounds for $\omega_\Delta(\varepsilon)$. For $\varepsilon$ from $0.016$ down to $1.6\times10^{-4}$, $\omega_\Delta(\varepsilon)$ decreases as $\Delta$ increases, and the more so as $\varepsilon$ decreases: the ratio $\omega_{1/2}(\varepsilon)/\omega_3(\varepsilon)$ grows from $6.9$ to $160$. Even without the atom at $-2$, density closeness thus controls the mass of a cell much less well when its gap is small. Over this range, $\log\omega_\Delta(\varepsilon)$ is closer to linear in $\Delta$ than in $\Delta^2$, which is consistent with Theorem~\ref{thm:local}(c), since $\Delta$ is at most the diameter of $\Theta$. The absence of a decrease for $\Delta\le1$ in Figure~\ref{fig:numerics-gap}, however, comes from the atom at $-2$, as explained above.

\subsection{Remote mass, estimated cells and tests}\label{app:numerics-procedures}

The remote mass and the procedures of Proposition~\ref{prop:estimated-cells} and Remark~\ref{rem:tests} depend on all the fitted atoms, so we refit the $3{,}300$ samples of Appendices~\ref{app:numerics-npmle} and~\ref{app:numerics-gap} with the same code and random numbers, and store every fitted atom; the refits reproduce the errors and statements above. The realized Hellinger error $\hat\varepsilon:=h(p_{\widehat G_n},p_{G_0})$ is close to $n^{-1/2}$: the median of $n^{1/2}\hat\varepsilon$ grows slowly, from $0.74$ at $n=1{,}000$ to $0.93$ at $n=256{,}000$, as Proposition~\ref{prop:npmle-density} allows. Table~\ref{tab:procedures} reports the quantities below at the smallest and the largest $n$.

\begin{table}[t]
\centering
\caption{\textcolor{black}{The NPMLE in Example~\ref{ex:running} for the smallest and the largest sample sizes of Appendix~\ref{app:numerics-npmle}: medians, means and frequencies over the $200$ fits for each $n$, with $\hat\varepsilon=h(p_{\widehat G_n},p_{G_0})$, the estimated cells of Proposition~\ref{prop:estimated-cells} with $\eta=\tau=0.1$ and recovery as defined in Appendix~\ref{app:numerics-procedures}, and the tests and intervals of Remark~\ref{rem:tests} with $r_n=1/\log n$.}}
\label{tab:procedures}
\begin{tabular}{lcc}
\toprule
 & $n=1{,}000$ & $n=256{,}000$\\
\midrule
median of $n^{1/2}\hat\varepsilon$ & $0.74$ & $0.93$\\
median of $L_{\hat\varepsilon}$ & $2.84$ & $3.42$\\
\addlinespace
mean of $\widehat G_n(\cO_a)$, $a=0.1$ & $0.73$ & $0.31$\\
\quad $a=0.25$ & $0.24$ & $0.044$\\
\quad $a=0.5$ & $0.053$ & $0.0077$\\
\quad $a=0.75$ & $0.029$ & $0.0031$\\
\addlinespace
conclusion of Proposition~\ref{prop:estimated-cells}(a) holds & $0.015$ & $0.31$\\
$-3$ recovered & $0.165$ & $0.865$\\
$-2$ recovered & $0.11$ & $0.46$\\
\addlinespace
rejection of $\supp G_0\subseteq S_0$, $a=0.25$ & $0.645$ & $0.215$\\
\quad $a=0.4$ & $0.285$ & $0.06$\\
rejection of $\supp G_0\subseteq S_0\setminus\{-3\}$, $a=0.25$ & $0.955$ & $1$\\
rejection of $\supp G_0\subseteq S_0\setminus\{-2\}$, $a=0.25$ & $0.84$ & $1$\\
\addlinespace
coverage of $0.20$ by $\widehat G_n(V_1)\pm r_n$ & $0.875$ & $0.99$\\
coverage of $0.15$ by $\widehat G_n(V_{\{-2\}})\pm r_n$ & $0.565$ & $0.985$\\
coverage of $0.65$ by $\widehat G_n(V_{\cC_+})\pm r_n$ & $1$ & $1$\\
\bottomrule
\end{tabular}
\end{table}

The mean remote mass decreases by a factor of $5$ to $10$ from $n=1{,}000$ to $n=256{,}000$ for $a\ge0.25$. For $a=0.25$, most of it lies between $-3$ and $-2$ and between $-2$ and the block, and it is largest in the fits that put no mass in $V_{\{-2\}}$.

The hypothesis of Proposition~\ref{prop:estimated-cells}, with $\eta=\tau=0.1$ as in the discussion after the proposition, fails in most fits at these sample sizes, whatever $t$, $A$ and $c$: if $G\in\cL_{G_0}(t;A,c)$ and $2A\exp(-c\eta^2t)\le0.05$, then $G(\cO_\eta)\le0.025$, whereas $\widehat G_n(\cO_\eta)>0.025$ in $200$ of the $200$ fits at $n=1{,}000$ and in $142$ at $n=256{,}000$. The frequencies of Table~\ref{tab:procedures} for the estimated cells therefore only describe the procedure. We say that the procedure recovers an atom when the conclusions of part~(b) hold for it: the atom belongs to $\widehat S(\widehat G_n)$, the estimated component containing it lies in the ball of radius $2\eta$ around it, and no other estimated component meets this ball. When $-3$ is recovered, the mass of its estimated cell is as accurate as that of $V_1$ in the same fits.

Similarly, Remark~\ref{rem:tests} does not control its tests at these sample sizes. Its size and power statements require $a^2a_n\ge4C_1^2(1+\log\log n)$, which fails for every $a\le1$ when $1{,}000\le n\le256{,}000$, since $C_1\ge1$, $a_n\le4.94$ and $4(1+\log\log n)\ge11.7$. Indeed, with $a=0.25$, the test of $\supp G_0\subseteq S_0$ rejects this true hypothesis in $129$ of the $200$ fits at $n=1{,}000$ and in $43$ at $n=256{,}000$. It rejects the false hypothesis $\supp G_0\subseteq S_0\setminus\{-3\}$ in every fit from $n=8{,}000$ on, and $\supp G_0\subseteq S_0\setminus\{-2\}$ from $n=128{,}000$ on. The intervals of Remark~\ref{rem:tests} require a condition of the same kind, which also fails here. At $n=256{,}000$, each interval of Table~\ref{tab:procedures} covers the true mass in at least $197$ of the $200$ fits, but for the smaller gaps of Appendix~\ref{app:numerics-gap} the coverage of the block mass falls as $n$ grows, to $71$, $23$ and $15$ of the $100$ fits at $n=256{,}000$ for $\Delta=1$, $1/2$ and $1/4$.

\subsection{Posterior of the DP mixture}\label{app:numerics-dp}

For each $n=1{,}000\cdot2^k$, $k=0,\ldots,4$, we take the first $10$ samples of Appendix~\ref{app:numerics-npmle} and compute the posterior of the DP mixture of Section~\ref{sec:dp}, with $\Sigma=1$, $\alpha=1$ and $H$ uniform on $\Theta$, by the blocked Gibbs sampler of \citet{IshwaranJames2001}. It truncates the stick-breaking representation at $50$ components, and each sweep also proposes exchanges of the labels of two components \citep{PapaspiliopoulosRoberts2008}, which improve its mixing. For a sample of size $6$, the sampler agrees, up to Monte Carlo error, with the exact posterior, computed by summing over the $203$ partitions of the sample.

Each sample has two chains, one started from the NPMLE and one from $50$ components at quantiles of the data. A chain needs a number of sweeps that grows with $n$, as explained below, so the chains have $24{,}000$ sweeps for $n\le4{,}000$ and $6n$ sweeps for $n=8{,}000$ and $16{,}000$; after a burn-in of five eighths of the sweeps, each chain gives $600$ draws, and the posterior expected errors are averaged over the draws of both chains. The two chains are close. Their potential scale reduction factor \citep{GelmanRubin1992} is at most $1.10$ for the local errors and $1.24$ for $\Wp$ and $W_1$, whereas with $9{,}000$ sweeps it reached $1.85$ at $n=16{,}000$. We use it in the simplified form $\{((m-1)W/m+B)/W\}^{1/2}$, with $m$ draws per chain, $W$ the mean of the two within-chain variances and $B$ the variance of the two chain means, and for the concentration we compute it on $R_1$. We detect no systematic difference between the two starts: averaged over the $10$ samples, they differ by at most $10\%$ of the posterior expected error. The bars of Figure~\ref{fig:dp-errors}, which come from the spread across samples, include the remaining Monte Carlo error.

The number of sweeps needed grows like $n$ because an atom moves by about $n_k^{-1/2}$ per sweep, in a random direction, where $n_k$ is the number of observations allocated to it. Since a sweep also costs time proportional to $n$, the cost of a chain grows like $n^2$, and we stop at $n=16{,}000$. Figure~\ref{fig:dp-traces} shows short runs from the two starts, separate from the chains above, for one sample at each of $n=16{,}000$, $32{,}000$ and $64{,}000$. Their numbers of occupied components agree by the end of the run at $n=16{,}000$, only near the end at $n=32{,}000$, where the block-mass errors of the two starts still differ, and not by the end of the run at $n=64{,}000$.

\begin{figure}[tp]
\centering
\includegraphics[width=\textwidth]{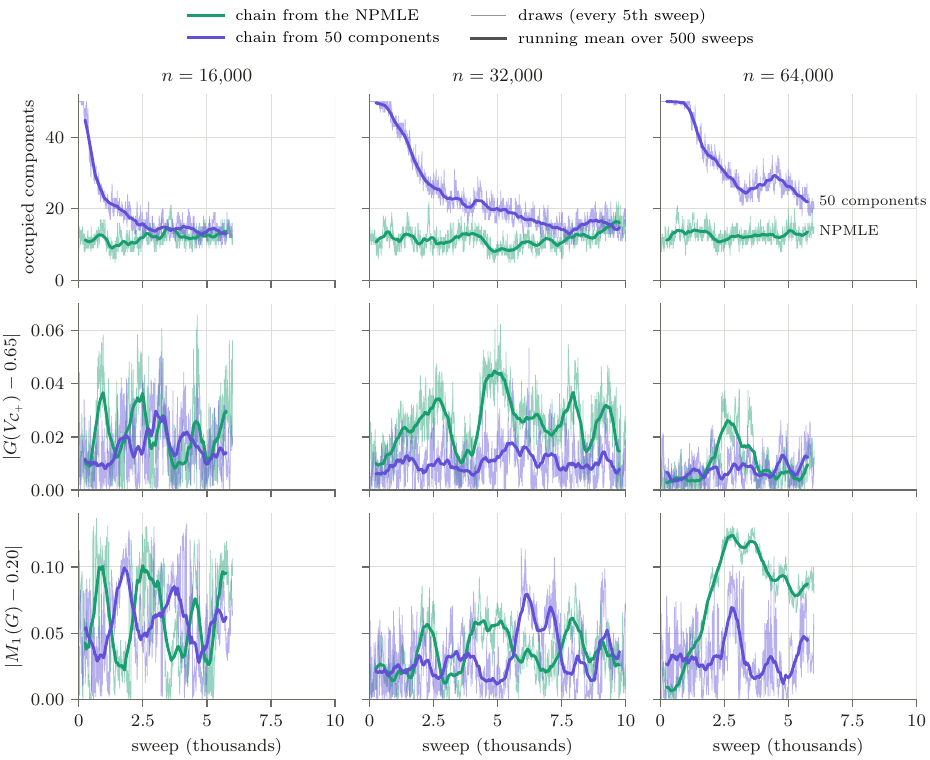}
\caption{\textcolor{black}{Traces of the sampler of Appendix~\ref{app:numerics-dp} for one sample of each size $n$, started from the NPMLE and from $50$ components: the number of occupied components, the block-mass error $|G(V_{\cC_+})-0.65|$ and the error $|M_1(G)-0.20|$ of the mass of the cell $V_1=V_{\{-3\}}$ of $-3$, every fifth sweep (thin lines), with running means over $500$ sweeps (thick lines). The runs have $6{,}000$ sweeps for $n=16{,}000$ and $64{,}000$, and $10{,}000$ for $n=32{,}000$.}}
\label{fig:dp-traces}
\end{figure}

As Figure~\ref{fig:dp-errors} shows, the posterior expected errors decrease overall from $n=1{,}000$ to $16{,}000$. They are close to those of the NPMLE on the same samples for the block mass and $\Wp$ (Section~\ref{sec:dp}), and larger at $n=16{,}000$ for the mass, center and squared concentration of $V_1$: $0.059$, $0.14$ and $0.045$, against $0.048$, $0.11$ and $0.031$.

Figures~\ref{fig:dp-posterior-G} and~\ref{fig:dp-predictive} show the posterior of the first sample at $n=1{,}000$, $4{,}000$ and $16{,}000$, against $G_0$ and the NPMLE, from the draws of its two chains, which we rerun with the same random numbers to store them. They display the contrast of the paper within a single posterior. The predictive density is well determined: its pointwise $95\%$ band is at most $0.041$ wide at $n=1{,}000$ and $0.012$ at $n=16{,}000$, against a maximum of $0.25$ for $p_{G_0}$ (at $n=4{,}000$, $p_{G_0}$ leaves the band for $x$ between $1.8$ and $2.8$). The mixing distribution itself is not determined inside the block, where the band of $G((-\infty,\theta])$ is still about $0.60$ wide at $n=16{,}000$. The cell masses lie in between: the $95\%$ posterior interval of $G(V_1)$ is $[0.06,0.35]$ at $n=1{,}000$ and $[0.14,0.30]$ at $n=16{,}000$ (its endpoints change by at most $0.05$ when computed from each chain alone), and it contains the true value $0.20$, as that of the block mass contains $0.65$. In the draws, a larger mass of $V_1$ goes with a center closer to $-5/2$.

\begin{figure}[p]
\centering
\includegraphics[width=\textwidth]{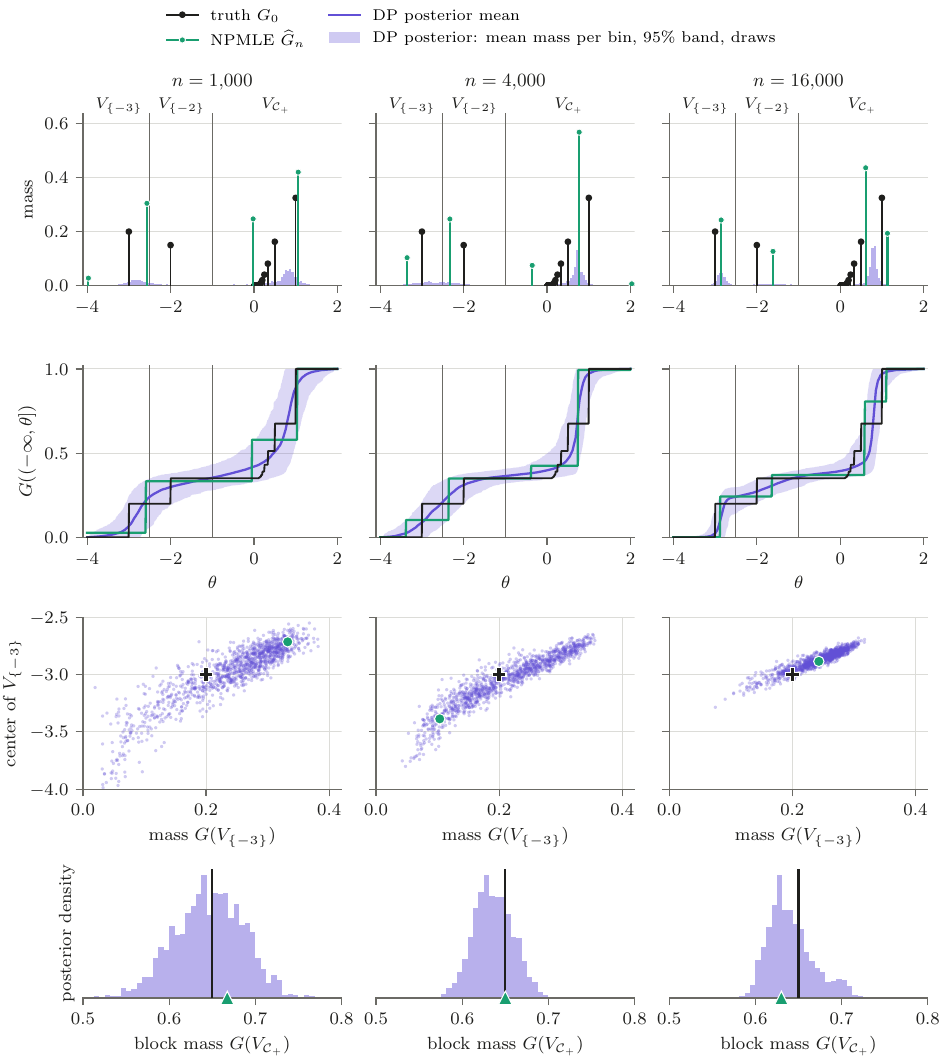}
\caption{\textcolor{black}{Posterior of the mixing distribution of the DP mixture for the first sample of Appendix~\ref{app:numerics-npmle} at each $n$, against $G_0$ and the NPMLE $\widehat G_n$ of the same sample. First row: the atoms of $G_0$ and of $\widehat G_n$ (atoms of $\widehat G_n$ closer than $0.05$ drawn as one stem, shifted by $0.03$, as in Figure~\ref{fig:numerics-fit}), and the posterior mean mass of bins of width $0.05$. Second row: the distribution functions, with the posterior mean of $G((-\infty,\theta])$ and a pointwise $95\%$ band. Third row: the mass and center of $V_1=V_{\{-3\}}$ in each of the $1{,}200$ draws, and for $G_0$ (cross) and $\widehat G_n$ (dot). Fourth row: the posterior of the block mass $G(V_{\cC_+})$, with the value for $G_0$ (line) and for $\widehat G_n$ (triangle).}}
\label{fig:dp-posterior-G}
\end{figure}

\begin{figure}[tp]
\centering
\includegraphics[width=\textwidth]{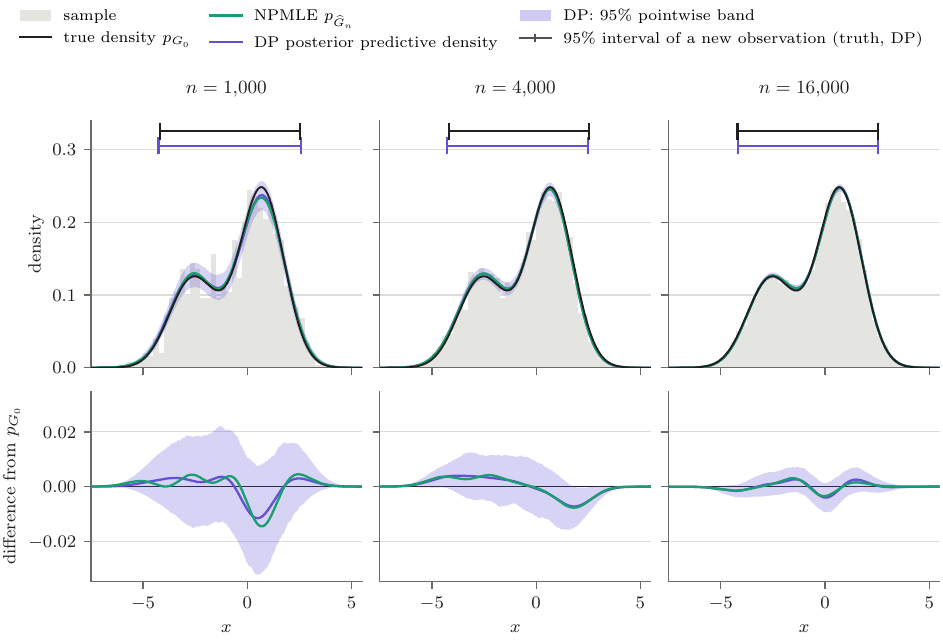}
\caption{\textcolor{black}{Posterior predictive density of the DP mixture for the samples of Figure~\ref{fig:dp-posterior-G}. Top: a histogram of the sample, $p_{G_0}$, $p_{\widehat G_n}$, and the posterior mean of $p_G$, which is the posterior predictive density of a new observation, with a pointwise $95\%$ band; above them, the central $95\%$ intervals of a new observation under $p_{G_0}$ and under the posterior predictive distribution. Bottom: the differences from $p_{G_0}$.}}
\label{fig:dp-predictive}
\end{figure}

\clearpage    
\subsection{Two-point lower bounds}\label{app:numerics-lower}

\begin{table}[t]
\centering
\caption{\textcolor{black}{Two-point lower bounds for the mass target of Theorem~\ref{thm:minimax} with $d=1$, $\Sigma=1$, $B=\delta_{s_0}$ and $\mathcal H=\mathcal H_1$, around $G_0^B=\frac12\delta_{s_0}+\frac12U_K$. For a pair at Hellinger distance $\varepsilon$ with mass separation $b$, the ratio $(b/4)n_\varepsilon^{1/2}$ compares the lower bound $b/4$ on the minimax risk at $n_\varepsilon=1/(8\varepsilon^2)$ with $n_\varepsilon^{-1/2}$. Left: alternatives with the moments of $G_0^B$ up to degree $m$. Right: alternatives optimized without moment conditions, paired with $G_0^B$ or placed symmetrically around it. The rows of the two blocks are not paired.}}
\label{tab:two-point}
\begin{tabular}{rcc@{\hspace{2.5em}}ccc}
\toprule
\multicolumn{3}{c}{moment-matched pairs} & \multicolumn{3}{c}{optimized pairs}\\
\cmidrule(r{1.5em}){1-3}\cmidrule{4-6}
$m$ & $n_\varepsilon$ & ratio & $n_\varepsilon$ & ratio, $(G_0^B,G)$ & ratio, symmetric\\
\midrule
$1$ & $4.8\times10^{2}$ & $0.19$ & $4.9\times10^{2}$ & $0.28$ & $0.32$\\
$2$ & $2.0\times10^{4}$ & $0.21$ & $2.0\times10^{4}$ & $0.40$ & $0.45$\\
$3$ & $1.3\times10^{6}$ & $0.27$ & $1.4\times10^{6}$ & $0.61$ & $0.70$\\
$4$ & $1.1\times10^{8}$ & $0.38$ & $1.4\times10^{8}$ & $1.03$ & $1.18$\\
$5$ & $1.1\times10^{10}$ & $0.60$ & $1.4\times10^{10}$ & $1.80$ & $2.08$\\
$6$ & $1.2\times10^{12}$ & $1.01$ & $1.4\times10^{12}$ & $3.31$ & $3.82$\\
$7$ & $1.6\times10^{14}$ & $1.82$ & $1.4\times10^{14}$ & $6.17$ & $7.30$\\
$8$ & $2.4\times10^{16}$ & $3.49$ &  & & \\
\bottomrule
\end{tabular}
\end{table}

The lower bounds of Section~\ref{sec:lower} compare pairs of mixing distributions whose densities are close in Hellinger distance while their targets differ. To see at which sample sizes such pairs give a lower bound above $n^{-1/2}$, we compute them numerically for the mass target of Theorem~\ref{thm:minimax} with $d=1$, $\Sigma=1$, $B=\delta_{s_0}$ and $\mathcal H=\mathcal H_1$, so that $\Theta=[-1,2]$, $K=[-1,0]$, $s_0=9/8$ and $V=(1/2,2]$ by~\eqref{eq:multi-geometry}, around the distribution $G_0^B=\frac12\delta_{s_0}+\frac12U_K$ of Theorem~\ref{thm:fixed-truth}(a), with alternatives $G=w\delta_{s_0}+(1-w)H$ in the same class $\mathcal F_M(\delta_{s_0};\mathcal H_1)$. If $T_M(G)-T_M(G_0^B)=b$ and $h(p_G,p_{G_0^B})\le\varepsilon$, then every estimator $\widetilde T_n$ satisfies
\[
 \max_{F\in\{G_0^B,G\}}\E_F|\widetilde T_n-T_M(F)|\ge\frac b2\bigl\{1-\TV(P_{G_0^B}^n,P_G^n)\bigr\}\ge\frac b2\bigl\{1-(2n\varepsilon^2)^{1/2}\bigr\},
\]
so that the minimax risk in~\eqref{eqn:dung_mass_minimax_bound} is at least $b/4$ at $n=n_\varepsilon:=1/(8\varepsilon^2)$.

First, as in Theorem~\ref{thm:fixed-truth}(a), we require $G$ and $G_0^B$ to have the same moments of degree at most $m$, and maximize $b$ by linear programming. The optimized $b$ is $2.2\times10^{2}$ to $2.1\times10^{8}$ times larger than the separation $b_m$ of~\eqref{eq:multi-scale}, yet the ratio $(b/4)n_\varepsilon^{1/2}$ exceeds one only from $n_\varepsilon=1.2\times10^{12}$ on. Second, we drop the moment conditions and maximize $b$ under $\chi^2(p_G,p_{G_0^B})\le8\varepsilon^2$, with $\chi^2$ as in Appendix~\ref{app:numerics-gap}, by cutting planes with certified bounds, for pairs $(G_0^B,G)$ and for pairs placed symmetrically around $G_0^B$; $n_\varepsilon$ is then computed from the Hellinger distance of each computed pair. The ratio exceeds one from $n_\varepsilon=1.0\times10^{8}$ and from $n_\varepsilon=2.6\times10^{7}$ on, respectively. Table~\ref{tab:two-point} gives the details. At the sample sizes of this appendix, these two-point bounds around this reference distribution therefore stay below $n^{-1/2}$.

\subsection{Estimators of an unknown variance}\label{app:numerics-selector}

\begin{figure}[t]
\centering
\includegraphics[width=\textwidth]{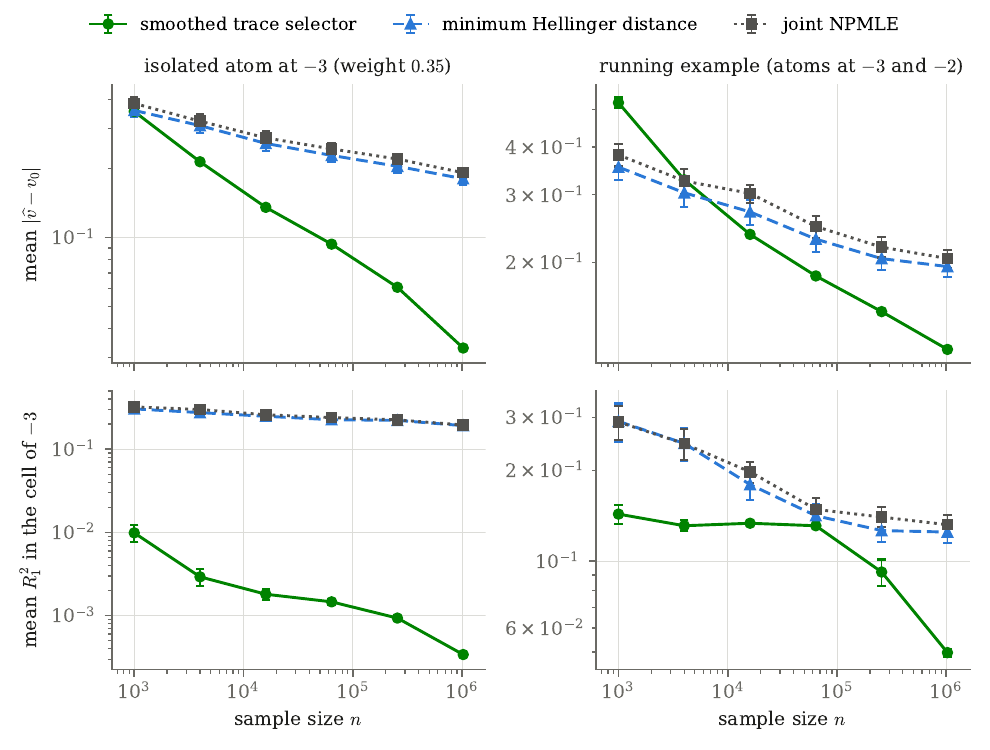}
\caption{\textcolor{black}{Mean absolute variance error (top) and mean squared concentration $R_1^2$ of the fitted mass in the cell of the atom at $-3$ (bottom), over $100$ samples for each $n$, with bars of two Monte Carlo standard errors, for the smoothed trace selector of Proposition~\ref{prop:unknown-smoothed}, the minimum Hellinger distance fit and the joint NPMLE. Left: the mixing distribution~\eqref{eq:numerics-isolated}; right: Example~\ref{ex:running}. The true variance is $v_0=1$.}}
\label{fig:selector}
\end{figure}

We now compute the scalar trace selector of Section~\ref{sec:unknown-selector} for $d=1$, and compare it with two other estimators on the same data. The true variance is $v_0=1$, the variance range is $[1/2,2]$, and $\Theta=[-4,2]$. The two mixing distributions are that of Example~\ref{ex:running} and
\begin{equation}\label{eq:numerics-isolated}
 G_0^{\rm iso}:=0.35\,\delta_{-3}+0.65\sum_{j\ge1}2^{-j}\delta_{1/j},
\end{equation}
which merges the atoms at $-3$ and $-2$ of Example~\ref{ex:running} into one atom at $-3$, with gap about $3$; in Example~\ref{ex:running}, this gap is $1$, the noise level. For each of them and each $n=1{,}000\cdot4^k$, $k=0,\ldots,5$, we draw $100$ samples. The cell of $-3$ is $V_1=[-4,-3/2]$ for~\eqref{eq:numerics-isolated} and $V_1=[-4,-5/2]$ for Example~\ref{ex:running}.

The smoothed trace selector of Proposition~\ref{prop:unknown-smoothed} uses the pilot with $b=1/2$ and the radius $r_n^b=n^{-0.45}$, and returns the largest $v$ for which some $G$ has $h(p_{G,v+b^2},\widetilde p_n^{\,b})\le r_n^b$, together with such a $G$. The minimum Hellinger distance fit minimizes this distance over $(G,v)$, and the joint NPMLE maximizes the likelihood over $(G,v)$. When the true pair belongs to the confidence set $\widehat{\mathcal T}_n^{\,b}$, as it does in every sample here, Theorem~\ref{thm:unknown-local} applies to the selector and to the distance fit, while no density rate is available here for the joint NPMLE. Only the selector is designed to resolve the compensation in~\eqref{eq:unknown-scalar}.

The data are binned to a grid of step $0.02$. For each $v$ on a grid of step $0.02$, the fits over $G$ are computed by the constrained Newton method of Appendix~\ref{app:numerics-npmle}, until their optimality conditions hold to within a factor $1+10^{-7}$ or for at most $150$ updates; the selected variance is then refined by bisection, and the other two by golden-section search. Refitting the $40$ samples with the largest excesses, with more updates, changes the selected variance by at most $2.1\times10^{-5}$. Since the selector checks the distance of the computed fit itself, an inexact fit can only make it stop at a smaller variance. By the argument of Remark~\ref{rem:unknown-approx}, which applies to $\widehat{\mathcal T}_n^{\,b}$ as Theorem~\ref{thm:unknown-selector} does by Proposition~\ref{prop:unknown-smoothed}, such a shortfall $\zeta_n$ adds at most $2\zeta_n$ to the bounds on the variance error and the squared concentration. The refits suggest that $\zeta_n$ is small here, but they do not bound it. The unsmoothed selector~\eqref{eq:unknown-selector} of Section~\ref{sec:unknown-selector}, with bandwidth $n^{-1/5}$ and radius $n^{-1/10}$, returns the upper end $v=2$ in every sample, which motivates the smoothed confidence set. One sample takes about $24$ seconds on one processor core.

Figure~\ref{fig:selector} reports the mean errors. For~\eqref{eq:numerics-isolated}, the mean variance error of the selector decreases from $0.36$ at $n=1{,}000$ to $0.033$ at $n=1{,}024{,}000$, its selected variance is above $v_0$ in every sample, as on the event $\cE_n^b$, and its fitted mass concentrates at the atom, the mean of $R_1^2$ decreasing from $0.0099$ to $0.00034$. The joint NPMLE and the minimum Hellinger distance fit behave differently: their variance is below $v_0$ in all but one of their $1{,}200$ fits, and their fitted mass spreads around the atom, with mean $R_1^2$ between $0.19$ and $0.33$. Their corrected moment $R_1^2+\widehat v-v_0$ of Theorem~\ref{thm:unknown-local} is much smaller than either of its terms, in agreement with~\eqref{eq:unknown-scalar}; for the joint NPMLE, its mean absolute value decreases from $0.14$ to $0.034$. These two estimators thus resolve the sum of the variance error and the squared concentration, but not its two terms, as Proposition~\ref{prop:unknown-obstruction} allows. All three estimators recover the mass and center of $V_1$, with mean errors at most $0.0057$ and $0.026$ at $n=1{,}024{,}000$.

The variance error of the selector comes from the radius: the variance can grow until the smoothed model density is at distance $r_n^b$ from the pilot. For~\eqref{eq:numerics-isolated}, its mean decreases roughly like $n^{-1/3}$ over this range, which cannot be distinguished from the near-polynomial order $e^{-ca_n}$ of Theorem~\ref{thm:unknown-selector}: with $c=1.35$, the fit of $e^{-ca_n}$ is nearly as close.

In Example~\ref{ex:running}, every error of the selector is larger. Its mean variance error decreases from $0.52$ to $0.12$, but for $4{,}000\le n\le64{,}000$ its cell-mass error lies between $0.10$ and $0.15$ in every sample, which is consistent with a fit that merges the atoms at $-3$ and $-2$, and it starts to separate them only at $n=256{,}000$, where the median of this error is $0.065$. Since the exponent in Theorem~\ref{thm:unknown-selector} contains the squared gap, which is $1$ here, its conclusions are not visible at these sample sizes.

The constants $b=1/2$, $c_r=1$ and $\gamma=0.45$ were fixed in advance, while Proposition~\ref{prop:unknown-smoothed} allows any $b\in(0,1]$, $c_r>0$ and $\gamma\in(0,1/2)$. Recomputing the selector for $b\in\{1/4,1/2,1\}$, $c_r\in\{1/2,1,2\}$ and $\gamma\in\{0.40,0.45,0.49\}$ shows a trade-off. For~\eqref{eq:numerics-isolated} and $b=1/2$, the mean variance error at $n=1{,}024{,}000$ is between $12$ and $17$ times the radius $c_rn^{-\gamma}$ in all nine settings of $(c_r,\gamma)$, so that a smaller radius gives a smaller error, but the confidence set then misses the true pair more often: with $c_r=1/2$ and $\gamma=0.45$, in $71$ of the $100$ samples at $n=1{,}000$, and still in $25$ at $n=1{,}024{,}000$. The best setting that keeps the true pair in every sample, $b=1/4$, $c_r=2$ and $\gamma=0.49$, gives $0.025$ and $0.11$ at $n=1{,}024{,}000$ for the two mixing distributions, against $0.033$ and $0.12$ for ours. It was chosen on the same samples, however, and with $\gamma=0.49$ the bound of Proposition~\ref{prop:unknown-smoothed} on the probability of missing the true pair decreases only like $n^{-0.02}$.
\endgroup

\paragraph{Disclosure of AI assistance.}
The authors used ChatGPT to assist with language editing,
the exposition of mathematical arguments, and reference checking.
The authors reviewed and revised the resulting material and
take full responsibility for the manuscript.

\bibliographystyle{plainnat}
\bibliography{references-1}

\end{document}